\documentclass[a4paper, 11pt, twoside]{amsart}
\usepackage[top=2cm, bottom=2cm, left=2.7cm, right=2.7cm]{geometry}
\usepackage[dvipsnames]{xcolor}
\usepackage[pdftex]{graphicx}
\usepackage{soul}
\usepackage{pgfplots}
\pgfplotsset{compat=1.18}

\usepackage[utf8]{inputenc}
\usepackage[T1]{fontenc}
\usepackage[english]{babel}
\usepackage[noadjust]{cite}
\usepackage{amsthm,amsmath,amssymb,epsfig,mathtools,array}
\usepackage{mathrsfs}  % for \mathscr 
\usepackage{bbm}        % bold math
\usepackage{esint}     % for /fint
\usepackage{dsfont}
\usepackage{enumerate}
\usepackage{url}
\usepackage{algorithm2e}
\usepackage{placeins}
\usepackage{microtype}

\usepackage{calc}
\usepackage[inline]{enumitem}
\usepackage[normalem]{ulem}
\usepackage[
  bookmarks,
  bookmarksnumbered,
  pdfstartview={XYZ null null 1.00},
  colorlinks=true,
  linkcolor=MidnightBlue,
  citecolor=BrickRed,
  urlcolor=MidnightBlue
]{hyperref}

\usepackage{tikz}
\usetikzlibrary{shapes, arrows, arrows.meta, calc, positioning, decorations.markings}

\usepackage{todonotes}
\usepackage[ulem=normalem,draft]{changes}
\usepackage{comment}
\usepackage{cancel}

\makeindex

\numberwithin{equation}{section}

\newcommand{\theoname}{Theorem}

\newcommand{\coroname}{Corollary}
\newcommand{\propname}{Proposition}
\newcommand{\definame}{Definition}

\newcommand{\remkname}{Remark}
\newcommand{\explname}{Example}

\theoremstyle{plain}
\newtheorem{theorem}{\theoname}[section]
\newtheorem{lemma}[theorem]{Lemma}
\newtheorem{corollary}[theorem]{\coroname}
\newtheorem*{corollary*}{\coroname}
\newtheorem{proposition}[theorem]{\propname}

\theoremstyle{definition}

\newtheorem{remark}[theorem]{\remkname}

\newlist{hypothesis}{enumerate}{1}
\setlist[hypothesis]{label={\textup{(H\arabic*)}}, ref={(H\arabic*)}, leftmargin=*, widest*=10}

  {\list{}{\leftmargin=.5in\rightmargin=.5in}  \item[]  }%
  {\endlist}

\def\dd{{\rm d}}
\newcommand{\eqdef}{\ensuremath{\stackrel{\mbox{\upshape\tiny def.}}{=}}}
\newcommand{\norm}[1]{\left\lVert#1\right\rVert}
\newcommand{\inner}[1]{\left\langle#1\right\rangle}

\newcommand{\cvstrong}[2]{\xrightarrow[#1]{#2}}

\def\inf{\mathop{\rm inf}}
\def\sup{\mathop{\rm sup}}
\def\min{\mathop{\rm min}}
\def\max{\mathop{\rm max}}
\def\argmin{\mathop{\rm argmin}}
\def\argmax{\mathop{\rm argmax}}

\DeclareMathOperator{\prox}{\mathrm{prox}}

\newcommand{\mres}{\mathbin{\vrule height 1.6ex depth 0pt width
		0.13ex\vrule height 0.13ex depth 0pt width 1.3ex}}
	
\newcommand\TV{\mathop{\rm TV}}
\newcommand\BV{\mathop{\rm BV}}
\newcommand\Per{\mathop{\rm Per}}

\newcommand\CP{\mathop{C_{\mathsf P}}}

\def\det{\mathop{\rm det}}

\def\dist{{\rm dist}}
\def\ddiv{\mathop{\rm div}}
\def\dom{\mathop{{\rm dom}}}

\newcommand\Lip{\mathop{\rm Lip}}

\def\supp{\mathop{\rm supp}}

\DeclareMathOperator{\id}{id}

\DeclareMathOperator{\intt}{int}

\DeclareMathOperator{\diam}{\mathrm{diam}}

\newcommand{\Prob}{\mathscr{P}}
\newcommand{\Rsp}{\mathbb{R}}
\newcommand{\Ent}{\mathcal{H}}

\newcommand{\abs}[1]{\left|#1\right|}
\newcommand{\sca}[2]{\left\langle#1|#2\right\rangle}

\newcommand{\LL}{\mathrm{L}}

\newcommand{\R}{\mathbb{R}}
\newcommand{\dPL}{\delta_{\rm PL}}
\newcommand{\HS}{\mathrm{HS}}

\title[On the landscape of the log-concave volume functional]{On the landscape of the log-concave volume functional}

\date{\today}

\author{João Miguel Machado}
\address{
CREST, ENSAE Paris, Institut Polytechnique de Paris,
5 avenue Henry Le Chatelier
91120 Palaiseau, France}
\email{joaomiguel.machado@ensae.fr}

\author{Quentin Mérigot}
\address{Université Paris-Saclay, CNRS, Inria, Laboratoire de mathématiques d’Orsay,
91405, Orsay, France / DMA, École normale supérieure, Université PSL,
CNRS, 75005 Paris, France}
\email{quentin.merigot@universite-paris-saclay.fr}

\author{João P. G. Ramos}
\address{Instituto Nacional de Matem\'atica Pura e Aplicada (IMPA) \\ 
Estrada Dona Castorina 110 \\
22460-320, Jardim Bot\^anico - Rio de Janeiro, RJ, Brasil}
\email{joao.ramo@impa.br}

\begin{document}

\begin{abstract}

We study the landscape of the log-concave volume functional; more specifically, we provide two coercivity results around it. The first one can be seen as a strong concavity result, with a constant that is quadratic in the dimension, while the second is a gradient coercivity result. Both are then applied to the question of stability of the moment measure problem. While the first provides dimensional improvements to recent stability results in the literature, that makes them viable for high-dimensional applications, the second quantifies perturbations of moment maps. Finally, we introduce the Gradient Ascent for Moment Measures Algorithm (GAMMA), which takes gradient ascent directions on the log-concave volume functional. Understanding its landscape establishes regularity results of its iterates.  
\bigskip


\medskip


\end{abstract}

\setcounter{tocdepth}{1}
\maketitle

%\tableofcontents

\section{Introduction}\label{sec.introduction}

Logarithmically concave, or simply \textit{log-concave}, measures have become central objects in a variety of areas of mathematics. They arise naturally in functional inequalities, PDEs, high-dimensional probability, and convex geometry. In recent years there has been increasing interest in reinterpreting these objects as functional versions of convex bodies in the classical theory of convex geometry, centered around the Brunn--Minkowski inequality~\cite{schneider2013convex,rotem2022surface,boroczky2025isoperimetric}. In the present work we study the landscape of the log-concave volume functional 
\begin{equation}\label{eq.log_concave_volume}
    \mathscr{J}(\varphi)
    \eqdef
    \log \int_{\mathbb{R}^n} e^{-\varphi^*} \dd x, 
\end{equation}
which plays a structuring role in log-concave geometry, in the same way that the volume does for the theory of convex bodies. Our goal is to apply a finer understanding of $\mathscr{J}$ to the quantitative stability of  \emph{moment maps}~\cite{fathi2019stein,klartag2013poincare,klartag2014logarithmically}, as well as to the study of an algorithm for computing \textit{moment measures}~\cite{berman2013real,cordero2015moment}, which are defined later in this introduction. 

The concavity of $\mathscr{J}$ is precisely expressed by the Prékopa--Leindler inequality~\cite{prekopa1973,leindler1973}. In its general form, this inequality states that given nonnegative functions $h_0,h_1$, the integral of their Asplund interpolation 
\begin{equation}\label{eq.Prekopa_condition}
  h_t(z)
  \eqdef 
  \sup_{z = (1-t)x + ty}
  h_0(x)^{1-t}h_1(y)^t,
  \quad \text{ for some } t \in (0,1)
\end{equation}
satisfies
\begin{equation}\label{eq.prekopa-leindler}
    \int_{\mathbb{R}^n} h_t \dd x 
    \ge 
    {\left(
        \int_{\mathbb{R}^n} h_0 \dd x
    \right)}^{1-t}
    {\left(
        \int_{\mathbb{R}^n} h_1 \dd x
    \right)}^{t}.
\end{equation}
The equality cases were characterized by Dubuc~\cite{dubuc1977criteres}, who showed that equality in \eqref{eq.prekopa-leindler} implies that $h_0$ and $h_1$ are translations and dilations of the same log-concave density. Following the seminal works of Fuglede for the isoperimetric inequality~\cite{fuglede1989stability}, and Brezis--Lieb for Sobolev inequalities~\cite{brezis1985sobolev}, this characterization naturally leads to the question of stability: if a pair $h_0,h_1$ almost satisfies equality in~\eqref{eq.prekopa-leindler}, must they be close to the family of equality cases identified by Dubuc?  This stability question can be phrased using the \textit{Prékopa--Leindler deficit} 
\begin{equation}\label{eq.PL_deficit}
  \dPL(h_0,h_1;t)
  \eqdef
  \frac{
    \displaystyle
    \int_{\R^n} h_t
  }
  {
    \displaystyle
    \left(\int_{\R^n} h_0 \right)^{1-t}
   \left(\int_{\R^n} h_1 \right)^t}-1 \geq 0,
\end{equation}
and asks in particular whether some power of this deficit can control the $L^1$ distance between $h_0$ and $h_1$, up to translation. In recent years, there has been an increasing interest in understanding the stability properties of this  inequality \cite{ball2010stability,boroczky2021stability,boroczky2023quantitative,figalli2024improved}. In~\cite{figalli2025sharp}, the authors prove in particular that for \emph{probability densities} $h_0, h_1$ and for $t\in (0,1)$, the square root of the Prékopa-Leindler deficit controls the $L^1$ distance between the densities up to translation,
\begin{equation} \label{eq:stab-pl-general}
    \min_{a\in\Rsp^n} \|h_0-h_1(\cdot-a)\|_{L^1} \leq
C(n,t) 
\sqrt{\mathrm \dPL(h_0,h_1;t)},
\end{equation}
for some constant $C(n,t)$. The square-root dependence on the deficit is optimal. When one of the two probability densities $h_0$ or $h_1$ is log-concave, the stability constant can be bounded by $n^{O(n)} t^{-1/2}$;  this dimensional dependence was subsequently improved to $e^{C n}$ in~\cite{machado2026height}. However, for high-dimensional applications, for instance in machine learning as suggested in~\cite{vesseron2026sample,machado2025quantitative}, this dimensional dependence is impractical. However, as we will see, the situation improves substantially when both $h_0$ and $h_1$ are log-concave, which is the natural setting when studying the geometry of the log-concave volume functional $\mathscr{J}$.

\subsection*{Strong concavity for log-concave densities}
We now specialize the discussion to log-concave densities, where the Prékopa--Leindler inequality admits a particularly natural formulation in terms of convex duality. In this setting, the Asplund interpolation becomes a linear interpolation of dual convex potentials, which will allow us to identify Prékopa--Leindler stability with a quantitative concavity property of the functional $\mathscr{J}$.
Given a convex potential $\psi:\Rsp^n\to\Rsp\cup\{\infty\}$ such that $e^{-\psi}$ is integrable, we associate to it its Gibbs density, its normalized Gibbs density, and its barycenter 
\begin{equation}\label{eq.gibbs}
    \varrho_\psi \eqdef e^{-\psi} 
    \qquad
    \text{ and } 
    \qquad 
    \bar \varrho_\psi \eqdef
    \frac{ e^{-\psi} }{ \int_{\mathbb{R}^n}  e^{-\psi} }, 
    \qquad  m_{\varrho_{\psi}} = \int_{\mathbb{R}^n} x\dd\bar{\varrho}_\psi(x).
\end{equation}
If $h_0 = \varrho_{\psi_0}$ and $h_1 = \varrho_{\psi_1}$, their \textit{Asplund interpolation} remains log-concave and is given by 
\begin{equation}\label{eq.asplund_interpolation}
    \varrho_{\psi_t}(z) 
    \eqdef 
    \sup_{
        z = (1-t)x + t y
    }
    \varrho_{\psi_0}(x)^{1-t} 
    \varrho_{\psi_1}(y)^{t} 
    \quad 
    \text{ where }
    \psi_t 
    \eqdef 
    ((1-t)\psi_0^* + t\psi_1^*)^*,
\end{equation}
where $\psi^*$ stands for the Legendre transform of $\psi$. Writing $\varphi_i = \psi_i^*$, this means that $\psi_t=\varphi_t^*$ where $\varphi_t \eqdef (1-t)\varphi_0+t\varphi_1$, showing that Asplund interpolation becomes linear in term of the dual potential. In particular, the Prékopa--Leindler inequality expresses precisely the concavity of $\mathscr{J}$ along line segments in the space of dual convex potentials.

Our first contribution is a quantitative strengthening of this concavity statement. More precisely, we show that in the log-concave setting the constant in \eqref{eq:stab-pl-general} grows only quadratically with the dimension, considerably improving on the previously known exponential dependence.

\begin{theorem}[Strong concavity of $\mathscr{J}$]\label{thm.strong_concavity}
    For any pair of convex functions $\varphi_0, \varphi_1$ such that $-\infty < \mathscr{J}(\varphi_i) < +\infty$ for $i = 0,1$, it holds that 
    \[
        \begin{aligned}
            \log(1 + \dPL(\rho_{\psi_0},\rho_{\psi_1},t)) 
            =&
            \mathscr{J}(\varphi_t)
            - (1-t) \mathscr{J}(\varphi_0)
            - t \mathscr{J}(\varphi_1)
            \\
            &\qquad \ge 
            \frac{t(1-t)}{C_{\rm PL}(n)} 
            \norm{
                \bar \varrho_{\psi_0}(\cdot + m_{\varrho_{\psi_0}}) - 
                \bar \varrho_{\psi_1}(\cdot + m_{\varrho_{\psi_1}}) 
            }_{L^1(\mathbb{R}^n)}^2,
        \end{aligned}
    \]
    where $\psi_i = \varphi_i^*$ and  $C_{\rm PL}(n) = C n^2$ with a universal constant $C = \frac{1813^2}{2}(1+C_{\rm KLS})$, see~\eqref{eq.CPL_bound}.  
\end{theorem}

A direct consequence of this, and associated with the second variation of the functional $\mathscr{J}$~\cite{cordero2012interpolations}, is a stronger version of the quantitative Brascamp-Lieb inequality~\cite{brascamp1976extensions,machado2025quantitative} which states that for a log-concave probability measure $\varrho_\varphi$ and $f \in L^2(\varrho_\varphi)$ locally Lipschitz 
\[
    \delta_{\textrm{BL}}(f;\varrho_\varphi) 
    \eqdef 
    \int_{\mathbb R^n}\inner{(D^2\varphi)^{-1}\nabla f, \nabla f} \dd \varrho_\varphi 
    - 
    \textrm{Var}_{\varrho_\varphi}(f)
    \ge 0.
\]
\begin{corollary}
    Let $\varphi:\mathbb R^n\to\mathbb R\cup\{+\infty\}$ be a lower semicontinuous convex function such that $\varrho_\varphi \in \mathscr{P}(\R^n)$. For every locally Lipschitz function
$f \in L^2(\varrho_\varphi)$, set
\[
    a_f
    \eqdef 
    \int_{\mathbb R^n}
    x\bigl(f(x)-\mathbb E_{\varrho_\varphi}f\bigr)
    \dd\varrho_\varphi(x).
\]
Then
\[
    \norm{
        f- (a_f\cdot\nabla\varphi + \mathbb E_{\varrho_\varphi}f)
    }_{L^1(\varrho_\varphi)}
    \le
    \sqrt{
        \frac{C_{\mathrm{PL}}(n)}{4}
    }\,
    {\delta_{\mathrm{BL}}(f;\varrho_\varphi)}^{1/2}. 
\]
\end{corollary}
As the proof of the above corollary is a direct simplification of~\cite{machado2025quantitative}, we shall skip it. We stress that not only the assumptions are less restrictive than previously, but we obtain a constant linear in $n$ thanks to Theorem~\ref{thm.strong_concavity} and $a_f$ is now explicit, which was one of the shortcomings of the previous result. 

\subsection*{First variation of the log-concave volume and moment measures}
One of the most important applications of this strong concavity principle then becomes the quantitative stability of the \textit{moment measure problem}. The first variation of the log-concave volume $\mathscr{J}$ has been extensively studied in recent years, notably by Rotem~\cite{rotem2022surface,rotem2023anisotropic}. Given any function $\phi:\Rsp^n\to \Rsp\cup\{+\infty\}$ in the domain of $\mathscr{J}$ and a perturbation $v \in \mathscr{C}_b(\mathbb{R}^n)$, defining $\varphi_t = \varphi + t v$, it can be shown that the first variation of $\mathscr{J}$ along this curve is given by
\begin{equation}\label{eq.first_variation}
    \left.
    \frac{\dd}{\dd t}\right|_{t = 0}
    \mathscr{J}(\varphi_t) =
    \int_{\mathbb{R}^n} v \dd \mu_{\psi},
    \qquad
    \text{ where } 
    \mu_\psi 
    \eqdef 
    {(\nabla\psi)}_\sharp \bar \varrho_{\psi}. 
\end{equation}
The probability measure $\mu_\psi$ is be called the  \emph{moment measure} associated to the convex potential $\psi = \varphi^*$. This variational identity shows that moment measures play a role similar to the surface area measures in convex geometry \cite{falah2026functional}. Following the famous Minkowski problem from convex geometry~\cite{huang2025minkowski,boroczky2025isoperimetric,boroczky2026quantitative}, it then becomes natural to ask which probability measures $\mu$ can be written as $\mu = \mu_\psi$ for some convex potential $\psi$. 

This was answered by Cordero-Erausquin and Klartag~\cite{cordero2015moment}, and later by Santambrogio~\cite{santambrogio2016dealing} via optimal transport. We also refer to the recent study on the functional Minkowski problem~\cite{falah2026functional}. This representation exists with a unique essentially continuous potential $\psi_\mu$, if and only if $\mu$ is centered and is not concentrated on any proper hyperplane of $\mathbb{R}^n$. Their approach goes through the following variational problem 
\begin{equation}\label{eq.intro_moment_variational}
    \sup_{\varphi \text{ convex }}
    \mathscr{J}_\mu(\varphi)
    \eqdef
    \mathscr{J}(\varphi) - \int_{\mathbb{R}^n} \varphi \dd \mu.
\end{equation}
If $\varphi$ is a maximizer of this problem, then the first variation formula above implies that $\mu_{\varphi^*} = \mu$. In~\cite{machado2025quantitative,bonnet2026quantitative}, the quantitative Prékopa--Leindler inequality was used to show that the Gibbs measures $\varrho_\mu \eqdef \bar\varrho_{\psi_\mu}$ are stable with respect to perturbations of $\mu$ in the Wasserstein distance $W_1$, with stability constants inheriting the dimensional dependence of~\cite{figalli2025sharp}. In the present work we are interested in the stability of both Gibbs measures and \textit{moment maps} $\mu \mapsto \nabla \psi_\mu$, with an explicit and polynomial dependence on the dimension.

The main novelty of the present work is to study the \textit{Bregman divergence} and \textit{symmetric Bregman divergence} of the functional $\mathscr{J}$, defined for two Lipschitz functions as
\begin{align}
    \mathcal{B}(\varphi_0, \varphi_1)
    &\eqdef
    \mathscr{J}(\varphi_0) - \mathscr{J}(\varphi_1) +
    \langle \mu_{\psi_0}, \varphi_1 - \varphi_0 \rangle, \label{eq.Bregman_definition}\\
    \mathcal{S}(\varphi_0, \varphi_1)
    &\eqdef
    \mathcal{B}(\varphi_0, \varphi_1) + \mathcal{B}(\varphi_1, \varphi_0)
    =
    \langle \mu_{\psi_0} - \mu_{\psi_1}, \varphi_1 - \varphi_0 \rangle.
\end{align}
where $\psi_i \eqdef \varphi_i^*$. Since moment measures are the first variation of $\mathscr{J}$, these quantities measure the change in the slope of this functional, and they are naturally adapted to the moment measure problem. Indeed, if $\psi_\mu = \varphi_\mu^*$ is the moment potential of $\mu$, then $\mathcal{B}(\varphi_\mu, \varphi) = \mathscr{J}_\mu(\varphi_\mu) - \mathscr{J}_\mu(\varphi)$ is exactly the suboptimality gap in~\eqref{eq.intro_moment_variational}, while for two measures $\mu, \nu$
\[
    \mathcal{S}(\varphi_\mu, \varphi_\nu)
    = 
    \langle \mu - \nu, \varphi_\nu - \varphi_\mu \rangle
\]
is controlled by $W_1(\mu,\nu)$ through the Kantorovich--Rubinstein duality, as soon as the dual potentials are Lipschitz. As a result, any \textit{coercivity} estimate bounding $\mathcal{B}$ or $\mathcal{S}$ from below by a distance between $\psi_0$ and $\psi_1$ translates into a stability estimate for the moment measure problem in this distance. All the results of the present work are consequences of such estimates, each coming from a different source of coercivity.

\subsection*{Strong concavity implies stability of Gibbs measures}
The first source of coercivity is the strong concavity of $\mathscr{J}$ given by the theorem above. Indeed, dividing its estimate by $t$ and letting $t \to 0$, the first variation formula~\eqref{eq.first_variation} (\cite{rotem2023anisotropic}) gives
\[
    \mathcal{B}(\varphi_0, \varphi_1)
    \ge 
    \frac{1}{C_{\rm PL}(n)}
    \norm{
        \bar \varrho_{\psi_0}(\cdot + m_{\varrho_{\psi_0}}) -
        \bar \varrho_{\psi_1}(\cdot + m_{\varrho_{\psi_1}})
    }_{L^1(\mathbb{R}^n)}^2.
\]
Since the coercivity constant above is explicit and quadratic in the dimension, this estimate is now much more informative.

This suggests applying this estimate to the moment potentials associated with $\mu,\nu$ to obtain a stability estimate, but this cannot by itself give a stability estimate since the hypothesis of not being concentrated in a hyperplane must be made quantitative. As done in~\cite{machado2025quantitative,bonnet2026quantitative}, this can be achieved by bounding the following quantities
\[
 M_1(\mu)=\int_{\mathbb R^n}|y|\,\dd\mu(y),
 \qquad
 \Theta(\mu)=\inf_{\theta\in\mathbb S^{n-1}}
              \int_{\mathbb R^n}|\theta\cdot y|\,\dd\mu(y),
\]
which give a measure of non-concentration for the target measure $\mu$. 

\begin{theorem}[see Theorem~\ref{th:stability-gibbs}]
Let $\mu,\nu$ be centered probability measures with finite first
moment, neither of which is concentrated on a hyperplane, and assume
that $\Theta(\mu),\Theta(\nu)\geq\vartheta>0$ and
$M_1(\mu),M_1(\nu)\leq M$. Then
\begin{align*}
 \norm{\varrho_\mu-\varrho_\nu}_{L^1(\mathbb R^n)}
 &\leq C_{\varrho,L^1}
 \Bigg\{W_1(\mu,\nu)\Bigg[
 \log\frac{2eM}{\vartheta}
 +\frac1n\log\frac{64M}{W_1(\mu,\nu)}
 \Bigg]\Bigg\}^{1/2},\\
 W_1(\varrho_\mu,\varrho_\nu)
 &\leq C_{\varrho,W_1}
 \Bigg\{W_1(\mu,\nu)\Bigg[
 \log\frac{2eM}{\vartheta}
 +\frac1n\log\frac{64M}{W_1(\mu,\nu)}
 \Bigg]\Bigg\}^{1/2},
\end{align*}
where
$
 C_{\varrho,L^1}
 =c_1\frac{n^{3/2}}{\sqrt\vartheta}$, 
$
 C_{\varrho,W_1}
 =c_2\frac{n^2}{\vartheta^{3/2}},
$
and $c_1,c_2>0$ are universal constants.
\end{theorem}
Besides the good dimensional properties of these estimates, the fact that the translations in Theorem~\ref{thm.strong_concavity} can be taken to be the ones that make both Gibbs measures centered gives a further strengthening in comparison to the previous literature, which had no information on the translations.  

\subsection*{Duality gaps implies stability of moment maps}

While the strong concavity of $\mathscr{J}$ only gives information on the Gibbs measures, our second source of coercivity comes instead from the Fenchel--Young inequality. A direct computation shows that 
\[
    \mathcal{B}(\varphi_0, \varphi_1)
    +
    \Ent(\bar\varrho_{\psi_0} | \bar\varrho_{\psi_1})
    = 
    \int_{\mathbb{R}^n}
    \Big(
        \psi_1(x) + \psi_1^*(\nabla \psi_0(x)) - x\cdot \nabla \psi_0(x)
    \Big)
    \dd \bar\varrho_{\psi_0}(x),
\]
where $\Ent$ denotes the relative entropy, and the integrand is the duality gap in the Fenchel--Young inequality, which vanishes if and only if $\nabla \psi_0(x) \in \partial \psi_1(x)$. This is the analogue for $\mathscr{J}$ of the observation made recently by Mérigot~\cite{merigot2026sharp} for the Kantorovich functional to deduce the sharp stability of Brenier maps. Combining it with Carlier's remainder version of the Fenchel--Young inequality~\cite{carlier2023fenchel} and an estimate of the singular set of convex functions from~\cite{carlier2025quantitative}, we show the following.
\begin{theorem}[see Theorem~\ref{thm.control_Bregman}]
    Let $\varphi_0, \varphi_1$ be convex potentials such that $\mathscr{J}(\varphi_0)$ and $\mathscr{J}(\varphi_1)$ are finite, and such that $\psi_0=\varphi_0^*$ and $\psi_1=\varphi_1^*$ are $L$-Lipschitz. Then
    \begin{align*}
        \mathcal{B}(\varphi_0, \varphi_1)
        &\ge
        \frac{1}{C_{\mathcal{B}}} \norm{\nabla \psi_0 - \nabla \psi_1}_{L^2(\bar\varrho_{\psi_0})}^4
        -
        \Ent(\bar\varrho_{\psi_0}|\bar\varrho_{\psi_1}),
        \\
        \mathcal{S}(\varphi_0, \varphi_1)
        &\ge
        \frac{1}{C_{\mathcal{B}}} \norm{\nabla \psi_0 - \nabla \psi_1}_{L^2(\varrho_{1/2})}^4
        -
        \Ent(\bar\varrho_{\psi_0}|\bar\varrho_{\psi_1})
        -
        \Ent(\bar\varrho_{\psi_1}|\bar\varrho_{\psi_0}),
    \end{align*}
    where $C_{\mathcal{B}} = \frac{13824L^4}{\pi}$ and $\varrho_{1/2} \eqdef \frac{\bar\varrho_{\psi_0} + \bar\varrho_{\psi_1}}{2}$.
\end{theorem}
In this case, the hypothesis of the moment potential $\psi_\mu$ being $L$-Lipschitz can be enforced if we consider $\mu$ supported in the ball $\overline{B_L(0)}$. This leads to the first quantitative stability result for moment maps, for measures in the class
\[
    \mathcal{K}_{L,\vartheta}
    \eqdef
    \left\{
        \mu \in \mathscr{P}_1(\mathbb{R}^n)
        :
        \begin{array}{c}
             \mu \text{ is centered} \\
             \Theta(\mu) \ge \vartheta,\ \supp \mu \subset \overline{B_L(0)}
        \end{array}
    \right\}.
\]
\begin{theorem}[see Theorem~\ref{thm.stability_moment_maps_Rn}]
Let $\mu,\nu\in\mathcal K_{L,\vartheta}$, and let $\psi_\mu,\psi_\nu$ denote the corresponding unique moment potentials such that $\varrho_\mu, \varrho_\nu$ are centered at the origin. Set $\rho=(\varrho_\mu+\varrho_\nu)/2$. Then it holds that
\[
\|\nabla\psi_\mu-\nabla\psi_\nu\|_{L^2(\rho)}
\leq
C_{\nabla\psi,L^2}
\Bigg\{
W_1(\mu,\nu)\Bigg[
\log\frac{2eL}{\vartheta}
+\frac1n\log\frac{64L}{W_1(\mu,\nu)}
\Bigg]\Bigg\}^{1/8},
\]
where
$
 C_{\nabla\psi,L^2}
 =c_3\frac{n^{3/8}L^{5/4}}{\vartheta^{3/8}},
$
and $c_3>0$ is a universal constant.
\end{theorem}

\subsection*{The Gradient Ascent for Moment Measures Algorithm (GAMMA)}

In the sequel, we propose an iterative algorithm to compute the moment measure representation in a fixed compact and convex domain $\Omega \subset \mathbb{R}^n$. In other words, given $\mu \in \mathscr{P}(\Omega)$ we seek $\psi$ such that 
\[
    \mu = {(\nabla \psi)}_\sharp 
    \left(
        \varrho_\psi \mres \Omega
    \right).
\]
Following the seminal work~\cite{cordero2015moment}, to compute the moment measure representation associated with $\mu$, it suffices to maximize the analogue of~\eqref{eq.intro_moment_variational} in $\Omega$
\[
    \sup_{\varphi \in \mathscr{C}(\Omega)}
    \mathscr{J}_\mu(\varphi) 
    \eqdef 
    \log \int_\Omega e^{-\varphi^*}\dd x  - \int_{\Omega}\varphi \dd \mu. 
\]
If $\varphi$ is a maximizer, then, setting $\psi = \varphi^*$, we have $\mu_\psi = \mu$. 

Therefore, the \textit{Gradient Ascent for Moment Measures Algorithm (GAMMA)} consists of approximating $\varphi_\mu$ by taking gradient ascent steps. While the moment measure $\mu_\psi$ gives the first variation of $\mathscr{J}$ at $\varphi$, with $\psi = \varphi^*$, the ascent direction depends on a choice of topology. This idea was first exploited in~\cite{jacobs2019solving}, and later in~\cite{jacobs2020fast} for optimal transport problems. As in these works, using the $H^{-1}(\Omega)$ topology we consider ascent directions obtained via the Poisson equation: given  $\varphi_k$ and $\psi_k = \varphi_k^*$ take the solution to
\begin{equation}\label{eq.intro_GAMMA_Poisson}
    -\Delta u_k = \mu_{\psi_k} - \mu,
\end{equation}
with Neumann boundary conditions, and $\eta > 0$, the update step becomes 
\[
    \begin{cases}
        \varphi_{k + 1} 
        \eqdef \varphi_k + \eta u_k,& 
        \text{ where $u_k$ solves~\eqref{eq.intro_GAMMA_Poisson}},\\ 
        \psi_{k+1} 
        \eqdef \varphi_{k + 1}^*.
    \end{cases}
\]

Our first contribution on the understanding of this scheme regards the regularity of iterates. In Theorem~\ref{thm.wellposedness_algorithm}, we show that, assuming for instance that $\mu$ has a density in $L^p(\Omega)$ for all $1 \le p < +\infty$, the update steps of this algorithm $(\varphi_k, u_k)$ remain in the Sobolev space $W^{2,p}(\Omega)$ for all $1 < p < +\infty$. In Theorem~\ref{thm.convergence_algorithm}, we capitalize on these results to show that the obtained sequence of approximations $\mu_{\psi_k}$ converges to $\mu$ in $W_1$. We prove this result in one dimension, and give a conditional convergence result for $n\ge 2$, assuming that for sufficiently large $k$ the sequence $\psi_k$ remains uniformly strongly convex. This additional assumption is a reasonable property to expect, since we know from~\cite[Thm.~5.10]{machado2025quantitative} that the moment potential is indeed strongly convex when, for instance, $\mu \propto e^{-V}$ with $D^2 V \le \Lambda \id$. This property is also observed in the numerical experiments of Section~\ref{sec.numerical_experiments}.

\section*{Acknowledgments}
J.M.M. was funded by the European Union (ERC, Optinfinite, 101201229). The views and opinions expressed are, however, of the author(s) only and do not necessarily reflect those of the European Union or the European Research Council Executive Agency. Neither the European Union nor the granting authority can be held responsible for them.

Q.M acknowledges the support from the Agence nationale de la recherche, through the PEPR PDE-AI project (ANR-23-PEIA-0004)

J. P. G. R.  was supported by the FCT through project SHADE
(2023.17881.ICDT), DOI \texttt{10.54499/}\allowbreak
\texttt{2023.17881.ICDT}. He was also supported  by FAPERJ through  JCNE grant
no.~SEI-260003/\allowbreak020475/2025, and by Instituto Serrapilheira through
grant Serra-R-2510-59765.

We warmly thank Anna Korba for reading a preliminary version of this manuscript and for her comments, and Flavien Léger for helping with the implementation of a preliminary version of GAMMA using the API for the back-and-forth method for classical optimal transport. 

\section*{Statement of LLM and human contributions}

A first version of this work was essentially written without the use of Large Language Models, with the exception of minor argument fixes and literature research. The authors eventually realized that a preliminary argument for the Gibbs measures stability that was crafted to bypass the stability of Prékopa--Leindler could be strengthened to provide a general stability version of this inequality with the quadratic dimensional dependence. Inspired by the level set approach of previous works, the authors had the idea of the integral level set approach developed in Section~\ref{subsec.integral_level_set} around the layer-cake and coarea formulas. A frontier LLM model was used to obtain a preliminary version of Lemmas~\ref{lem.inward_normal_comparison},\ref{lem.escape_estimate} and partially of~\ref{lem.weighted_trace_separated}. After this, LLMs where extensively used to keep track of the constants in the many different working versions of the manuscript. They were also used to proofread the work and polish our arguments. The final manuscript was human written, with the exception of the correction of typographical errors and the confection of the images. The authors take full responsibility for the mathematical contents' correctness herein. 

\section{Strong concavity and dimensional stability of the Prékopa--Leindler inequality}\label{sec.setup}

This section is devoted to the proof of Theorem~\ref{thm.strong_concavity}, the first coercivity property of the landscape of $\mathscr{J}$. Given two log-concave $\varrho_{\psi_0}$ and $\varrho_{\psi_1}$ functions, normalized to be probability measures
\begin{equation}\label{eq.mass_normalization}
  \int_{\R^n}\varrho_{\psi_0} \dd x = \int_{\R^n}\varrho_{\psi_1} \dd x =1,
\end{equation}
we can consider two natural interpolations. The first one, being the Asplund interpolation defined as in~\eqref{eq.asplund_interpolation}
\[
    \varrho_{\psi_t} = e^{-\psi_t} \text{ where } 
    \psi_t \eqdef ((1-t)\psi_0^* + t\psi_1^*)^*
\]
that naturally encodes the concavity of $\mathscr{J}$. The second, coming from optimal transport theory, known as the~\textit{displacement interpolation}, is defined via the Brenier map $\nabla \Phi$ transporting them $(\nabla \Phi)_\sharp \varrho_{\psi_0} = \varrho_{\psi_1}$, which satisfies the Monge--Ampère equation
\begin{equation}\label{eq.Monge_Ampere}
 \varrho_{\psi_1}(\nabla\Phi(x))\det D^2\Phi(x)=\varrho_{\psi_0}(x).
\end{equation}
Introducing the notation $\varrho_0 \eqdef \varrho_{\psi_0}$ and $\varrho_1 \eqdef \varrho_{\psi_1} $, we define the displacement interpolation as
\begin{equation}\label{eq.wasserstein_interpolation}
 M_t=(1-t)\id+t\nabla\Phi,
 \qquad
 \varrho_t \eqdef (M_t)_\sharp \varrho_0,
\end{equation}
so that $M_t$ is injective for $0<t<1$ by monotonicity of $\nabla\Phi$. While displacement interpolation has the nice property of preserving the mass, it may break the log-concave geometry, see~\cite{santambrogio2016convexity}, while the Asplund interpolation $\varrho_{\psi_t}$ remains log-concave by construction.

Our estimates rely on universal bounds on the Poincaré constant of isotropic log-concave measures. For a probability measure $\mu$, $\CP(\mu)$ refers to the $L^2$ Poincaré constant:
\begin{equation}\label{eq.L2_Poincare_definition}
 \operatorname{Var}_\mu(u)
 \leq \CP(\mu)\int_{\mathbb{R}^n}|\nabla u|^2\,\dd\mu.
\end{equation}
The KLS conjecture~\cite{kannanits1995isoperimetric} predicted a dimension-free bound for this constant whenever $\mu$ is isotropic
\begin{equation}
  C_{\rm KLS}
  \eqdef
  \sup\left\{C_{\mathsf P}(\mu):
  \mu\text{ is an isotropic log-concave probability on }\R^n\right\} \le 25
  \label{eq.isotropic_Poincare_profile}
\end{equation}
which was recently proved independently in~\cite{bizeul2026kls,balasubramanian2026dimensionfree}. For the proof of Theorem~\ref{thm.strong_concavity} we first prove an estimate in the $W_1$ distance.

\begin{proposition}[Translated $W_1$ stability]
\label{thm.dimension_explicit_PL_W1}\label{prop.first_order_midpoint_W1}
Assume~\eqref{eq.mass_normalization}, and consider the normalized midpoint Asplund interpolation $\bar \varrho_{\psi_{1/2}}$. Then, if $\dPL(1/2)\leq1/n$, we have 
\begin{equation}\label{eq.main_W1_stability}
 W_1\big(\varrho_{\psi_0}\,\dd x,\varrho_{\psi_1}(\cdot-z)\,\dd x\big)
 \leq
 C_{\rm PL}^{W_1}
 \sqrt{\CP(\bar \varrho_{\psi_{1/2}})\log(1+\dPL(1/2))},
\end{equation}
where $z \eqdef m_{\varrho_{\psi_0}}-m_{\varrho_{\psi_1}}$ is the difference between the barycenters of $\varrho_{\psi_0}$ and $\varrho_{\psi_1}$, and $C_{\rm PL}^{W_1}\leq16\pi$.
\end{proposition}

Although $W_1$ expresses a weaker topology, it is an important intermediary result that allows for a sharper dimensional stability of moment maps, see Section~\ref{sec.stability_moment_maps}.

\subsection{Qualitative and quantitative comparison between Asplund and Wasserstein interpolations}\label{sec.cheeger_constant_asplund_interpolation}

We first observe that the classical transport proof of Pr\'ekopa--Leindler yields the stronger pointwise domination
$
 \varrho_t\le \varrho_{\psi_t},
$
see~\cite[Eq. (80)]{cordero2001riemannian}, but seems to not have been explored for a qualitative version. This argument can be traced back to the transport proof of the Brunn--Minkowski inequality, due to McCann~\cite{mccann1997convexity} using the Brenier map,
and Gromov~\cite{milman1986asymptotic}.

\begin{lemma}[Asplund dominates Wasserstein]
\label{lemma.output_dominates_geodesic}
Let $\varrho_{\psi_t}$ be the Asplund interpolation defined in~\eqref{eq.asplund_interpolation} and $\varrho_t$ be the Wasserstein interpolation~\eqref{eq.wasserstein_interpolation}
 then
$\varrho_t\leq \varrho_{\psi_t}$.
\end{lemma}

\begin{proof}
By the Monge--Amp\`ere equation for the interpolating map $M_t$,
we have
\begin{equation}\label{eq.rho_t_formula}
 \varrho_t(M_t(x))
 =\frac{\varrho_{\psi_0}(x)}{\det((1-t)I+tD^2\Phi(x))}.
\end{equation}
If $\lambda_1,\ldots,\lambda_n$ are the eigenvalues of
$D^2\Phi(x)$, the arithmetic--geometric mean inequality gives
\[
 \det\bigl((1-t)I+tD^2\Phi(x)\bigr)
 =\prod_{i=1}^n\bigl((1-t)+t\lambda_i\bigr)
 \geq\prod_{i=1}^n\lambda_i^t
 =\det D^2\Phi(x)^t.
\]
As a result, the change of variables above~\eqref{eq.rho_t_formula}
and the Pr\'ekopa condition give
\begin{align*}
 \varrho_t(M_t(x))
 &\leq \varrho_{\psi_0}(x)^{1-t}\left(\frac{\varrho_{\psi_0}(x)}{\det D^2\Phi(x)}\right)^t
 =\varrho_{\psi_0}(x)^{1-t}\varrho_{\psi_1}(\nabla\Phi(x))^t
 \leq \varrho_{\psi_t}(M_t(x)).
\end{align*}
The claim follows from the injectivity of $M_t$, coming from the monotonicity of $\nabla\Phi$.
\end{proof}

\begin{figure}[t]
 \centering
 \input{figure_asplund_wasserstein_interpolations.tex}
 \caption{The Asplund and Wasserstein interpolations have the same
 endpoints, while $\varrho_t\leq \varrho_{\psi_t}$ at every intermediate time.}
 \label{fig.Asplund_Wasserstein}
\end{figure}

While displacement interpolation preserves mass, Asplund interpolation may induce mass distortion given by the Prékopa--Leindler deficit. As pointed out in~\cite{figalli2025sharp,machado2026height}, to derive the general quantitative result, it suffices to prove it in the midpoint. So we set
\begin{equation}\label{eq.midpoint_map}
 M\eqdef \frac{\id+\nabla\Phi}{2},
 \qquad \psi \eqdef \psi_{1/2},
 \qquad \varrho \eqdef \varrho_{1/2} \leq \varrho_\psi.
\end{equation}
Since $\varrho$ has mass one, the full deficit is given by the total mass of the \textit{excess measure} $0 \le \xi \in \mathscr{M}_b(\mathbb{R}^n)$, defined as the remainder of the inequality~\eqref{eq.midpoint_map}
\begin{equation}\label{eq.excess_measure}
 \varrho_\psi=\varrho+\xi,
 \qquad \xi(\R^n)=\dPL.
\end{equation}

The spine of the quantitative estimate is to transport back $\varrho$ to $\varrho_0$ and $\varrho_1$, and use the same map to transport back also the excess $\xi$. While the natural candidate is to use the inverse midpoint map $M^{-1}$, it is defined only on the support of $\varrho_{1/2}$. So to transport the excess, we consider the following global extension given by a proximal operator~\cite{bauschke2017convex}
\begin{equation}\label{eq.T_prox}
 T_0(y)\eqdef \argmin_{x\in\R^n}
 \left\{\Phi(x)+\frac12|x-2y|^2\right\}
 =\prox_\Phi(2y), 
 \qquad 
 T_1\eqdef 2\id-T_0. 
\end{equation}
This is equivalent to applying the Hopf--Lax semigroup to $\Phi$,
which describes the evolution of Kantorovich potentials along
Wasserstein geodesics~\cite{ambrosio2021lectures}. 

\begin{figure}[ht]
 \centering
 % The mass distortion along Asplund interpolation is the Prekopa--Leindler deficit.
% Schematic picture in the space of nonnegative densities: the inner arc is the
% sphere of probability densities, which contains the Wasserstein geodesic
% (varrho_t), while the Asplund midpoint varrho_psi lies on the sphere of
% radius 1 + delta_PL. The maps T_0 and T_1 send varrho exactly onto the endpoints;
% being mass preserving, they send varrho_psi to the outer sphere, at
% distance delta_PL from varrho_0 and varrho_1 respectively.
\begin{tikzpicture}[
  scale=0.8,
  sphere/.style={draw=black!30,line width=.55pt},
  wasserstein/.style={draw=black!85,line width=1.05pt},
  asplund/.style={draw=black!55,line width=1.3pt},
  maparrow/.style={-{Latex[length=4.2pt,width=3.2pt]},draw=black!62,line width=.7pt,dash pattern=on 2.4pt off 1.6pt},
  gap/.style={{Bar[width=4pt]}-{Bar[width=4pt]},draw=black!70,line width=.5pt},
  pt/.style={circle,fill=black,inner sep=1.25pt},
  ptopen/.style={circle,draw=black,fill=white,line width=.6pt,inner sep=1.2pt},
  lbl/.style={font=\scriptsize}
]
\def\ri{3.2}
\def\ro{4.5}

% The two mass spheres.
\draw[sphere] (22:\ri) arc (22:158:\ri);
\draw[sphere] (22:\ro) arc (22:158:\ro);
\node[lbl,anchor=north,text=black!60] at (22:\ri) {$\partial B_{L^1}(0,1)$};
\node[lbl,anchor=north,text=black!60] at (22:\ro) {$\partial B_{L^1}(0,1+\dPL)$};

% Points.
\coordinate (r0) at (138:\ri);
\coordinate (r1) at (42:\ri);
\coordinate (rm) at (90:\ri);
\coordinate (am) at (90:\ro);
\coordinate (Ta) at (143:\ro);
\coordinate (Ra) at (37:\ro);

% Wasserstein geodesic, contained in the sphere of probability densities.
\draw[wasserstein] (r0) arc (138:42:\ri);

% Asplund interpolation, which leaves the sphere and touches the outer one.
\draw[asplund] (r0) to[out=72,in=180] (am) to[out=0,in=108] (r1);

% Inverse midpoint maps: straight arrows departing from the two midpoints.
\draw[maparrow,shorten >=2.2pt] (rm) -- (r0) node[pos=.45,below,lbl] {$T_0$};
\draw[maparrow,shorten >=2.2pt] (rm) -- (r1) node[pos=.45,below,lbl] {$T_1$};
\draw[maparrow,shorten >=2.2pt] (am) -- (Ta) node[pos=.45,above,lbl] {$T_0$};
\draw[maparrow,shorten >=2.2pt] (am) -- (Ra) node[pos=.45,above,lbl] {$T_1$};

% Mass gaps, all equal to the deficit.
\draw[gap] ($(rm)+(.28,0)$) -- ($(am)+(.28,0)$) node[midway,right,lbl] {$\dPL$};
\draw[gap] ($(r0)!-.0!(Ta)+(-.22,-.12)$) -- ($(Ta)+(-.22,-.12)$)
  node[midway,anchor=north east,lbl,inner sep=1.5pt] {$\dPL$};
\draw[gap] ($(r1)+(.22,-.12)$) -- ($(Ra)+(.22,-.12)$)
  node[midway,anchor=north west,lbl,inner sep=1.5pt] {$\dPL$};

% Dots and labels.
\node[pt] at (r0) {};
\node[pt] at (r1) {};
\node[pt] at (rm) {};
\node[pt] at (am) {};
\node[ptopen] at (Ta) {};
\node[ptopen] at (Ra) {};
\node[lbl,anchor=north west] at ($(r0)+(.02,-.04)$) {$\varrho_0=\varrho_{\psi_0}$};
\node[lbl,anchor=north east] at ($(r1)+(-.02,-.04)$) {$\varrho_1=\varrho_{\psi_1}$};
\node[lbl,anchor=south east] at ($(rm)+(-.04,.03)$) {$\varrho$};
\node[lbl,anchor=south] at ($(am)+(0,.08)$) {$\varrho_\psi$};
\node[lbl,anchor=south east] at ($(Ta)+(-.04,.04)$) {${(T_0)}_\sharp\varrho_\psi=\varrho_0+{(T_0)}_\sharp\xi$};
\node[lbl,anchor=south west] at ($(Ra)+(.04,.04)$) {${(T_1)}_\sharp\varrho_\psi=\varrho_1+{(T_1)}_\sharp\xi$};
\end{tikzpicture}
 \caption{The maps $T_0$ and $T_1$ send the Wasserstein midpoint exactly
 to the endpoints, while carrying the same excess mass $\dPL$.}
 \label{fig.inverse_midpoint_maps}
\end{figure}
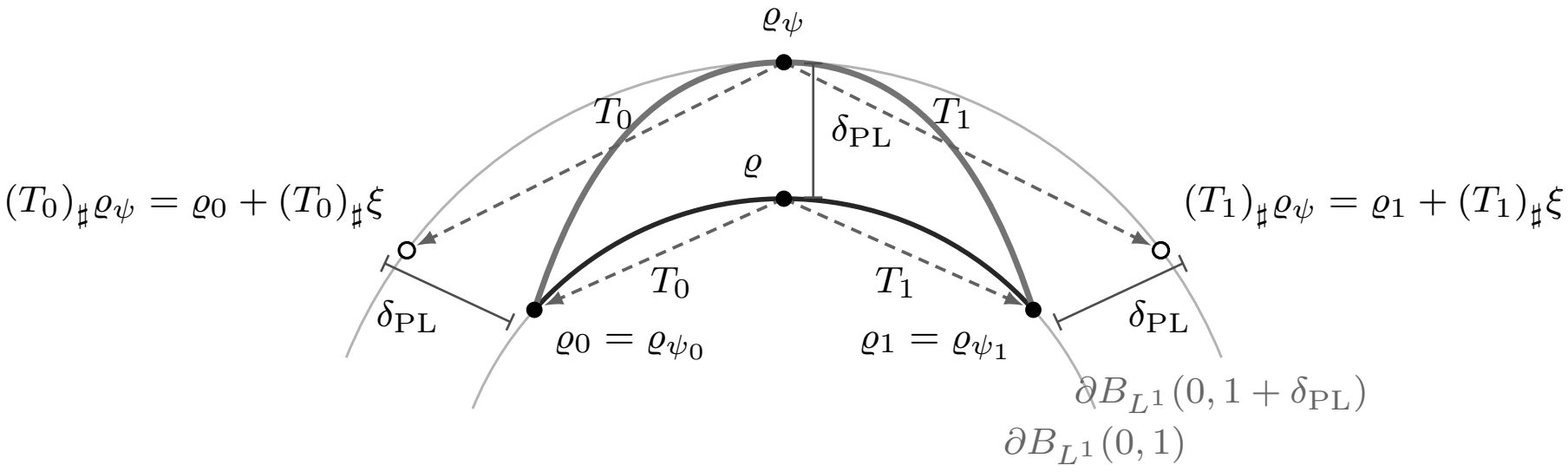
A simple computation using the identities in Proposition~\ref{prop.endpoint_maps} below gives
\begin{equation}
  {(T_i)}_\sharp\varrho = \varrho_i \leq {(T_i)}_\sharp\varrho_\psi ,
 \qquad
 i = 0,1., \quad \text{ for } i = 0,1.
\end{equation}

\begin{proposition}\label{prop.endpoint_maps}
On the midpoint image the following identities hold
\begin{enumerate}[label=\textup{(\roman*)}, itemsep=0.6em, topsep=0.6em]
 \item $T_0(M(x))=x$ and $T_1(M(x))=\nabla\Phi(x)$;
 \item $DT_0(M(x))=2(I+D^2\Phi(x))^{-1}$ and $DT_1(M(x))=2D^2\Phi(x)(I+D^2\Phi(x))^{-1}$;
 \item $\Lip(T_i-\id)\leq1$ and $0\leq DT_i\leq2I$ almost everywhere, for $i = 0,1$.
\end{enumerate}
\end{proposition}
\begin{proof}
The optimality condition in~\eqref{eq.T_prox} is $2y=x+\nabla\Phi(x)$; this proves the endpoint identities in item~(i), and differentiation gives item~(ii).

For the global estimate, we recall first that an operator $P$ is said to be non-expansive if 
\begin{equation}\label{eq.non_expansive_def}
  \norm{P x - P y} \le \norm{x - y}, \text{ for all } x,y.
\end{equation}
It is firmly non-expansive if it satisfies the stronger inequality
\begin{equation}\label{eq.firmly_nonexpansive_def}
  \norm{P x - P y}^2
  + 
  \norm{(P - \id)x - (P - \id) y}^2
  \le \norm{x - y}^2, \text{ for all } x,y,
\end{equation}
see~\cite[Chapter 4]{bauschke2017convex}. In fact, it can be shown that $P$ is firmly non-expansive if and only if $2P - \id$ is non-expansive~\cite[Prop.~4.4]{bauschke2017convex}. In addition, the proximal operator of a convex function $\prox_\Phi$ can be shown to be firmly non-expansive~\cite[Prop.~12.28]{bauschke2017convex}. Hence, setting $P=\prox_\Phi$ we have that $2P-\id$ is non-expansive. Since $T_0(y)=P(2y)$ and $T_1-\id=-(T_0-\id)$, we have for $i = 0,1$
\begin{align*}
 2\big[(T_i(y_1)-y_1)-(T_i(y_0)-y_0)\big]
 &=\pm\big[(2P-\id)(2y_1)-(2P-\id)(2y_0)\big],
\end{align*}
which proves $\Lip(T_i-\id)\leq1$ from~\eqref{eq.non_expansive_def}. 
\end{proof}

This change of variables also explains why the inverse midpoint map is stable without any upper bound on $D^2\Phi$. The quantitative versions of Gromov's argument~\cite{figalli2010mass,figalli2009refined}, and the subsequent improvements of the dimensional dependence~\cite{segal2012remark,kolesnikov2022local}, use the Brenier map $\nabla\Phi$ directly. This works there because both densities are uniform, so the Monge--Ampère equation implies that $\det D^2\Phi$ is constant. For general log-concave densities the deficit gives no control on the eigenvalues of $D^2\Phi$. Instead, from the identity
\begin{equation}\label{eq.Cayley_transform}
 DT_0(M(x))-I
 =(I-D^2\Phi(x))(I+D^2\Phi(x))^{-1},
\end{equation}
any eigenvalue $\lambda\in[0,\infty)$ of $D^2\Phi$ becomes
$(1-\lambda)/(1+\lambda)\in[-1,1]$. Not only is this change of variables
crucial to the full scope of Prékopa--Leindler stability, it also improves by a factor $\sqrt n$ the corresponding estimate for convex bodies~\cite{segal2012remark,kolesnikov2022local}; see
Proposition~\ref{prop.sharp_midpoint_energy} below.

Keeping the Jacobian in the proof of Lemma~\ref{lemma.output_dominates_geodesic} produces a quantitative remainder: 
\begin{align}
 1
 &=\int_{\R^n}\varrho_{0}(x)\,\dd x
 =\int_{\R^n}\sqrt{\varrho_{0}(x)}\sqrt{\varrho_{1}(\nabla\Phi(x))}
       \sqrt{\det D^2\Phi(x)}\dd x \notag\\
 &\leq\int_{\R^n}\varrho_\psi(M(x))
       \sqrt{\det D^2\Phi(x)}\,\dd x 
 =
%  \int_{M(\R^n)}
%   \varrho_\psi(y)\sqrt{\det D^2\Phi(T_0(y))}\det DT_0(y)\,\dd y\notag\\
%  &=
 \int_{M(\R^n)}
  \varrho_\psi(y)\sqrt{\det DT_1(y)\det DT_0(y)}\,\dd y.\notag
%\label{eq.exact_chain_endpoint}
\end{align}
% where we have made the change of variables $y=M(x)$, so that $x=T_0(y)$, and from
% $T_1(M(x))=\nabla\Phi(x)$ we obtain
% $
%  DT_1(y)=D^2\Phi(T_0(y))DT_0(y).$

Consequently the weight $w$ multiplying the last integral above is given by
\begin{equation}\label{eq.w_definition}
  w(y)=\sqrt{\det DT_0(y)\det DT_1(y)}
  =\sqrt{\det DT_0(y)\det(2I-DT_0(y))}.
\end{equation}
The spectral bounds in item~(iii) of Proposition~\ref{prop.endpoint_maps} give the sharper pointwise estimate between the interpolations
\begin{equation}\label{eq.w_bounds}
  0\leq w\leq1 \quad \text{ and } \quad \varrho \le w\, \varrho_\psi ,
\end{equation}
so that $w$ is exactly the gap between the Asplund and the volume-preserving Wasserstein interpolations.

\begin{proposition} \label{prop.sharp_midpoint_energy}
For $i = 0,1$, the inverse midpoint maps satisfy
\begin{equation}\label{eq.sharp_midpoint_energy_bounds}
  \int_{\R^n}\norm{DT_i-I}_{\HS}\,\dd\varrho_\psi
  \leq\sqrt{2\log(1+\dPL)}+\sqrt n\,\dPL.
\end{equation}
\end{proposition}

\begin{proof}
Let $\lambda_1,\ldots,\lambda_n\in[-1,1]$ be the eigenvalues of $DT_0-I$, so that ${(1 - \lambda_k)}_{k = 1}^n$ and ${(1 + \lambda_k)}_{k = 1}^n$ are the eigenvalues of $DT_1$ and $DT_0$, respectively. As a result
\[
  \begin{aligned}
    \norm{DT_i-I}_{\HS}^2=\sum_k \lambda_k^2, 
    \quad \text{ and } \quad 
    w=\left(\prod_{k=1}^n(1-\lambda_k^2)\right)^{1/2}.
  \end{aligned}
\]
Using $\log(1-t)\leq-t$ for $0\leq t<1$, we obtain the pointwise estimate
\begin{equation*}
    \log w 
    = 
    \frac{1}{2}\sum_{k=1}^n \log(1-\lambda_k^2)
    \leq
    -\frac12\sum_{k=1}^n \lambda_k^2
    =
    -\frac12\norm{DT_i-I}_{\HS}^2.
\end{equation*}
Since $\varrho \le w \, \varrho_\psi$, $\{w=0\}$ has zero measure with respect to
$\varrho$. On $\{w>0\}$ the same pointwise domination gives $\varrho/w\leq \varrho_\psi$, so that Jensen's inequality for the logarithm yields
\begin{equation}\label{eq.midpoint_energy_under_varrho}
{ 
 \tiny
 \int_{\R^n}\norm{DT_i-I}_{\HS}^2 \dd \varrho 
 \leq2
 \int_{\{w>0\}}\log \frac{1}{w} \dd \varrho
 \leq2\log\left(\int_{\{w>0\}}\frac{\dd \varrho}{w}\right)
 \leq2\log(1+\dPL).
}
\end{equation}

It remains to pass the estimate to the full Asplund interpolation. Recall that
\[
 \varrho_\psi=\varrho+\xi,
 \qquad \xi\geq0,
 \qquad \xi(\R^n)=\dPL.
\]
The spectral bound $-I\leq DT_i-I\leq I$ gives
$\norm{DT_i-I}_{\HS}\leq\sqrt n$. Cauchy--Schwarz with respect to the
probability $\varrho$ gives
\begin{align*}
  \int_{\R^n}\norm{DT_i-I}_{\HS} & \dd \varrho_\psi
  =\int_{\R^n}\norm{DT_i-I}_{\HS} \dd \varrho 
    +\int_{\R^n}\norm{DT_i-I}_{\HS} \dd\xi\\
  &\leq
    \left(\int_{\R^n}\norm{DT_i-I}_{\HS}^2\dd \varrho\right)^{1/2}
    +\sqrt n \xi(\R^n)
  \leq\sqrt{2\log(1+\dPL)}+\sqrt n \dPL.
\end{align*}
This gives~\eqref{eq.sharp_midpoint_energy_bounds}.
\end{proof}

From this we have the following corollary that will be used for both the $L^1$ and the $W_1$ stability bounds. 

\begin{corollary}
\label{cor.sharp_midpoint_first_order}
If $\dPL\leq\varepsilon/n$ for some $0<\varepsilon\leq1$, then for $i = 0,1$
$$\displaystyle
  \int_{\R^n}\norm{DT_i-I}_{\HS}\,\dd\varrho_\psi
  \leq(1+\sqrt{\varepsilon})\sqrt{2\log(1+\dPL)}.
$$
\end{corollary}

\subsection{The isotropic normalization}\label{subsec.Poincare_profile}

To obtain a better dimensional dependence on the stability constant for the Brunn--Minkowski inequality, Kolesnikov and Milman~\cite{kolesnikov2022local} proposed an isotropic change of variables. They pass from a Hilbert--Schmidt estimate as in Proposition~\ref{prop.sharp_midpoint_energy} to an $L^1$ norm on each component, introducing a $\sqrt{n}$ factor, which they call ``lossy''. We avoid this by passing from $L^2$ to a vector-valued $L^1$ Poincaré inequality.

\begin{lemma}[Vector-valued $L^1$ Poincaré~\cite{deponti2021sharp,saumard2019isoperimetric}]
\label{lem.vector_L1_Poincare}
Let $\rho$ be a log-concave probability measure and let
$u:\R^n\to\R^n$ be Lipschitz. Then
\begin{equation*}
 \int_{\R^n}\left|u-\int_{\R^n}u\,\dd\rho\right|\,\dd\rho
 \leq \sqrt{2 \pi^2 \CP(\rho)}
 \int_{\R^n}\norm{Du}_{\HS}\,\dd\rho.
\end{equation*}
\end{lemma}

\begin{proof}
Let $C_{{\rm P},1}(\rho)$ denote the optimal constant in the
scalar $L^1$ Poincaré inequality, centered at the mean.
For log-concave probability measures, the comparison
between the $L^1$ and $L^2$ Poincaré constants
(see~\cite{deponti2021sharp,saumard2019isoperimetric})
gives
$
 C_{{\rm P},1}(\rho)\leq 2\sqrt{\pi\CP(\rho)}.
$
Consequently, for every locally Lipschitz scalar function
$\phi$,
\begin{equation}\label{eq.scalar_L1_from_spectral_gap}
 \int_{\R^n}\left|\phi-\int_{\R^n}\phi\,\dd\rho\right|\,\dd\rho
 \leq 2\sqrt{\pi\CP(\rho)}
 \int_{\R^n}|\nabla\phi|\,\dd\rho.
\end{equation}

Let $G$ be a standard Gaussian vector in $\R^n$ and set $\phi(x)=G\cdot u(x)$, so that for all $x\in\mathbb{R}^n$
\[
 \mathbb E|G\cdot u(x)|=\sqrt{\frac2\pi}|u(x)|,
 \qquad 
 \mathbb E|Du(x)^\top G|
 \leq\left(\mathbb E|Du(x)^\top G|^2\right)^{1/2}
 =\norm{Du(x)}_{\HS}
\]
Applying~\eqref{eq.scalar_L1_from_spectral_gap} and averaging with respect to $G$ gives
\begin{align*}
    \int_{\R^n}\left|u-\int_{\R^n}u\dd\rho\right|\dd\rho
    & =
    \sqrt{\frac{\pi}{2}}
     \int_{\R^n}
     \mathbb{E}
     \left[ 
     \left|
        G \cdot u-\int_{\R^n} G\cdot u \dd\rho 
     \right|
     \right]
     \dd\rho %\\
     % & \le 
     % \mathbb{E}
     % \int_{\R^n}
     % \left|
     %    \left[ G \cdot u-\int_{\R^n} G\cdot u \dd\rho \right]
     % \right|\dd\rho 
     \leq \sqrt{2 \pi^2 \CP(\rho)}
     \int_{\R^n}\norm{Du}_{\HS} \dd\rho.
\end{align*}
\end{proof}

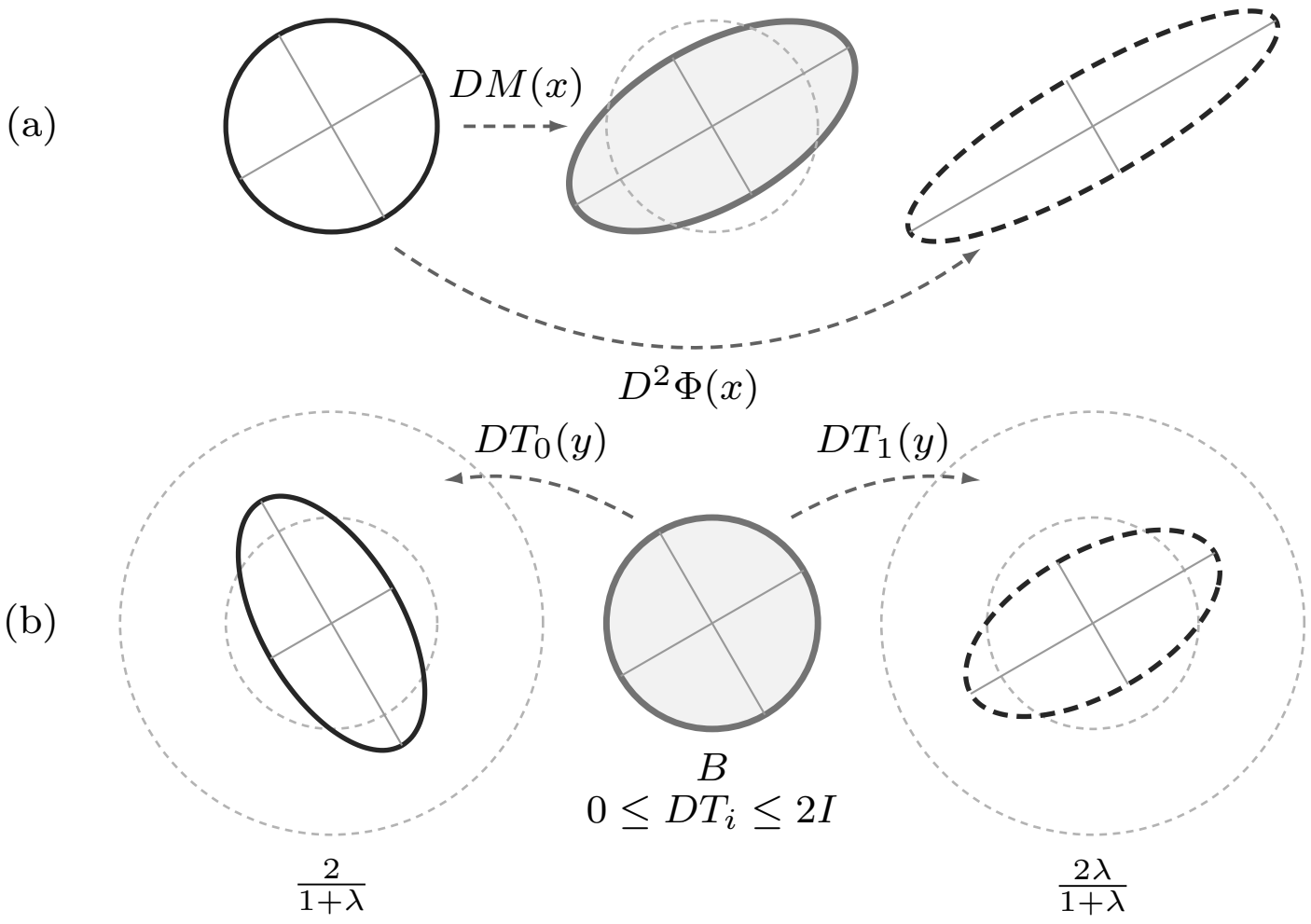
\begin{figure}[ht]
 \centering
 % The infinitesimal step, classical versus present, at a single point.
% Row (a), from the source point x: the unit disc B, its image D^2Phi(x)B (eigenvalues
% lambda in [0,infty), here (2,1/2) along directions rotated by 30 degrees), and the
% midpoint image DM(x)B, DM=(I+D^2Phi)/2, whose area is at least sqrt(det D^2Phi)|B| (AM--GM).
% Row (b), from the midpoint y: the unit disc B and its images under DT_0 = 2(I+D^2Phi)^{-1}
% and DT_1 = 2I - DT_0, with eigenvalues 2/(1+lambda) and 2lambda/(1+lambda) (paper notation, cf. eq.Cayley_transform).
% Both images lie in the disc of radius 2 (0 <= DT_i <= 2I) whatever lambda.
\begin{tikzpicture}[
  x=.75cm,y=.75cm,
  src/.style={draw=black!85,line width=1.0pt,line join=round},
  tgt/.style={draw=black!85,line width=1.0pt,line join=round,dash pattern=on 3pt off 1.8pt},
  midst/.style={fill=black!5,draw=black!55,line width=1.3pt,line join=round},
  ref/.style={draw=black!30,line width=.5pt,dash pattern=on 1.5pt off 1.2pt},
  eig/.style={draw=black!40,line width=.4pt},
  maparrow/.style={-{Latex[length=4.pt,width=2.5pt]},draw=black!62,line width=.7pt,dash pattern=on 2.4pt off 1.6pt},
  lbl/.style={font=\scriptsize}
]
% (a) classical: everything is parametrized by the source point x
\draw[src] (-3.600,0.000) circle (1);
\draw[midst] plot[smooth cycle] coordinates {
    (1.312,0.325) (1.336,0.405) (1.349,0.483) (1.352,0.556) (1.344,0.626) (1.327,0.691)
    (1.299,0.750) (1.261,0.804) (1.214,0.851) (1.158,0.893) (1.092,0.927) (1.019,0.954)
    (0.938,0.974) (0.849,0.987) (0.754,0.992) (0.653,0.990) (0.548,0.980) (0.438,0.962)
    (0.325,0.938) (0.209,0.906) (0.092,0.867) (-0.026,0.822) (-0.144,0.770) (-0.260,0.712)
    (-0.375,0.650) (-0.487,0.582) (-0.595,0.509) (-0.698,0.433) (-0.797,0.354) (-0.889,0.272)
    (-0.974,0.188) (-1.052,0.102) (-1.122,0.015) (-1.184,-0.071) (-1.236,-0.157) (-1.279,-0.242)
    (-1.312,-0.325) (-1.336,-0.405) (-1.349,-0.483) (-1.352,-0.556) (-1.344,-0.626) (-1.327,-0.691)
    (-1.299,-0.750) (-1.261,-0.804) (-1.214,-0.851) (-1.158,-0.893) (-1.092,-0.927) (-1.019,-0.954)
    (-0.938,-0.974) (-0.849,-0.987) (-0.754,-0.992) (-0.653,-0.990) (-0.548,-0.980) (-0.438,-0.962)
    (-0.325,-0.938) (-0.209,-0.906) (-0.092,-0.867) (0.026,-0.822) (0.144,-0.770) (0.260,-0.712)
    (0.375,-0.650) (0.487,-0.582) (0.595,-0.509) (0.698,-0.433) (0.797,-0.354) (0.889,-0.272)
    (0.974,-0.187) (1.052,-0.102) (1.122,-0.015) (1.184,0.071) (1.236,0.157) (1.279,0.242)
};
\draw[ref] (0.000,0.000) circle (1);
\draw[tgt] plot[smooth cycle] coordinates {
    (5.225,0.650) (5.275,0.723) (5.313,0.792) (5.338,0.854) (5.349,0.910) (5.347,0.958)
    (5.332,1.000) (5.304,1.034) (5.262,1.060) (5.208,1.078) (5.142,1.088) (5.064,1.089)
    (4.975,1.083) (4.875,1.068) (4.766,1.044) (4.648,1.013) (4.522,0.974) (4.389,0.928)
    (4.250,0.875) (4.105,0.815) (3.957,0.749) (3.807,0.677) (3.655,0.600) (3.502,0.519)
    (3.350,0.433) (3.200,0.344) (3.053,0.253) (2.910,0.159) (2.773,0.065) (2.641,-0.030)
    (2.517,-0.125) (2.402,-0.219) (2.295,-0.311) (2.198,-0.401) (2.112,-0.488) (2.038,-0.571)
    (1.975,-0.650) (1.925,-0.723) (1.887,-0.792) (1.862,-0.854) (1.851,-0.910) (1.853,-0.958)
    (1.868,-1.000) (1.896,-1.034) (1.938,-1.060) (1.992,-1.078) (2.058,-1.088) (2.136,-1.089)
    (2.225,-1.083) (2.325,-1.068) (2.434,-1.044) (2.552,-1.013) (2.678,-0.974) (2.811,-0.928)
    (2.950,-0.875) (3.095,-0.815) (3.243,-0.749) (3.393,-0.677) (3.545,-0.600) (3.698,-0.519)
    (3.850,-0.433) (4.000,-0.344) (4.147,-0.253) (4.290,-0.159) (4.427,-0.065) (4.559,0.030)
    (4.683,0.125) (4.798,0.219) (4.905,0.311) (5.002,0.401) (5.088,0.488) (5.162,0.571)
};
\draw[eig] (-4.466,-0.500) -- (-2.734,0.500);
\draw[eig] (-1.299,-0.750) -- (1.299,0.750);
\draw[eig] (1.868,-1.000) -- (5.332,1.000);
\draw[eig] (-3.100,-0.866) -- (-4.100,0.866);
\draw[eig] (0.375,-0.650) -- (-0.375,0.650);
\draw[eig] (3.850,-0.433) -- (3.350,0.433);
\draw[maparrow] (-2.35,0.00) -- node[above,lbl] {$DM(x)$} (-1.35,0.00);
\draw[maparrow] (-3.00,-1.15) to[out=-35,in=215] node[pos=.5,below,lbl] {$D^2\Phi(x)$} (2.55,-1.15);
\node[lbl,anchor=south] at (-3.60,1.05) {};
\node[lbl,anchor=south] at (0.00,1.20) {};
\node[lbl,anchor=south] at (3.60,1.15) {};
\node[lbl,anchor=east] at (-6.00,0.00) {(a)};
% (b) present: everything is parametrized by the midpoint y
\draw[ref] (-3.600,-4.700) circle (2);
\draw[ref] (-3.600,-4.700) circle (1);
\draw[ref] (3.600,-4.700) circle (2);
\draw[ref] (3.600,-4.700) circle (1);
\draw[midst] (0.000,-4.700) circle (1);
\draw[src] plot[smooth cycle] coordinates {
    (-2.767,-4.989) (-2.795,-4.886) (-2.829,-4.782) (-2.870,-4.677) (-2.916,-4.572) (-2.967,-4.469)
    (-3.023,-4.367) (-3.083,-4.267) (-3.147,-4.171) (-3.215,-4.079) (-3.285,-3.992) (-3.358,-3.910)
    (-3.433,-3.834) (-3.509,-3.765) (-3.586,-3.702) (-3.663,-3.648) (-3.740,-3.601) (-3.815,-3.563)
    (-3.889,-3.533) (-3.960,-3.513) (-4.029,-3.501) (-4.095,-3.498) (-4.156,-3.505) (-4.214,-3.521)
    (-4.267,-3.545) (-4.314,-3.579) (-4.357,-3.621) (-4.393,-3.671) (-4.424,-3.729) (-4.448,-3.794)
    (-4.466,-3.867) (-4.477,-3.945) (-4.482,-4.030) (-4.480,-4.119) (-4.471,-4.213) (-4.455,-4.311)
    (-4.433,-4.411) (-4.405,-4.514) (-4.371,-4.618) (-4.330,-4.723) (-4.284,-4.828) (-4.233,-4.931)
    (-4.177,-5.033) (-4.117,-5.133) (-4.053,-5.229) (-3.985,-5.321) (-3.915,-5.408) (-3.842,-5.490)
    (-3.767,-5.566) (-3.691,-5.635) (-3.614,-5.698) (-3.537,-5.752) (-3.460,-5.799) (-3.385,-5.837)
    (-3.311,-5.867) (-3.240,-5.887) (-3.171,-5.899) (-3.105,-5.902) (-3.044,-5.895) (-2.986,-5.879)
    (-2.933,-5.855) (-2.886,-5.821) (-2.843,-5.779) (-2.807,-5.729) (-2.776,-5.671) (-2.752,-5.606)
    (-2.734,-5.533) (-2.723,-5.455) (-2.718,-5.370) (-2.720,-5.281) (-2.729,-5.187) (-2.745,-5.089)
};
\draw[tgt] plot[smooth cycle] coordinates {
    (4.767,-4.411) (4.787,-4.340) (4.799,-4.271) (4.802,-4.205) (4.795,-4.144) (4.779,-4.086)
    (4.755,-4.033) (4.721,-3.986) (4.679,-3.943) (4.629,-3.907) (4.571,-3.876) (4.506,-3.852)
    (4.433,-3.834) (4.355,-3.823) (4.270,-3.818) (4.181,-3.820) (4.087,-3.829) (3.989,-3.845)
    (3.889,-3.867) (3.786,-3.895) (3.682,-3.929) (3.577,-3.970) (3.472,-4.016) (3.369,-4.067)
    (3.267,-4.123) (3.167,-4.183) (3.071,-4.247) (2.979,-4.315) (2.892,-4.385) (2.810,-4.458)
    (2.734,-4.533) (2.665,-4.609) (2.602,-4.686) (2.548,-4.763) (2.501,-4.840) (2.463,-4.915)
    (2.433,-4.989) (2.413,-5.060) (2.401,-5.129) (2.398,-5.195) (2.405,-5.256) (2.421,-5.314)
    (2.445,-5.367) (2.479,-5.414) (2.521,-5.457) (2.571,-5.493) (2.629,-5.524) (2.694,-5.548)
    (2.767,-5.566) (2.845,-5.577) (2.930,-5.582) (3.019,-5.580) (3.113,-5.571) (3.211,-5.555)
    (3.311,-5.533) (3.414,-5.505) (3.518,-5.471) (3.623,-5.430) (3.728,-5.384) (3.831,-5.333)
    (3.933,-5.277) (4.033,-5.217) (4.129,-5.153) (4.221,-5.085) (4.308,-5.015) (4.390,-4.942)
    (4.466,-4.867) (4.535,-4.791) (4.598,-4.714) (4.652,-4.637) (4.699,-4.560) (4.737,-4.485)
};
\draw[eig] (-4.177,-5.033) -- (-3.023,-4.367);
\draw[eig] (-0.866,-5.200) -- (0.866,-4.200);
\draw[eig] (2.445,-5.367) -- (4.755,-4.033);
\draw[eig] (-2.933,-5.855) -- (-4.267,-3.545);
\draw[eig] (0.500,-5.566) -- (-0.500,-3.834);
\draw[eig] (3.933,-5.277) -- (3.267,-4.123);
\draw[maparrow] (-0.75,-3.70) to[bend right=18] node[above,lbl] {$DT_0(y)$} (-2.55,-3.35);
\draw[maparrow] (0.75,-3.70) to[bend left=18] node[above,lbl] {$DT_1(y)$} (2.55,-3.35);
\node[lbl,anchor=north] at (-3.60,-6.75) {$\frac{2}{1+\lambda}$};
\node[lbl,anchor=north] at (0.00,-5.75) {$B$};
\node[lbl,anchor=north] at (3.60,-6.75) {$\frac{2\lambda}{1+\lambda}$};
\node[lbl,anchor=north] at (0.00,-6.15) {$0\leq DT_i\leq 2I$};
\node[lbl,anchor=east] at (-6.00,-4.70) {(b)};
\end{tikzpicture}
 \caption{(a) The argument of~\cite{kolesnikov2022local} makes the endpoint isotropic. (b) Here we make the midpoint isotropic, and use the inverse midpoint maps $T_0$ and $T_1$.}
 \label{fig.infinitesimal_step}
\end{figure}

In general we have the following control of the Poincaré constant
\begin{equation}\label{eq.Poincare_covariance_profile}
 \CP(\bar\varrho_\psi)
 \leq\norm{\operatorname{Cov}(\bar\varrho_\psi)}_{\rm op}
 C_{\rm KLS}, \qquad
 \text{ with }
 C_{\rm KLS} \le 25.
\end{equation}
Since the argument of~\cite{kolesnikov2022local} uses the Brenier map $\nabla \Phi$ directly, they make the endpoint $\varrho_0$ isotropic. To adapt this idea to our construction, our isotropic change of variables makes $\operatorname{Cov}(\bar\varrho_\psi)=I$, and we then apply the vector-valued $L^1$ Poincaré inequality, see Figure~\ref{fig.infinitesimal_step}.

Let $m_{\varrho_\psi}$ and $\Sigma$ be the barycenter and covariance matrix of
$\varrho_\psi$, i.e.
\[
  m_{\varrho_\psi} \eqdef 
  %\frac{1}{1 + \dPL}
  \int_{\mathbb{R}^n} x\dd \bar \varrho_\psi,
  \qquad
  \Sigma \eqdef 
  %\frac{1}{1 + \dPL}
  \int_{\mathbb{R}^n}(x-m_{\varrho_\psi})(x-m_{\varrho_\psi})^\top \dd \bar \varrho_\psi.
\]
Define the affine change of variables $\Phi(x)=m_{\varrho_\psi}+\Sigma^{1/2}x$ to the whole midpoint triple:
\[
 \widetilde \varrho_0(x)=\det(\Sigma^{1/2})\varrho_{\psi_0}(\Phi(x)),
 \quad
 \widetilde \varrho_1(x)=\det(\Sigma^{1/2})\varrho_{\psi_1}(\Phi(x)),
 \quad
 \widetilde \varrho_\psi(x)=\det(\Sigma^{1/2})\varrho_\psi(\Phi(x)).
\]
The area formula shows that this operation preserves all three masses and
\[
 \widetilde \varrho_\psi\left(\frac{x+y}{2}\right)
 =\det(\Sigma^{1/2})\varrho_\psi\left(\frac{\Phi(x)+\Phi(y)}2\right)
 \geq\sqrt{\widetilde \varrho_0(x)\widetilde \varrho_1(y)}.
\]
Thus the Prékopa condition, log-concavity, and the deficit $\dPL$
are unchanged, while $\widetilde{\varrho}_\psi$ is isotropic. In addition, let $m_{\varrho_0},m_{\varrho_1}$ and $\widetilde m_{\varrho_0},\widetilde m_{\varrho_1}$ be the corresponding barycenters, then 
\begin{equation*}
 \widetilde m_{\varrho_0}=\Sigma^{-1/2}(m_{\varrho_0}-m_{\varrho_\psi}),\qquad
 \widetilde m_{\varrho_1}=\Sigma^{-1/2}(m_{\varrho_1}-m_{\varrho_\psi}),\qquad
 \widetilde z=\Sigma^{-1/2}z.
\end{equation*}
Therefore
\begin{equation*}
 \Sigma^{1/2}\widetilde z=z,\qquad
 \norm{\widetilde \varrho_0-
       \widetilde \varrho_1(\cdot-\widetilde z)}_{L^1}
 =\norm{\varrho_{\psi_0}-\varrho_{\psi_1}(\cdot-z)}_{L^1}.
\end{equation*}
We conclude that the affine change hence preserves the masses, the deficit, and the exact $L^1$ distance at the translation which aligns the two barycenters. 

\subsection{The first-order transport-to-variation estimate}\label{subsec.integral_level_set}

The previous considerations, by combining Proposition~\ref{prop.sharp_midpoint_energy} with the arguments based on the Poincaré inequality from the previous paragraph give the $W_1$ stability estimate. 
\begin{proof}[Proof of Proposition~\ref{thm.dimension_explicit_PL_W1}]
Set
\begin{equation}\label{eq.barycenters_notation}
    b=\int_{\R^n}(T_0(x)-x)\,\dd \varrho(x)
    =\frac{m_{\varrho_0}-m_{\varrho_1}}{2},
    \quad
    \bar b=
    \frac{1}{1 + \dPL}
    \int_{\R^n}(T_0(x)-x)\,\dd\varrho_\psi(x).
\end{equation}
On the other hand, ${(T_0, T_1 + z)}_\sharp \varrho$ is an admissible coupling between $\varrho_0$ and $\varrho_{\psi_1}(\cdot - z)\dd y$. As a result, testing this coupling with the primal problem defining the $W_1$ distance and recalling that $T_1=2\id-T_0$ and $z=2b$ it follows that 
\begin{align*}
 W_1\bigl(\varrho_0,\varrho_{\psi_1}(\cdot-z)\dd x\bigr)
 &\le 
 \int_{\R^n}|T_0(x) - T_1(x) - z|\,\dd\varrho(x)
 \\
 &=2\int_{\R^n}|T_0-x-b|\,\dd\varrho(x)
 \leq4\int_{\R^n}|T_0-x-\bar b|\,\dd\varrho_\psi(x).
\end{align*}
For the last inequality we used
\[
 |b-\bar b|
 \leq\int_{\R^n}|T_0-x-\bar b|\,\dd\varrho(x)
 \leq\int_{\R^n}|T_0-x-\bar b|\,\dd\varrho_\psi(x).
\]
Applying Lemma~\ref{lem.vector_L1_Poincare} to $T_0-\id$ under
$\bar\varrho_\psi$ gives
\[
 \int_{\R^n}|T_0-x-\bar b|\,\dd\varrho_\psi(x)
 \leq \sqrt2\,\pi\sqrt{\CP(\bar\varrho_\psi)}
       \int_{\R^n}\norm{DT_0-I}_{\HS}\,\dd\varrho_\psi(x).
\]
Corollary~\ref{cor.sharp_midpoint_first_order} with $\varepsilon = 1$ gives
\eqref{eq.main_W1_stability} with $C_{\rm PL}^{W_1} = 4\sqrt2\,\pi\cdot2\sqrt2 = 16\pi$.
\end{proof}

\begin{figure}[ht]
 \centering
 \input{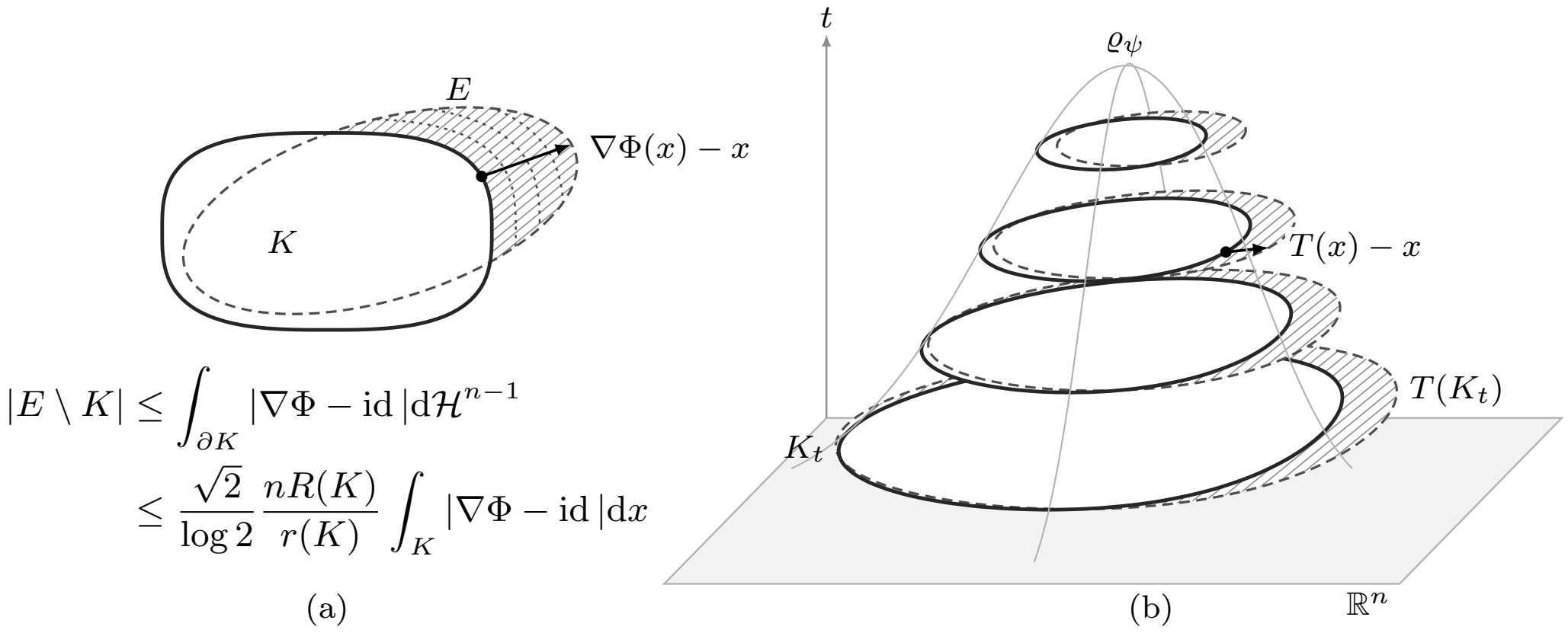}
 \caption{(a) For convex bodies,~\cite{figalli2010mass,kolesnikov2022local}, the trace integral estimates the volume $|E\setminus K|$. %The dependence on $n$ and the geometry$r(K), R(K)$ is sharp. 
 (b)~By~\eqref{eq.U_layer_cake}, from the layer-cake formula, we sum how much mass is transported outside of the convex superlevel sets $K_t$.}
 \label{fig.layercake_trace}
\end{figure}

Variations of the previous argument are common to the classical stability of the Brunn--Minkowski inequality~\cite{figalli2010mass,figalli2009refined,segal2012remark,kolesnikov2022local}, replacing $T_i$ with $\nabla \Phi$. In order to turn this into an $L^1$ estimate the estimate of the difference $\nabla \Phi - I$ is combined with a trace estimate and a geometric argument, see Figure~\ref{fig.layercake_trace} (a). In our case, we estimate how far the maps $T_0$ and $T_1$ transport the excess measure $\xi$ in~\eqref{eq.excess_measure}. This is done by using the layer-cake representation of $\varrho_\psi$ and the convexity of its superlevel sets, see Figure~\ref{fig.layercake_trace} (b).

In our midpoint construction, we are led to consider the transport ${(T_i)}_\sharp \varrho_\psi=\varrho_i+{(T_i)}_\sharp\xi$ for $i = 0,1$. Although $T_i$ transport  $\varrho$ onto the absolutely continuous measures $\varrho_i$, their action on the excess measure might become singular. Our approach is to slice the distribution $\varrho_\psi$ across its superlevel sets, given by convex bodies $K_t=\{\varrho_\psi>t\}$ and recover the full measure via the layer cake formula. Indeed, for a Borel map $T$ and any Borel set $A\subset\R^n$ we have
\begin{align*}
 T_\sharp \varrho_\psi (A)
 &=\int_{T^{-1}(A)}\dd\varrho_\psi(x) 
 =
 \int_{T^{-1}(A)} 
 \int_0^\infty \mathbf{1}_{\{t < \varrho_\psi(x)\}} \dd t \dd x \\
 &=\int_0^\infty
   T_\sharp(\mathbf 1_{K_t}\,\dd x)(A)\,\dd t.
\end{align*}
So that 
$\displaystyle
 T_\sharp \varrho_\psi - \varrho_\psi
 =\int_0^\infty
 \left[T_\sharp(\mathbf 1_{K_t}\,\dd x)
       -\mathbf 1_{K_t}\,\dd x\right]\,\dd t,
$
in the sense of signed measures, so that the total variation distance can be bounded with the following level-set estimate
\begin{equation}\label{eq.U_layer_cake}
 \norm{T_\sharp\varrho_\psi-\varrho_\psi}_{\TV}
 \leq\int_0^\infty
 \norm{T_\sharp(\mathbf 1_{K_t}\,\dd x)
        -\mathbf 1_{K_t}\,\dd x}_{\TV}\,\dd t.%\\
%  &\leq2\int_0^\infty\int_{\partial K_t}|v|
%        \,\dd\mathcal H^{n-1}\,\dd t
%    +2(1+\sqrt n)\int_0^\infty\int_{K_t}
%        \norm{Dv}_{\HS}\,\dd x\,\dd t.
\end{equation}
In the spirit of Figure~\ref{fig.layercake_trace} it is natural to bound the integrands above, layer by layer. However, there is a complication: in the case of Brunn--Minkowski, we know that the map $\nabla \Phi$ sends the measure $\mathbf{1}_K$ onto $\mathbf{1}_E$, so that $\det D^2\Phi=1$ and the density inside $K$ is not compressed. Here, the maps $T_i$ transport $\varrho_\psi$, but might compress or expand the density of $\mathbf{1}_{K_t}$, which induces a bulk term depending on the Jacobian of $T$. 

\begin{lemma}[Transport through a convex body]
\label{lem.inward_normal_comparison}
Let $K\subset\R^n$ be a convex body and let $T:\R^n\to\R^n$ be such that
$\Lip(T-\id)\leq1$. Then
\begin{equation}\label{eq.convex_body_boundary_comparison}
 \norm{T_\sharp(\mathbf1_K\,\dd x)-\mathbf1_K\,\dd x}_{\TV}
 \leq2\int_{\partial K}|T-\id|\,\dd\mathcal H^{n-1}
       +2(1+\sqrt n)\int_K\norm{DT-I}_{\HS}\,\dd x.
\end{equation}
\end{lemma}

As discussed above, we first pass through the following auxiliary lemma that keeps track of the mass that is transported outside of $K$.

\begin{lemma}\label{lem.escape_estimate}
Let $K\subset\R^n$ be a convex body and let $T:\R^n\to\R^n$ be
Lipschitz. Then
\begin{equation}\label{eq.escaping_source_mass}
 \abs{\{x\in K:T(x)\notin K\}}
 \leq\int_{\partial K}|T-\id|\,\dd\mathcal H^{n-1}
      +\int_K\norm{DT-I}_{\rm op}\,\dd x.
\end{equation}
\end{lemma}

\begin{proof}
For $x \in K$, set 
\[
    d_K(x) \eqdef \dist(x,\partial K), 
\]
which is concave, so that $\Delta d_K\leq0$ in the sense of distributions, $|\nabla d_K|=1$ almost everywhere in $K$, and its exterior normal derivative is $-1$ on $\partial K$. Applying the weak Green formula to $(|T-\id|-d_K)_+$, we obtain
\begin{align}
 \int_K\nabla(|T-\id|-d_K)_+\cdot\nabla d_K\,\dd x
 &=-\int_{\partial K}|T-\id|\,\dd\mathcal H^{n-1}
   -\int_K(|T-\id|-d_K)_+\,\dd(\Delta d_K)\notag\\
 &\geq-\int_{\partial K}|T-\id|\,\dd\mathcal H^{n-1}.
 \label{eq.distance_green_formula}
\end{align}

Now, if $T(x) \notin K$, then we must have $|T(x) - x| > d_K(x)$, so that $\{T(x) \notin K\} \subset \{|T-\id|>d_K\}$. 
On the set $\{|T-\id|>d_K\}$, since $d_K$ is $1$-Lipschitz we have
\[
 \int_{\{|T-\id|>d_K\}}
 \left(\nabla|T-\id|\cdot\nabla d_K-1\right)\,\dd x
 \leq
 \int_{\{|T-\id|>d_K\}}\norm{DT-I}_{\rm op}\,\dd x
 -\abs{\{|T-\id|>d_K\}}.
\]
Combining this observation with
\eqref{eq.distance_green_formula} gives
\eqref{eq.escaping_source_mass}.
\end{proof}

\begin{proof}[Proof of Lemma~\ref*{lem.inward_normal_comparison}]
Assume first that $\Lip(T-\id)<1$, in which case $T$ is an
orientation-preserving bi-Lipschitz homeomorphism. In particular, $\det DT>0$ almost everywhere and the area formula gives
\[
    T_\sharp(\mathbf{1}_K\,\dd x)
    = \mathbf{1}_{T(K)}(y){\left(\det DT(T^{-1}(y))\right)}^{-1}\dd y.
\]
Using $\norm{\mu - \nu}_{\TV} = \mu(\R^n) + \nu(\R^n) - 2 \mu \wedge \nu(\R^n)$ we obtain 
\[
    \norm{T_\sharp(\mathbf{1}_K\,\dd x)-\mathbf{1}_K\,\dd x}_{\TV}
    = 2|K|-2\int_K \mathbf{1}_K(T(x))
        \min\{1,\det DT(x)\}\,\dd x.
\]
The integral above can be split over the points where $T(x) \not\in K$ and otherwise. In the first case we use the bound of the previous lemma, while in the second we consider only points such that $\det D T > 1$
\begin{align}
    \small
    \norm{T_\sharp(\mathbf{1}_K\,\dd x)-\mathbf{1}_K\,\dd x}_{\TV}
    &= 2\abs{\{x\in K:T(x)\notin K\}}
      +2\int_{K\cap T^{-1}(K)}(1-\det DT)_+\,\dd x \notag\\
    &\leq 2\abs{\{x\in K:T(x)\notin K\}}
      +2\int_K(1-\det DT)_+\,\dd x.\notag
\end{align}

Let $\sigma_1,\ldots,\sigma_n$ be the singular values of $DT$.
On the set where $\det DT<1$,
\[
 1-\det DT
 \leq1-\prod_{i=1}^n\min\{1,\sigma_i\}
 \leq\sum_{i=1}^n(1-\sigma_i)_+.
\]
By Cauchy--Schwarz, and the fact that $\operatorname{tr}(DT)\leq\sum_i\sigma_i$ we have 
\[
\small
\begin{aligned}
    (1-\det DT)_+
     &\leq\sqrt n
     \left(\sum_{i=1}^n(1-\sigma_i)^2\right)^{1/2}
     =
     \sqrt n \left(
        n+\norm{DT}_{\HS}^2-2\sum_{i=1}^n\sigma_i
     \right)^{1/2} 
     \leq 
     \sqrt{n} \norm{DT-I}_{\HS}.
\end{aligned}
\]
Thus, using Lemma~\ref{lem.escape_estimate}, the result follows when $\Lip(T-\id)<1$. If $\Lip(T-\id)=1$, apply the estimate to $T_\varepsilon=(1-\varepsilon)T+\varepsilon\id$. The pushforwards
$(T_\varepsilon)_\sharp(\mathbf1_K\,\dd x)$ converge weakly to
$T_\sharp(\mathbf1_K\,\dd x)$, and lower semicontinuity of the total variation norm gives the general case.
\end{proof}

To close the gap with the upper estimates on the $L^1$-norm of $DT_0 - \id$ and the lower bounds on the deficit from Proposition~\ref{prop.sharp_midpoint_energy}, as in Fig.~\ref{fig.layercake_trace}, we combine Lemma~\ref{lem.inward_normal_comparison},
\eqref{eq.U_layer_cake}, the BV coarea formula, and the scalar layer-cake formula to obtain
\begin{equation}\label{eq.layercake_trace}
 \norm{T_\sharp\varrho_\psi-\varrho_\psi}_{\TV}
 \leq2\int_{\R^n}|T-\id|\,\dd|D\varrho_\psi|
       +2(1+\sqrt n)\int_{\R^n}
       \norm{DT-I}_{\HS}\,\dd\varrho_\psi.
\end{equation}
The only element from~\cite{figalli2009refined} that is missing is a trace-type inequality adapted to our log-concave setting.

\begin{lemma}
\label{lem.weighted_trace_separated}
Let $\varrho_\psi$ be a nonzero integrable log-concave density such that
$\bar\varrho_\psi$ has mean zero and covariance $I$. For every Lipschitz
map $T:\R^n\to\R^n$,
\begin{equation}\label{eq.weighted_trace_separated}
 \int_{\R^n}|T-\id|\,\dd|D\varrho_\psi|
 \leq 35\,n\int_{\R^n}|T-\id|\,\dd\varrho_\psi
 +5\int_{\R^n}|(DT(x)-I)x|\,\dd\varrho_\psi(x).
\end{equation}
\end{lemma}

Comparing this with~\cite[Lemma 2]{figalli2009refined}, we observe the absence of the ratio $\frac{nR}{r}$, depending on the geometry of the convex body, Figure~\ref{fig.layercake_trace} (a). In our setting, to be consistent with the previous result the dependence on $n$ is optimal, but the ratio $\frac{R}{r}$ is masked by the isotropic coordinates. The ingredient that replaces this is Gr\"unbaum's inequality~\cite{grunbaum1960partitions},~\cite[Lemma 5.12]{lovasz2007geometry}, which asserts that for any isotropic log-concave measure $\rho$
\begin{equation}\label{eq.grunbaum_logconcave}
    \rho(\{x\cdot\theta\ge t\})
    \ge \frac{1}{e} - t,
    \qquad
    \text{for all } \theta\in\mathbb S^{n-1}.
\end{equation}

\begin{proof}[Proof of Lemma~\ref{lem.weighted_trace_separated}]
By homogeneity we may assume that $\varrho_\psi = e^{-\psi}$ is normalized to have mass $1$. We claim that
\begin{equation}\label{eq.isotropic_central_level_ball}
 B\left(0,\frac15\right)
 \subset\{\psi\leq\min \psi+ Cn\} 
 \text{ with } 
 C = 6,
\end{equation}
where the choice of $C$ is motivated by the log-concave Gr\"unbaum inequality~\eqref{eq.grunbaum_logconcave}. Indeed, if $x_0$ minimizes $\psi$, convexity and integration by parts
give
\[
 \begin{aligned}
     \int_{\R^n}(\psi-\min \psi)\,\dd\varrho_\psi
     &\leq
     \int_{\R^n}(x-x_0)\cdot\nabla \psi(x)\,\dd\varrho_\psi(x)
     = 
     - \int_{\R^n}(x-x_0)\cdot\nabla \varrho_\psi(x)\,\dd x \\ 
     &= 
     - \int_{\R^n}\ddiv\left( (x-x_0) \varrho_\psi\right) \,\dd x
     + 
     n \int_{\R^n}\dd\varrho_\psi \\ 
     &= 
     \int_{\partial \dom \psi} (x_0 - x)\cdot n_{\dom \psi} \varrho_\psi \, \dd \mathcal{H}^{n-1}
     + n \le n,
 \end{aligned}
\]
where the last inequality comes from the convexity of $\dom \psi$ and the fact that $x_0$ is in the interior of the domain.

Now, using Markov's inequality it follows that 
\[
    \varrho_\psi\left(\{\psi - \min \psi > C n\}\right)
    \le 
    \frac{\mathbb{E}_{\varrho_\psi}[\psi - \min \psi]}{C \, n} 
    \le 
    \frac{n}{ C\, n} = \frac{1}{6}. 
\]
Therefore, for an arbitrary $\theta \in \mathbb{S}^{n-1}$, the log-concave Gr\"unbaum inequality~\eqref{eq.grunbaum_logconcave} with $t = 1/5$ implies that 
\[
     \varrho_\psi\left( 
        \{\psi - \min \psi \le C n\}
     \right)
     + 
    \varrho_\psi\left(
        \{x\cdot\theta\geq1/5\}
    \right)
     \geq 1 - 1/6 + 1/e - 1/5 > 1. 
\]
Hence, for every $\theta\in\mathbb S^{n-1}$ the sublevel set in~\eqref{eq.isotropic_central_level_ball} intersects $\{x:x\cdot\theta\geq1/5\}$. Since it is
closed and convex, its support function is at least $1/5$ in every
direction, which proves \eqref{eq.isotropic_central_level_ball}.

For $\nabla \psi(x)\neq0$, applying convexity with
$
 y=\frac15\frac{\nabla \psi(x)}{|\nabla \psi(x)|}
 \in\{\psi\leq\min \psi+6n\}
$
gives
\[
 \frac15|\nabla \psi(x)|
 \leq x\cdot\nabla \psi(x)+6n.
\]
Multiplying by $|T-\id|\varrho_\psi$ and integrating by parts, we obtain
\begin{align*}
 \frac15\int_{\R^n}|T-\id|\dd|D \varrho_\psi|
 &\leq7n\int_{\R^n}|T-\id|\dd\varrho_\psi
      +\int_{\R^n}x\cdot\nabla|T-\id|\dd\varrho_\psi\\
 &\leq7n\int_{\R^n}|T-\id|\dd\varrho_\psi
      +\int_{\R^n}|(DT(x)-I)x|\,\dd\varrho_\psi.
\end{align*}
\end{proof}

\subsection{Proof of Theorem~\ref{thm.strong_concavity}}

To finish the proof of Theorem~\ref{thm.strong_concavity}, we start by recalling the constructions and reductions so far. First, since $\varrho_{\psi_0},\varrho_{\psi_1}$ are log-concave, the general case can be reduced to the midpoint case $t = 1/2$. Indeed, by the Prékopa--Leindler inequality, $t\mapsto\log(1+\dPL(t))=\mathscr{J}(\varphi_t)$ is concave on $[0,1]$ and vanishes at the endpoints, so that
\begin{equation}\label{eq.general_lambda_midpoint_deficit}
  \log(1+\dPL(1/2))
  \leq
  \frac{\log(1+\dPL(t))}{2t(1-t)}.
\end{equation}
In addition, from the isotropic change of variables from Section~\ref{subsec.Poincare_profile} we may assume without loss of generality that the midpoint Asplund interpolation $\bar\varrho_\psi=\varrho_\psi/(1+\dPL)$ has mean zero and covariance $I$. 

Consider the midpoint reconstruction maps $T_0,T_1$, already computed in the isotropic coordinates, and we let $b$ and $\bar b$ be the corresponding barycenters defined in~\eqref{eq.barycenters_notation}. In addition, by the endpoint excess identities we have
\begin{equation}\label{eq.shifted_excess}
 {(T_i-(-1)^ib)}_\sharp\varrho_\psi\geq \varrho_{\psi_i}(\cdot+(-1)^ib)\,\dd x,
 \qquad
 i = 0,1,
\end{equation}
and both excesses have mass $\dPL$. 

By the triangle inequality, it follows that
\begin{align}
 \norm{\varrho_{\psi_0}(\cdot+b)-\varrho_{\psi_1}(\cdot-b)}_{L^1}
 &\leq2\dPL+\sum_{i = 0,1}\norm{{(T_i-(-1)^ib)}_\sharp\varrho_\psi-\varrho_\psi}_{\TV}.
 \label{eq.input_distance_by_images}
\end{align}

Assume first that $\dPL\leq\varepsilon/n$ for some $0<\varepsilon\leq1$. Then Lemma~\ref{lem.vector_L1_Poincare} and
Corollary~\ref{cor.sharp_midpoint_first_order} give
\begin{equation}\label{eq.first_order_centered_displacement}
 \int_{\R^n}|T_0-x-\bar b|\,\dd\varrho_\psi(x)
 \leq 2\pi(1+\sqrt{\varepsilon})
 \sqrt{C_{\rm KLS}\log(1+\dPL)}.
\end{equation}
Moreover,
\[
 |b-\bar b|
 \leq\int_{\R^n}|T_0-x-\bar b|\,\dd\varrho(x)
 \leq\int_{\R^n}|T_0-x-\bar b|\,\dd\varrho_\psi(x).
\]
Since $\int \varrho_\psi=1+\dPL\leq1+\varepsilon$ and $T_1+b-\id=-(T_0-b-\id)$, we deduce for $i = 0,1$
\begin{equation}\label{eq.first_order_barycentric_displacement}
 \int_{\R^n}|T_i-x-(-1)^ib|\,\dd\varrho_\psi(x)
 \leq2\pi(2+\varepsilon)(1+\sqrt{\varepsilon})
 \sqrt{C_{\rm KLS}\log(1+\dPL)}.
\end{equation}

We next estimate the radial derivative which appears in
Lemma~\ref{lem.weighted_trace_separated}. Since $\bar\varrho_\psi$ is  isotropic, we have the identity
$\int|x|^2\,\dd\varrho_\psi(x)=n(1+\dPL)$, so using Proposition~\ref{prop.sharp_midpoint_energy} we have for $i = 0,1$ that
\begin{align}
 \int_{\R^n}|(DT_i-I)x|\,\dd\varrho_\psi 
 &= 
 (1 + \dPL) 
 \int_{\R^n}|(DT_i-I)x|\dd \bar\varrho_\psi  \notag \\ 
 &\leq
 (1 + \dPL) 
 \left(\int_{\R^n}\norm{DT_i-I}_{\HS}^2\dd \bar\varrho_\psi\right)^{1/2}
 \left(\int_{\R^n}|x|^2\dd\bar\varrho_\psi\right)^{1/2}\notag\\
 &\le
 \sqrt{1+\dPL}\sqrt{n}
 \left(2\log(1+\dPL)+n\dPL\right)^{1/2}\notag\\
 &\leq 
 (1+\varepsilon)(n+1)
 \sqrt{\log(1+\dPL)}
 \label{eq.radial_derivative_first_order}
\end{align}
Here the first term uses
\eqref{eq.midpoint_energy_under_varrho}, while the second uses only
the operator-norm bound.

Combining \eqref{eq.first_order_barycentric_displacement} and
\eqref{eq.radial_derivative_first_order} with the trace estimate in Lemma~\ref{lem.weighted_trace_separated} gives
\begin{align}
 \sum_{i = 0,1}\int_{\R^n}|T_i-(-1)^ib-\id|\,\dd|D\varrho_\psi|
 &\leq
 Cn
 \sqrt{\bigl(1+C_{\rm KLS}\bigr)\log(1+\dPL)},
 \label{eq.first_order_weighted_trace}
\end{align}
On the other hand, Corollary~\ref{cor.sharp_midpoint_first_order}
gives
\[
 \sum_{i = 0,1}\int_{\R^n}\norm{DT_i-I}_{\HS}\,\dd\varrho_\psi
 \leq2(1+\sqrt{\varepsilon})\sqrt{2\log(1+\dPL)}.
\]
Applying \eqref{eq.layercake_trace} to both endpoint maps, we conclude
that
\begin{align}
 \sum_{i = 0,1}\norm{{(T_i-(-1)^ib)}_\sharp\varrho_\psi-\varrho_\psi}_{\TV}
 \leq
 C n \sqrt{\bigl(1+C_{\rm KLS}\bigr)\log(1+\dPL)},
 \label{eq.endpoint_first_order_reconstruction}
\end{align}

Since $z=m_{\varrho_0}-m_{\varrho_1}=2b$, the left-hand side of
\eqref{eq.input_distance_by_images} is
$\norm{\varrho_{\psi_0}-\varrho_{\psi_1}(\cdot-z)}_{L^1}$, while $2\dPL\leq2\sqrt{2\varepsilon\log(1+\dPL)}$. Therefore
\begin{equation}\label{eq.midpoint_final_chain}
 \norm{\varrho_{\psi_0}-\varrho_{\psi_1}(\cdot-z)}_{L^1}
 \leq
 Cn\sqrt{\bigl(1+C_{\rm KLS}\bigr)\log(1+\dPL)}
\end{equation}
whenever $\dPL\leq\varepsilon/n$. If $\dPL>\varepsilon/n$, there is nothing to prove as long as the right-hand side is bigger than $2$. Optimizing in $\varepsilon$ while requiring this gives the constant $1813$ in~\eqref{eq.midpoint_final_chain}, and squaring it,~\eqref{eq.general_lambda_midpoint_deficit} proves Theorem~\ref{thm.strong_concavity} with
\begin{equation}\label{eq.CPL_bound}
  C_{\rm PL}(n) = C n^2,
  \qquad
  C = \frac{1813^2}{2}\left(1+C_{\rm KLS}\right)
  \leq4.3\cdot10^{7}.
\end{equation}

\section{Bregman divergences and gradient coercivity}\label{sec.Bregman}

In this section we rewrite the strong concavity from Section~\ref{sec.setup} in terms of the Bregman divergence, and we establish our second coercivity estimate. Our motivation is to study the moment measure inverse problem, following Cordero-Erausquin and Klartag~\cite{cordero2015moment}.

For a given convex function $\psi : \mathbb{R}^n \to \mathbb{R}\cup \{+\infty\}$, with integrable Gibbs measure $\varrho_\psi = e^{-\psi}$ as in~\eqref{eq.gibbs}, we define its domain as the set where $\psi$ is finite, hence introducing the notation
\[
    K_\psi \eqdef  
    \overline{
        \dom \psi
    }
    = 
    \overline{
        \left\{ x \in \mathbb{R}^n : \psi(x) < +\infty\right\}
    }
    = 
    \supp \varrho_\psi.
\]
Since $\psi$ is locally Lipschitz in the interior of $K_\psi$, $\varrho_\psi$ is a $\BV$ function. Indeed, while the exponential decay $\varrho_\psi$ gives a $W^{1,1}$ estimate in $\intt K_\psi$, it still vanishes outside, which induces a jump on $\partial K_\psi$. As a result, the characterization of the derivative of $\BV$ functions~\cite{ambrosio2000functions} gives
\begin{equation}\label{eq.gradient_log_concave_measure}
    D\varrho_\psi = 
    - \nabla \psi \, \varrho_\psi 
    - n_{K_\psi} \varrho_\psi 
    \mathcal{H}^{n-1}\mres \partial K_\psi,
\end{equation}
where $n_{K_\psi} : \partial K_\psi \to \mathbb{S}^{n-1}$ is the outward unit normal vector to $K_\psi$. 

The bulk part of $D \varrho_\psi$ gives rise to the \textit{moment measure}
\[
    \mu_\psi \eqdef 
    {(\nabla \psi)}_\sharp \bar \varrho_\psi, 
    \quad
    \text{so that}
    \quad 
    |D\bar \varrho_\psi|(\R^n) - \int_{\partial K_\psi} \bar \varrho_\psi \dd \mathcal{H}^{n-1}
    = 
    M_1(\mu_\psi) \eqdef \int_{\R^n} |y| \dd \mu_\psi.
\]
On the other hand, the surface part in~\eqref{eq.gradient_log_concave_measure} gives rise to the \textit{functional surface area measure}~\cite{rotem2023anisotropic,falah2026functional}. As a result, it is natural to define the convex potentials whose associated Gibbs measures do not have these jump discontinuities. These are called \textit{essentially continuous} convex potentials, that is, convex functions $\psi$ such that 
\[
    \mathcal{H}^{n-1}
    \left(
        \left\{
            x \in \mathbb{R}^n : \psi \text{ is discontinuous at }x
        \right\}
    \right) = 0.
\]
In particular, $\varrho_\psi \in W^{1,1}(\mathbb{R}^n)$ whenever $\psi$ is essentially continuous.

As discussed in the introduction, the moment measure describes the first variation of $\mathscr{J}$. Indeed, it was proven in~\cite{cordero2015moment} that $\mu_\psi \in \partial \mathscr{J}(\varphi)$, with $\psi = \varphi^*$, if and only if $\psi$ is essentially continuous. As a result, the Bregman divergence is defined as
\begin{align*}
    \mathcal{B}(\varphi_0, \varphi_1)
    &\eqdef
    \mathscr{J}(\varphi_0) - \mathscr{J}(\varphi_1) +
    \langle \mu_{\psi_0}, \varphi_1 - \varphi_0 \rangle,\\
    \mathcal{S}(\varphi_0, \varphi_1)
    &\eqdef
    \mathcal{B}(\varphi_0, \varphi_1) + \mathcal{B}(\varphi_1, \varphi_0)
    =
    \langle \mu_{\psi_0} - \mu_{\psi_1}, \varphi_1 - \varphi_0 \rangle.
\end{align*}
As we shall see, coercivity of the Bregman divergence becomes stability of moment measures. 

\subsection{Strong concavity in Bregman form}

Our previous strong concavity result gives the first coercivity 
estimate for $\mathcal{B}$. Given two convex potentials 
$\varphi_0,\varphi_1$, with $\psi_i=\varphi_i^*$, and setting 
$\varphi_t=(1-t)\varphi_0+t\varphi_1$, recall that
\[
    \mathscr{J}(\varphi_t)
    -(1-t)\mathscr{J}(\varphi_0)
    -t\mathscr{J}(\varphi_1)
    =\log(1+\dPL(t)).
\]
We are interested in the conditions under which the first-variation 
inequality
\begin{equation}\label{eq.first_variation_inequality}
    \lim_{t\to0^+}\frac{1}{t}\log(1+\dPL(t))
    \le
    \mathcal{B}(\varphi_0,\varphi_1)
\end{equation}
holds. While this follows from~\eqref{eq.first_variation} when  $\psi_0$ is essentially continuous, the general first-variation formula of~\cite{rotem2023anisotropic} allows us to consider more general situations such as the truncations below.

Indeed, setting $K_i=\overline{\dom\psi_i}$, let 
$
    \nu_{\psi_0}
    \eqdef
    (n_{K_0})_\sharp
    \left(
        \bar\varrho_{\psi_0}\,
        \mathcal{H}^{n-1}\mres\partial K_0
    \right)
$
denote the functional surface area measure associated with 
$\bar\varrho_{\psi_0}$. By~\cite[Theorem~1.5]{rotem2023anisotropic},
we have
\[
    \left.\frac{\dd}{\dd t}\right|_{t=0^+}
    \mathscr{J}(\varphi_0+t\varphi_i)
    =
    \int_{\mathbb{R}^n}\varphi_i\dd\mu_{\psi_0}
    +
    \int_{\mathbb{S}^{n-1}}h_{K_i}\dd\nu_{\psi_0},
    \qquad i=0,1,
\]
where $h_K(x) \eqdef \sup_{y \in K} x\cdot y$ denotes the support function of $K$. By concavity of $\mathscr{J}$ we have
\[
    \lim_{t\to0^+}\frac{1}{t}\log(1+\dPL(t))
    \le
    \mathcal{B}(\varphi_0,\varphi_1)
    +
    \int_{\mathbb{S}^{n-1}}
    (h_{K_1}-h_{K_0})\dd\nu_{\psi_0}.
\]
In particular,~\eqref{eq.first_variation_inequality} holds whenever the boundary contribution is non-positive. This is the case if $\psi_0$ is essentially continuous or if $K_1\subseteq K_0$. In Section~\ref{sec.stability_moment_maps}, we will see this is also the case of truncations of essentially continuous potentials to a common convex body.

\begin{corollary}\label{cor.Bregman_strong_concavity}
    Let $\varphi_0,\varphi_1$ be convex potentials such that
    $-\infty<\mathscr{J}(\varphi_i)<+\infty$, and assume 
    that~\eqref{eq.first_variation_inequality} holds. Then
    \begin{equation}\label{eq.Bregman_L1}
        \norm{
            \bar\varrho_{\psi_0}(\cdot + m_{\varrho_{\psi_0}})
            -\bar\varrho_{\psi_1}(\cdot + m_{\varrho_{\psi_1}})
        }_{L^1(\R^n)}
        \le
        \sqrt{C_{\rm PL}(n)}\,
        \mathcal{B}(\varphi_0,\varphi_1)^{1/2}.
    \end{equation}
    Moreover, if $\mathcal{B}(\varphi_0,\varphi_1)\le 1/n$, then
    \begin{equation}\label{eq.Bregman_W1}
        W_1\big(
            \bar\varrho_{\psi_0}(\cdot + m_{\varrho_{\psi_0}}),
            \bar\varrho_{\psi_1}(\cdot + m_{\varrho_{\psi_1}})
        \big)
        \le
        \frac{C_{\rm PL}^{W_1}}{\sqrt2}
        \sqrt{\CP(\bar\varrho_{\psi_{1/2}})}
        \,\mathcal{B}(\varphi_0,\varphi_1)^{1/2}.
    \end{equation}
\end{corollary}

\subsection{Gradient coercivity}

Our second estimate is inspired by the recent approach to the sharp stability of Brenier maps by Mérigot~\cite{merigot2026sharp}, formulated for the Kantorovitch functional.

\begin{theorem}\label{thm.control_Bregman}
    Let $\varphi_0, \varphi_1$ be such that $-\infty < \mathscr{J}(\varphi_0), \mathscr{J}(\varphi_1) < +\infty$, and such that
    \[
        \text{
            $\psi_i = \varphi_i^*$ is $L$-Lipschitz continuous in $\supp \varrho_{\psi_i}$ for 
            $i = 0,1$.
        }
    \]
    We then have the following estimates
    \begin{align}
        \mathcal{B}(\varphi_0,\varphi_1)
        &\ge
        \frac{1}{C_{\mathcal{B}}} \norm{\nabla \psi_0 - \nabla \psi_1}_{\LL^2(\bar\varrho_{\psi_0})}^4
        -
        \Ent(\bar\varrho_{\psi_0}|\bar\varrho_{\psi_1}),
    \end{align}
    where $C_{\mathcal{B}} = \frac{13824}{\pi} L^3 |D\varrho_{\psi_0}|(\R^n)$.
\end{theorem}

The proof uses an estimation of the singular set of a general Lipschitz and convex function from~\cite{carlier2025quantitative}. While this result measures the singular set with a uniform measure over a bounded ball, translating this to log-concave geometry naturally requires weighting the integrand with the corresponding log-concave measure $\bar\varrho_\phi$, which gives a cleaner global result.

\begin{lemma}\label{lemma.estimate_singular_set}
    Let $\phi$ be a Lipschitz convex function, then its singular set satisfies
    \[
        \int_{\mathbb R^n}
           \diam\bigl(\partial\phi(B_\eta(x))\bigr)^2
           \dd \bar\varrho_\phi(x)
        \leq
        \frac{432}{\pi}\Lip(\phi)^2 |D\bar \varrho_\phi|(\R^n) \, \eta.
    \]
\end{lemma}
\begin{proof}

Set $R_n \eqdef 6(\omega_{n-1}/\omega_n)\eta$. We first obtain a bound similar to~\cite[Lemma~2.3]{carlier2025quantitative} in the form of
\begin{equation}\label{eq.diam_estimate}
    \diam(\partial \phi( B_\eta(x)))
    \le
    \frac{216}{\pi}\eta
    \frac{\Delta\phi(B_{R_n}(x))}{|B_{R_n}|},
\end{equation}
for almost every $x \in \mathbb{R}^n$. For fixed $x$, choose $p_x\in\partial\phi(x)$ and replace $\phi(z)$, in the following pointwise argument, by
\[
    \phi(z)-\phi(x)-p_x\cdot(z-x).
\]
This changes neither the diameter of its subdifferential nor its Laplacian. We may therefore assume that $\phi\geq0$ and $\phi(x)=0$.

To this end, a first elementary bound gives $\diam(\partial \phi( B_\eta(x)))  \le 2 \norm{\partial \phi}_{\LL^\infty(B_\eta(x))}$. In the sequel, consider $y$ and $p$ such that
\[
    y \in B_\eta(x), \quad p \in \partial \phi(y), \quad |p| = \norm{\partial \phi}_{\LL^\infty(B_\eta(x))}.
\]
Using the subdifferential inequality with $y' = y + \eta \frac{p}{|p|} \in B_{2\eta} (x)$, we get that
\[
    \diam(\partial \phi( B_\eta(x)))
    \le
    \frac{2}{\eta} \max_{B_{2\eta}(x)}\phi.
\]
Hence it suffices to estimate this maximum, for which we consider $y_1 \in \argmax_{B_{2\eta}(x)} \phi.$

For the points $z \in B_{R_n}(x)$, we are interested only in the ones that reach this maximum, hence we take a supporting hyperplane at $y_1$. If $0\in\partial\phi(y_1)$, the conclusion is immediate. Otherwise, set
\[
    p_1 \in \partial \phi(y_1), \quad e = \frac{p_1}{|p_1|}.
\]
The issue is that it does not cut the ball $B_{R_n}$ in half through $x$, but for points in the half space $\{\sca{e}{z - x} \ge 2 \eta \}$, we have
\[
            \sca{e}{z - y_1} =
    \sca{e}{z - x} - \sca{e}{y_1 - x}
    \ge
    \sca{e}{z - x} - 2\eta \ge 0.
\]
As a result, defining $E_n \eqdef \left\{ z \in B_{R_n}(x) : \sca{e}{z - x} \ge 2 \eta \right\}$, the subdifferential inequality gives
\[
    \phi(z) \ge \phi(y_1) + \sca{p_1}{z - y_1} \ge \phi(y_1).
\]
The ratio of the volumes of $E_n$ and $B_{R_n}$ is at least $1/6$. Indeed, the volume of $E_n$ is at least that of a half ball minus a cylindrical strip of base $\omega_{n-1}$ and height $2\eta$. Hence we have
\[
    \frac{|E_n|}{|B_{R_n}|}
    \ge
    \frac{1}{2} - \frac{|\text{strip}|}{|B_{R_n}|}
    =
    \frac{1}{2} - \frac{2\eta \omega_{n-1} R_n^{n-1}}{\omega_n R_n^n}
    \ge \frac{1}{6},
\]
where we have used the definition of $R_n$.

As a result, averaging over $E_n$, we obtain that
\[
    \diam(\partial \phi( B_\eta(x)))
    \le
    \frac{12}{\eta}
    \frac{1}{|B_{R_n}|}
    \int_{B_{R_n}(x)}\phi.
\]
For a smooth convex function with a minimum at $x$, radial convexity gives
\[
    \int_{B_{R_n}(x)}\phi
    \leq
    \frac{R_n^2}{n+1}\Delta\phi(B_{R_n}(x)).
\]
Indeed, $\phi(z)\leq\sca{\nabla\phi(z)}{z-x}$ and, on every radial segment from $x$, the radial derivative is non-negative and non-decreasing. Thus
\[
\begin{aligned}
    \int_{B_{R_n}(x)}\phi
    &\leq
    \int_{\mathbb{S}^{n-1}}\int_0^{R_n}
    r^n\partial_r\phi(x+r\theta)\dd r\dd\theta\\
    &\leq
    \frac{R_n^{n+1}}{n+1}
    \int_{\mathbb{S}^{n-1}}\partial_r\phi(x+R_n\theta)\dd\theta
    =
    \frac{R_n^2}{n+1}\Delta\phi(B_{R_n}(x)).
\end{aligned}
\]
On the other hand, from the elementary bound
$
    \frac{1}{n+1}
    \left(\frac{\omega_{n-1}}{\omega_n}\right)^2
    \leq\frac{1}{2\pi},
$
we have that
$
\frac{R_n^2}{n+1} \leq \frac{18\eta^2}{\pi}$, and~\eqref{eq.diam_estimate} follows.

To finish the proof, define the convolution
$\displaystyle
    \phi_\eta\eqdef
    \frac{1}{|B_{R_n}|}
    \mathrm 1_{B_{R_n}}\star \phi,
$
since $\phi$ is Lipschitz and the convolution operation preserves the Lipschitz constant, we have $\Lip(\phi_\eta)\leq\Lip(\phi)$. In addition, we trivially have $\diam\bigl(\partial\phi(B_\eta(x))\bigr)\leq2\Lip(\phi)$, so that combining these two inequalities yields
\[
    \diam\bigl(\partial\phi(B_\eta(x))\bigr)^2
    \leq
    \frac{432}{\pi}\Lip(\phi)\eta\,\Delta\phi_\eta(x).
\]
Integration by parts gives
\begin{align*}
    \int_{\mathbb R^n}\Delta\phi_\eta\dd \bar\varrho_\phi
    =
    -
    \int_{\mathbb R^n}
        \nabla\phi_\eta \cdot 
       \dd D \bar\varrho_\phi
    \leq
    \Lip(\phi)|D \bar\varrho_\phi|(\R^n).
\end{align*}
Consequently, for every $\eta>0$,
\[
    \int_{\mathbb R^n}
       \diam\bigl(\partial\phi(B_\eta(x))\bigr)^2
       \dd \bar\varrho_\phi(x)
    \leq
    \frac{432}{\pi}\Lip(\phi)^2 |D \bar\varrho_\phi|(\R^n) \, \eta.
\]
\end{proof}

In the sequel, we provide a proof of the Bregman divergence estimates stated above, which is a combination of the singular set estimate above and Carlier's Lemma~\cite{carlier2023fenchel} that gives a stronger version of Fenchel's inequality by quantifying the duality gap. Notice that this proof holds in general for any pair of convex potentials $(\psi_0, \psi_1)$, regardless of their essential continuity. But the entropy residual is essential to make it consistent with the fact that the divergence is non-negative if and only if $\psi_0$ is essentially continuous.

\begin{proof}[Proof of Theorem~\ref{thm.control_Bregman}]
    We can assume without loss of generality that both Bregman divergence, $\mathcal{B}(\varphi_0,\varphi_1)$ and $\mathcal H(\bar \varrho_{\psi_0} | \bar \varrho_{\psi_1})$, are finite; otherwise, there is nothing to prove. In particular, this means that $\bar \varrho_{\psi_0} \ll \bar \varrho_{\psi_1}$, so that $\dom \psi_0 \subseteq \dom \psi_1$.
    
    For simplicity of notation, set
    \[
        Z_0 = \int_{\mathbb{R}^n} e^{-\psi_0} \dd x, \text{ and }
        Z_1 = \int_{\mathbb{R}^n} e^{-\psi_1} \dd x.
    \]
    So we can write the Bregman divergence as
    \begin{align*}
        \mathcal{B}(\varphi_0,\varphi_1)
        =&
        \log Z_0 - \log Z_1
        +
        \int_{\mathbb{R}^n} (\varphi_1 - \varphi_0) \dd \mu_{\psi_0}\\
        =&
        \log Z_0 - \log Z_1
        +
        \int_{\mathbb{R}^n}
        (\varphi_1(\nabla \psi_0) - \varphi_0(\nabla \psi_0))
        \dd \bar\varrho_{\psi_0} \\
        =&
        \int_{\mathbb{R}^n}
        \underbrace{
            (\varphi_1(\nabla \psi_0) + \psi_1(x) - x\cdot \nabla \psi_0)
        }_{\eqdef G_{\psi_1}(x, \nabla \psi_0) \ge 0}
        \dd \bar\varrho_{\psi_0}
        -
        \int_{\mathbb{R}^n}
        \underbrace{
            \left(
            -\psi_0 + \psi_1 -
            \log Z_0 + \log Z_1
        \right)
        }_{= \log\left(
            \frac{\bar\varrho_{\psi_0}}{\bar\varrho_{\psi_1}}
        \right)}
        \dd \bar\varrho_{\psi_0}\\
        =&
        \int_{\mathbb{R}^n}
        G_{\psi_1}(x, \nabla \psi_0)
        \dd \bar\varrho_{\psi_0}
        -
        \Ent(\bar\varrho_{\psi_0}|\bar\varrho_{\psi_1}),
    \end{align*}
    where we recall that $G_u(x,p) \eqdef u(x) + u^*(p) - x\cdot p \ge 0$ is the Fenchel divergence, and hence is non-negative by definition of the Legendre transform, and $\Ent(\cdot|\cdot)$ denotes the relative entropy.

    Since $\psi_1$ is $L$-Lipschitz on its domain, we may replace it by its global  Lipschitz convex extension $\tilde\psi_1 = (\varphi_1+\chi_{\overline B_L})^*.$
    By construction,
    \[
    \tilde\psi_1=\psi_1
    \quad\text{on }\dom\psi_1,
    \qquad
    \tilde\psi_1^*=\varphi_1+\chi_{\overline B_L}.
    \]
    Since \(|\nabla\psi_0|\le L\), we have $G_{\tilde\psi_1}(x,\nabla\psi_0(x)) = G_{\psi_1}(x,\nabla\psi_0(x))$ for \(\bar\varrho_{\psi_0}\)-almost every \(x\), and furthermore $\nabla\tilde\psi_1$ coincides $\bar\varrho_{\psi_0}$ a.e. with $\nabla\psi_1$. Thus we may assume without loss of generality that $\psi_1$ is globally $L$-Lipschitz and Lemma~\ref{lemma.estimate_singular_set} applies.
    
    As in~\cite[Lemma~A.1]{merigot2026sharp}, we use a version of the Fenchel--Young inequality with a remainder due to Carlier~\cite[Lemma~1.1]{carlier2023fenchel}: given a convex function $u$, it holds for all $x,p \in \mathbb{R}^n$ that
    \begin{equation}\label{eq.fenchel_ineq_remainder}
        G_u(x,p) \ge \frac{1}{\lambda}|x - \prox_{\lambda u}(x + \lambda p)|^2
    \end{equation}
    for some $\lambda > 0$, where proximal operator associated with a convex function $u$ is given by
    \[
        \prox_{\lambda u}(\bar x) \eqdef
        \argmin_{y \in \mathbb{R}^n}
        \frac{1}{2}|y - \bar x|^2 + \lambda u(y)
        =
        (\id + \lambda \partial u)^{-1}(\bar x).
    \]

    Setting $x_\lambda \eqdef \prox_{\lambda \psi_1}(x + \lambda \nabla \psi_0(x))$, it follows from the first-order optimality conditions for the minimization problem defining the proximal operator that
    \[
        x - x_\lambda = \lambda(\nabla\psi_1(x_\lambda) - \nabla \psi_0(x)).
    \]
    As a result, using the elementary inequality $|a + b|^2 \ge \frac{1}{2}|a|^2 - |b|^2$ with~\eqref{eq.fenchel_ineq_remainder} we obtain that
    \begin{align*}
        \int_{\mathbb{R}^n}
        G_{\psi_1}(x, \nabla \psi_0)
        \dd \bar\varrho_{\psi_0}
        &\ge
        \frac{1}{\lambda}\int_{\mathbb{R}^n}
        |x - x_\lambda|^2
        \dd \bar\varrho_{\psi_0}(x)\\
        &=
        \lambda
        \int_{\mathbb{R}^n}
        |\nabla \psi_0(x) - \nabla \psi_1(x_\lambda)|^2
        \dd \bar\varrho_{\psi_0}(x)\\
        &\ge
        \frac{\lambda}{2} \norm{\nabla \psi_1 - \nabla \psi_0}^2_{\LL^2(\bar\varrho_{\psi_0})}
        -
        \lambda
        \int_{\mathbb{R}^n}
        |\nabla \psi_1(x) - \nabla \psi_1(x_\lambda)|^2
        \dd \bar\varrho_{\psi_0}(x)
    \end{align*}

    The second integral can be bounded from above as in Lemma~\ref{lemma.estimate_singular_set}, by choosing $\eta = 2L\lambda$ and recalling that
    \[
        |x - x_\lambda|
        \le \lambda|\nabla \psi_1(x_\lambda) - \nabla \psi_0(x)|
        \le 2L\lambda.
    \]
    Since $\psi_0$ and $\psi_1$ are both $L$-Lipschitz, the proof of Lemma~\ref{lemma.estimate_singular_set}, with $\bar\varrho_{\psi_1}$ replaced by $\bar\varrho_{\psi_0}$ in the integration by parts, gives
    \begin{align*}
        \int_{\mathbb{R}^n}
        |\nabla \psi_1(x) - \nabla \psi_1(x_\lambda)|^2
        \dd \bar\varrho_{\psi_0}(x)
        &\le
        \int_{\mathbb{R}^n}
        {\diam(\partial \psi_1(B_\eta(x)))}^2
        \dd \bar\varrho_{\psi_0}(x) \le \frac{864}{\pi}L^3|D \bar\varrho_\phi|(\R^n) \lambda.
    \end{align*}
    We can therefore control the integral of the duality gap from below as
    \[
        \int_{\mathbb{R}^n}
        G_{\psi_1}(x, \nabla \psi_0)
        \dd \bar\varrho_{\psi_0}
        \ge
        \frac{\lambda}{2} \norm{\nabla \psi_1 - \nabla \psi_0}^2_{\LL^2(\bar\varrho_{\psi_0})}
        - \frac{864}{\pi}L^3|D \bar\varrho_\phi|(\R^n) \lambda^2 .
    \]
    We can then choose
    $\displaystyle
        \lambda =
        \frac{\pi\norm{\nabla \psi_1 - \nabla \psi_0}^2_{\LL^2(\bar\varrho_{\psi_0})}}
        {3456L^3 |D \bar\varrho_\phi|(\R^n)},
    $
    obtaining
    \[
        \int_{\mathbb{R}^n}
        G_{\psi_1}(x, \nabla \psi_0)
        \dd \bar\varrho_{\psi_0}
        \ge
        \frac{1}{C_{\mathcal{B}}} \norm{\nabla \psi_1 - \nabla \psi_0}^4_{\LL^2(\bar\varrho_{\psi_0})},
        \text{ with }
        C_{\mathcal{B}} = \frac{13824L^3 |D \bar\varrho_\phi|(\R^n)}{\pi}.
    \]

    % For the symmetrized divergence estimate it suffices to average the previous estimates while swapping $\psi_0$ with $\psi_1$, and the result follows.
\end{proof}

\section{Quantitative stability of Gibbs measures and moment maps}\label{sec.stability_moment_maps}

In this section we develop our most important applications of the coercivity estimates conferred by the landscape of $\mathscr{J}$, the stability of the inverse moment measure problem. As discussed in the introduction, see~\eqref{eq.first_variation}, these objects emerge as the first variation of $\mathscr{J}$, but they also generalize the notion of surface area measure of a convex body to the context of a log-concave measure.

Given $\mu \in \mathscr{P}_1(\mathbb{R}^n)$, the inverse moment measure problem consists of finding $\psi_\mu$ such that 
\[
    \mu_{\psi_\mu} = \mu. 
\] 
It was proven in~\cite{cordero2015moment,santambrogio2016dealing} that there is a unique essentially continuous $\psi$ if and only if $\mu$ is centered at $0$ and not concentrated on a hyperplane. Here uniqueness is understood up to translations, as translating a potential does not change its moment measure. 

Since the first variation of $\mathscr{J}(\varphi)$ is $\mu_\psi$, with $\psi = \varphi^*$, one approach is to choose 
\[
    \psi_\mu = \varphi_\mu^*, 
    \qquad 
    \text{where}
    \qquad 
    \varphi_\mu^* \in 
    \argmax_{\varphi \in L^1(\mu)}  \mathscr{J}_\mu(\varphi) 
    \eqdef 
    \mathscr{J}(\varphi) - \int_{\mathbb{R}^n} \varphi \dd \mu,
\] 
so the fixed point condition becomes the Euler--Lagrange equations of the maximization above. 

We first study the following stability of the map 
\[
    \mu \mapsto \varrho_\mu, \quad \varrho_\mu \eqdef \bar \varrho_{\psi_\mu}.
\]
As mentioned in the introduction, the gain from~\cite{machado2025quantitative,bonnet2026quantitative} is the better dimensional constant and the centering translations from Prékopa--Leindler. To this end, we must make quantitative the hypothesis of not being concentrated in a hyperplane, which can be done with the following functional 
\begin{equation}\label{eq.Theta_definition}
 \Theta(\varrho_\psi)
 \eqdef\inf_{\theta\in\mathbb S^{n-1}}
 \Theta_\theta(\varrho_\psi),
 \qquad
 \Theta_\theta(\varrho_\psi)
 \eqdef |D_\theta\varrho_\psi|(\R^n),
 \quad \theta\in\mathbb S^{n-1}.
\end{equation}
Which can also be understood at the level of the associated moment measure and we make the slight abuse of notation
\[
    \Theta(\mu_\psi) \eqdef \Theta(\varrho_\psi).
\]
This functional has recently been studied in~
\cite{machado2025quantitative,bonnet2026quantitative} for the stability of
moment measures and of the Minkowski problem~\cite{boroczky2026quantitative}. While it has many compelling features, we shall see below that it controls the growth of a given convex potential $\psi$, as well as the Cheeger and Poincaré constants of $\varrho_\psi$.

\begin{theorem}\label{th:stability-gibbs}
Let $\mu,\nu$ be centered probability measures with finite first
moment, and assume
that $\Theta(\mu),\Theta(\nu)\geq\vartheta>0$ and
$M_1(\mu),M_1(\nu)\leq M$. Then
\begin{align}
 \norm{\varrho_\mu-\varrho_\nu}_{L^1(\mathbb R^n)}
 &\leq C_{\varrho,L^1}
 \Bigg\{W_1(\mu,\nu)\Bigg[
 \log\frac{2eM}{\vartheta}
 +\frac1n\log\frac{64M}{W_1(\mu,\nu)}
 \Bigg]\Bigg\}^{1/2},
 \label{eq.stability_Gibbs_L1}\\
 W_1(\varrho_\mu,\varrho_\nu)
 &\leq C_{\varrho,W_1}
 \Bigg\{W_1(\mu,\nu)\Bigg[
 \log\frac{2eM}{\vartheta}
 +\frac1n\log\frac{64M}{W_1(\mu,\nu)}
 \Bigg]\Bigg\}^{1/2},
 \label{eq.stability_Gibbs_W1}
\end{align}
where
$%\displaystyle
 C_{\varrho,L^1}
 =c_1\frac{n^{3/2}}{\sqrt\vartheta}$, 
 $ 
 C_{\varrho,W_1}
 =c_2\frac{n^2}{\vartheta^{3/2}},
$
and $c_1,c_2>0$ are universal constants.
\end{theorem}

These improvements are fundamental to the leverage the gradient coercivity from Theorem~\ref{thm.control_Bregman} and study the stability of the moment map application 
\[
    \mu \mapsto \nabla \psi_\mu.
\]

\begin{theorem}
\label{thm.stability_moment_maps_Rn}
Let $\mu,\nu\in\mathcal K_{L,\vartheta}$, the class defined in the introduction, and set $\varrho_{1/2}=(\varrho_\mu+\varrho_\nu)/2$. Then it holds that
\begin{equation}
\|\nabla\psi_\mu-\nabla\psi_\nu\|_{L^2(\varrho_{1/2})}
\leq
C_{\nabla\psi,L^2}
\Bigg\{
W_1(\mu,\nu)\Bigg[
\log\frac{2eL}{\vartheta}
+\frac1n\log\frac{64L}{W_1(\mu,\nu)}
\Bigg]\Bigg\}^{1/8},
\label{eq.moment_map_stability}
\end{equation}
where
$ %\displaystyle
 C_{\nabla\psi,L^2}
 =c_3\frac{n^{3/8}L^{5/4}}{\vartheta^{3/8}},
$
and $c_3>0$ is a universal constant.
\end{theorem}

\subsection{Growth estimates, and interpolation of Poincaré and Cheeger constants}\label{subsec.truncation}

Throughout this section, fix some $\mu \in \mathscr{P}_1(\R^n)$ having the moment measure representation with a convex potential $\psi_\mu$, $\varrho_\mu = \varrho_{\psi_\mu}$ and $\varphi_\mu = \psi_\mu^*$. We first obtain the following dimension-free growth rate estimate.

\begin{lemma}\label{lemma:psi-lower-bound}
Let $\psi$ be a convex potential such that $\varrho_\psi=e^{-\psi}\in\Prob_1(\Rsp^n)$ and satisfy $\vartheta\eqdef\Theta(\varrho_\psi)>0$.
Letting $z_\star\in\argmin\psi$, we have
\begin{equation}\label{eq:psi-growth}
 \psi(z)\geq\frac{\vartheta}{2}\abs{z-z_\star}-b_\psi,
 \qquad
 b_\psi\eqdef\int_{\Rsp^n}\psi^*\,\dd\mu,
 \quad
 \mu=(\nabla\psi)_\sharp\varrho_\psi.
\end{equation}
Moreover, the constant $b_\psi$ satisfies
\begin{equation}\label{eq:bmu}
 b_\psi\le n-\min\psi.
\end{equation}
\end{lemma}

\begin{proof}
We first note that by Fenchel--Young's inequality, applied to
$(z_\star,y)$,
\[
 \psi(x)+\psi^*(y)-\sca{z_\star}{y}
 \geq\psi(z_\star)+\psi^*(y)-\sca{z_\star}{y}
 \geq0.
\]
Applying Fenchel--Young again, but this time to $(x,y)$, we get
\[
 \psi(x)+\psi^*(y)-\sca{z_\star}{y}
 =\psi(x)+\psi^*(y)-\sca{x}{y}+\sca{x-z_\star}{y}
 \geq\sca{x-z_\star}{y}.
\]
Taking the maximum of these estimates, we deduce that
\[
 \psi(x)+\psi^*(y)-\sca{z_\star}{y}
 \geq\sca{x-z_\star}{y}_+.
\]
Integrating this inequality with respect to $y$, using that $\mu$ is
centered and recalling the definition of $b_\psi$, we deduce that
\[
 \psi(x)+b_\psi
 \geq\int\sca{x-z_\star}{y}_+\,\dd\mu(y)
 =\frac12\int\abs{\sca{x-z_\star}{y}}\,\dd\mu(y)
 \geq\frac{\vartheta}{2}\abs{x-z_\star},
\]
and the growth estimate follows. From the definition of $b_\psi$,
we directly get
\[
 b_\psi=\int_{\Rsp^n}\psi^*\,\dd\mu
 =\int_{\Rsp^n}\inner{x|\nabla\psi(x)}\,\dd\varrho_\psi(x)
 -\int_{\Rsp^n}\psi(x)\,\dd\varrho_\psi(x)
 \leq n-\min\psi.\qedhere
\]
\end{proof}

A first consequence of these growth estimates is a connection between the $\Theta(\rho)$ and the isoperimetric profile of $\rho$, and hence to its Poincaré and Cheeger constants. From~\cite{bobkov1999isoperimetric,kannanits1995isoperimetric} we know that $\CP(\varrho)$ is associated with its isoperimetric profile through the Cheeger constant $\operatorname{Is}(\varrho)$ defined using the Euclidean outer Minkowski perimeter 
\[
 \operatorname{Is}(\varrho)
 \eqdef\inf_{0<\varrho(A)<1}
 \frac{\varrho^+(A)}{\min\{\varrho(A),1-\varrho(A)\}},
\]
where $ \displaystyle \varrho^+(A) \eqdef \liminf_{\varepsilon \to 0} \frac{\varrho(A_\varepsilon\setminus A)}{\varepsilon}$ and $A_\varepsilon \eqdef \{\dist(x, A) < \varepsilon\}$. 

The estimates below relate $\Theta$ to the Cheeger and Poincaré constants. More importantly, they establish that $\Theta$ is log-concave under Asplund interpolation, which gives interpolation bounds for these constants. For convex bodies, this log-concavity follows from the Brunn--Minkowski inequality applied to orthogonal projections, see~\cite[Theorem~4]{berg2018logconcavity}. In the log-concave setting, the proof borrows ideas from~\cite{colesanti2016linear}, but to the best of our knowledge the log-concavity of $\Theta$, together with the resulting estimates for the Cheeger and Poincaré constants, is new.

\begin{proposition}
\label{prop.Theta_interpolation}\label{prop.Theta_isoperimetry}
For every log-concave probability density $\varrho$ on $\R^n$,
\begin{equation}\label{eq.Theta_Cheeger_Poincare_comparison}
 \frac{C}{n} \Theta(\varrho)
 \leq\operatorname{Is}(\varrho)
 \leq\Theta(\varrho), 
 \quad 
 \text{ and } 
 \quad 
 \frac{1}{\pi\Theta(\varrho)^2}
 \leq \CP(\varrho)
 \leq
 {
 \left( 
    \frac{2 \, n}{C\, \Theta(\varrho)}
 \right)
 }^2.
\end{equation}
where $C = \log 2 / 8$. Also, for log-concave $\varrho_{\psi_0}$ and $\varrho_{\psi_1}$, their Asplund interpolation $\varrho_{\psi_t}$ satisfies
\begin{equation}\label{eq.Theta_interpolation}
 \Theta(\varrho_{\psi_t})\geq\Theta(\varrho_{\psi_0})^{1-t}\Theta(\varrho_{\psi_1})^t.
\end{equation}
\end{proposition}

\begin{proof}
By convolution with a Gaussian, we may assume that $\varrho$ is a $\mathscr{C}^1$ log-concave probability measure and write $\varrho = \varrho_\psi = e^{-\psi}$. We begin with a codimension-one representation of $\Theta$.
We let $P_{\theta^\perp}\varrho$ denote the Asplund shadow in
the direction $\theta$ as 
\[
 P_{\theta^\perp}\varrho(y)
 \eqdef\sup_{s\in\R}\varrho(y+s\theta),
 \qquad y\in\theta^\perp.
\]
Since $\varrho$ is $\mathscr{C}^1$ for every $\theta\in\mathbb S^{n-1}$,
it holds that
\begin{equation}\label{eq.Theta_shadow_identity}
 \Theta_\theta(\varrho_\psi)
 =\int_{\R^n}|\theta\cdot \nabla \varrho_\psi|\,\dd x
 =2\int_{\theta^\perp}P_{\theta^\perp}\varrho_\psi(y)\,\dd y.
\end{equation}
Indeed, the first equality follows from
$\partial_\theta\varrho_\psi
=-(\theta\cdot\nabla \psi)\varrho_\psi$.
On each line $y+\R\theta$, the restriction of
$\varrho_\psi$ is an integrable log-concave function:
it increases to its maximum and then decreases to zero.
Hence, from the fundamental theorem of calculus we have 
\[
    \int_{\mathbb{R}} |\theta\cdot \nabla \varrho_\psi(y + t \theta)| \dd t 
    = 
    2 P_{\theta^\perp}\varrho(y),
\]
so that Fubini gives~\eqref{eq.Theta_shadow_identity}. 

To prove~\eqref{eq.Theta_Cheeger_Poincare_comparison}, it suffices to check the identities relating $\Theta(\varrho)$ and $\operatorname{Is}(\varrho)$, as the Cheeger and Buser inequalities for log-concave measures
\cite{deponti2021sharp} give
\begin{equation}\label{eq.Cheeger_Poincare_comparison}
 \frac{1}{\sqrt{\pi\CP(\varrho)}}
 \leq\operatorname{Is}(\varrho)
 \leq\frac{2}{\sqrt{\CP(\varrho)}}.
\end{equation}

For a fixed direction $\theta$, take a median
$m_\theta$ of the one-dimensional marginal
$x\mapsto x\cdot\theta$. Testing the halfspace
$H_\theta=\{x:x\cdot\theta\leq m_\theta\}$
in the definition of $\operatorname{Is}(\varrho)$,
and using~\eqref{eq.Theta_shadow_identity}, we obtain
\[
 \operatorname{Is}(\varrho)
 \leq 2\int_{\theta^\perp}
 \varrho(y+m_\theta\theta)\,\dd y
 \leq 2\int_{\theta^\perp}
 P_{\theta^\perp}\varrho(y)\,\dd y
 =\Theta_\theta(\varrho).
\]
Taking the infimum over $\theta$ gives the upper
bound in~\eqref{eq.Theta_Cheeger_Poincare_comparison}.

On the other hand, the isoperimetric inequality of
Kannan--Lov\'asz--Simonovits
\cite{kannanits1995isoperimetric}, see also
\cite[Remark~3.1]{bobkov1999isoperimetric}, asserts
that every log-concave probability measure $\varrho$
satisfies
\begin{equation}\label{eq:kls_Cheeger}
 \operatorname{Is}(\varrho)
 \geq
 \frac{\log 2}{2}
 {\left(
    \int_{\R^n}|x-m_\varrho|\,\dd\varrho(x)
 \right)}^{-1}
 .
\end{equation}

We now use the growth estimate of
Lemma~\ref{lemma:psi-lower-bound}.
Writing $\varrho=\varrho_\psi$, letting
$\vartheta=\Theta(\varrho)$ and choosing
$z_\star\in\argmin\psi$, we have
\[
 \frac{\vartheta}{2}|x-z_\star|
 \leq \psi(x)+b_\psi.
\]
Integrating against $\varrho$, using Fenchel
equality and integration by parts, we obtain
\[
 \frac{\vartheta}{2}
 \int_{\R^n}|x-z_\star|\,\dd\varrho(x)
 \leq
 \int_{\R^n}\psi\,\dd\varrho+b_\psi
 =
 \int_{\R^n}x\cdot\nabla\psi\,\dd\varrho
 =n.
\]
Consequently,
\[
 \begin{aligned}
 \int_{\R^n}|x-m_\varrho|\,\dd\varrho(x)
 &\leq
 2\int_{\R^n}|x-z_\star|\,\dd\varrho(x)
 \leq\frac{4n}{\vartheta}.
 \end{aligned}
\]
Combining this estimate with~\eqref{eq:kls_Cheeger}
gives the lower bound, completing the proof of
\eqref{eq.Theta_Cheeger_Poincare_comparison}.

Finally, we establish the log-concavity of $\Theta$
under Asplund interpolation. The key observation is
that projection commutes exactly with Asplund
interpolation: 
\begin{equation}\label{eq.Asplund_projection_commutation}
\begin{aligned}
    P_{\theta^\perp}\varrho_{\psi_t}(y)
    &= 
    \sup_{s \in \mathbb{R}} \varrho_{\psi_t}(y + s \theta) 
    = 
    \sup_{s \in \mathbb{R}} 
    \sup_{
        \substack{
            y = (1-t)y_0 + ty_1 \\
            s = (1-t)s_0 + ts_1
        }
    }
    {\varrho_{\psi_0}(y_0 +s_0 \theta)}^{1-t} {\varrho_{\psi_1}(y_1 +s_1 \theta)}^{t}\\ 
    &=\sup_{y=(1-t)y_0+ty_1}
    \big(P_{\theta^\perp}\varrho_{\psi_0}(y_0)\big)^{1-t}
    \big(P_{\theta^\perp}\varrho_{\psi_1}(y_1)\big)^t.
\end{aligned}
\end{equation}
As a result, the triple $(P_{\theta^\perp}\varrho_{\psi_0}, P_{\theta^\perp}\varrho_{\psi_1}, P_{\theta^\perp}\varrho_{\psi_t})$ satisfies the Prékopa condition. Hence using~\eqref{eq.Theta_shadow_identity} along with the Prékopa--Leindler inequality applied to this triplet in the $y \in \mathbb{R}^{n-1}$ variable gives for all $\theta \in \mathbb{S}^{n-1}$ that 
\[
 \Theta_\theta(\varrho_{\psi_t})
 \geq
 \Theta_\theta(\varrho_{\psi_0})^{1-t}
 \Theta_\theta(\varrho_{\psi_1})^t.
\]
Taking the infimum over $\theta\in\mathbb S^{n-1}$
yields~\eqref{eq.Theta_interpolation}.
\end{proof}

A second application of Lemma~\ref{lemma.growth_estimates} are the following tail estimates as a function of $\Theta$.

\begin{lemma}\label{lemma.growth_estimates}
Let $\mu\in\Prob_1(\Rsp^n)$ be centered, assume that $\vartheta \eqdef \Theta(\mu)>0$, and let $\varrho_\mu$ be the associated centered Gibbs measure. Then
\begin{enumerate}
    \item[(i)] for all $R > 0$ the tail estimates hold
    $\displaystyle
        \varrho_\mu(B_R^c)
        \leq 
         \exp\left[
            (1+\log 2)n-\frac{\vartheta R}{4}
        \right]
    $
    \item[(ii)] for all $R > 0$ we have
    $\displaystyle
        \int_{B_R^c}|x| \dd\varrho_\mu(x)
        \leq
         \left(R+\frac4\vartheta\right)\exp\left[
            (1+\log 2)n-\frac{\vartheta R}{4}
        \right]
    $
    \item[(iii)] for all $R>0$,
      $\displaystyle
      |D\varrho_\mu|(B_R^c)
      \leq M_1(\mu) \exp\left[
        (1+\log 2)n-\frac{\vartheta R}{4}
    \right].$
\end{enumerate}
\end{lemma}

\begin{proof}
We start by proving exponential moment bounds. Setting $b_\mu \eqdef  \int_{\mathbb{R}^n} \varphi_\mu \dd \mu$ and $z_\mu \in \argmin \psi_\mu$, recall from~\eqref{eq:psi-growth} and~\eqref{eq:bmu} that
\[
    \frac{\vartheta}{2}|x-z_\mu|
    \leq \psi_\mu(x)+b_\mu,
    \qquad
    b_\mu+\min\psi_\mu\leq 
    \int_{\mathbb R^n}\psi_\mu\,\dd\varrho_\mu+b_\mu=n.
\]
Since $\varrho_\mu$ is centered, integrating the growth estimate gives
\[
    \frac{\vartheta}{2}|z_\mu|
    \leq
    \int_{\mathbb R^n}\frac{\vartheta}{2}|x-z_\mu|
    \,\dd\varrho_\mu(x)
    \leq n.
\]
Consequently,
\begin{equation}\label{eq.aux_pointwise_growth}
    \frac{\vartheta}{4}|x|
    \leq
    \frac{\vartheta}{4}|x-z_\mu|
    +\frac{\vartheta}{4}|z_\mu|
    \leq
    \frac{\psi_\mu(x)+b_\mu}{2}+\frac n2
    \leq
    \frac{\psi_\mu(x)-\min\psi_\mu}{2}+n,
\end{equation}
so that using this with the convexity of $\psi_\mu$
\[
    \psi_\mu\left(\frac{x+z_\mu}{2}\right)-\min\psi_\mu
    \leq \frac{\psi_\mu(x)-\min\psi_\mu}{2}.
\]
Using the change of variables $y=(x+z_\mu)/2$, we obtain
\begin{align*}
    \int_{\mathbb R^n}
    e^{(\psi_\mu-\min\psi_\mu)/2}\,\dd\varrho_\mu
    &=
    e^{-\min\psi_\mu}
    \int_{\mathbb R^n}
    e^{-(\psi_\mu(x)-\min\psi_\mu)/2}\,\dd x
    \leq
    \int_{\mathbb R^n}
    e^{-\psi_\mu((x+z_\mu)/2)}\,\dd x
    =2^n.
\end{align*}
Combining this with the preceding pointwise estimate gives
\[
    \int_{\mathbb R^n}
    e^{\vartheta|x|/4}\,\dd\varrho_\mu(x)
    \leq (2e)^n.
\]
Markov's inequality therefore yields
\[
    \varrho_\mu(B_R^c)
    \leq
    (2e)^n e^{-\vartheta R/4}
    =
    \exp\left[
        (1+\log 2)n-\frac{\vartheta R}{4}
    \right],
\]
which proves (i).

To prove item (ii), by the layer-cake formula we have 
\begin{align*}
    \int_{B_R^c}|x|\,\dd\varrho_\mu(x)
    &=
    R\varrho_\mu(B_R^c)
    +\int_R^\infty\varrho_\mu(B_r^c)\,\dd r
    \leq
    (2e)^n\left(
        Re^{-\vartheta R/4}
        +\int_R^\infty e^{-\vartheta r/4}\,\dd r
    \right)\\
    &=
    \left(R+\frac4\vartheta\right)
    \exp\left[
        (1+\log 2)n-\frac{\vartheta R}{4}
    \right].
\end{align*}

Finally, for the total variation estimate, the structure of the derivative of $\varrho_\mu$ gives 
\begin{equation}\label{eq.total_variation_first_moment}
    |D\varrho_\mu|(\mathbb R^n)
    =
    \int_{\mathbb R^n}|\nabla\psi_\mu|
    \,\dd\varrho_\mu
    =
    M_1(\mu).
\end{equation}
For $t>0$, consider the convex sublevel sets
$K_t \eqdef \{x\in\mathbb R^n: \psi_\mu(x)\leq\min\psi_\mu+t\}$, so that a direct inspection using convexity implies
$\displaystyle
    z_\mu+\frac12(K_{2t}-z_\mu)\subseteq K_t,
$ and finally monotonicity of Euclidean perimeter under inclusion of convex bodies yields
$
    \Per (K_{2t})
    \leq 2^{n-1}\Per(K_t).
$
Using the coarea formula and
this perimeter estimate, we obtain
\begin{align*}
    \int_{\mathbb R^n}
    e^{(\psi_\mu-\min\psi_\mu)/2}
    \,\dd|D\varrho_\mu|
    &=
    e^{-\min\psi_\mu}
    \int_0^\infty
    e^{-t/2}\Per(K_t)\,\dd t
    =
    2e^{-\min\psi_\mu}
    \int_0^\infty
    e^{-s}\Per(K_{2s})\,\dd s\\
    &\leq
    2^n e^{-\min\psi_\mu}
    \int_0^\infty
    e^{-s}\Per(K_s)\,\dd s
    =
    2^n|D\varrho_\mu|(\mathbb R^n)\\
    &=
    2^nM_1(\mu).
\end{align*}
Using again the pointwise estimate~\eqref{eq.aux_pointwise_growth}, we conclude that
\begin{align*}
    |D\varrho_\mu|(B_R^c)
    &\le e^{-\frac{\vartheta}{4}R}
    \int_{B_R^c} e^{\frac{\vartheta}{4}|x|} 
    \dd |D \varrho_\mu| 
    \le 
    e^{-\frac{\vartheta}{4}R}
    \int_{\mathbb R^n}
    e^{n + (\psi_\mu-\min\psi_\mu)/2}
    \dd|D\varrho_\mu|\\
    &\le 
    M_1(\mu)
    \exp\left[
        (1+\log 2)n-\frac{\vartheta R}{4}
    \right]
\end{align*}
which proves (iii).
\end{proof}

In the remainder of this section, $\mu,\nu$ satisfy the assumptions of Theorem~\ref{th:stability-gibbs} and $W_1(\mu,\nu)>0$. For consistency, we have that 
\[
 \vartheta\leq M_1(\mu),\qquad
 \vartheta\leq M_1(\nu),\qquad
 W_1(\mu,\nu)\leq2M.
\]
To finish our stability results, the goal is to exploit both coercivities of the symmetrized Bregman divergence
\[
    \mathcal{S}(\varphi_\mu, \varphi_\nu) = 
    \inner{\varphi_\nu - \varphi_\mu, \mu - \nu}.
\]
If we could prove that $\varphi_\mu, \varphi_\nu$ are Lipschitz continuous, the result would follow from Kantorovich--Rubinstein duality. In the full generality of our results, this will not be the case, so we perform a truncation argument as mentioned above. 

To this end, for $i\in\{\mu,\nu\}$ and $B_R=B_R(0)$, we define the truncated counterparts
\[
 Z_{i,R}\eqdef\varrho_i(B_R),\qquad
 \varrho_{i,R}\eqdef\frac{\varrho_i}{Z_{i,R}}\mathrm 1_{B_R},
 \qquad
 \psi_{i,R}\eqdef\psi_i+\log Z_{i,R}+\chi_{B_R},
 \qquad
 \varphi_{i,R}\eqdef\psi_{i,R}^*.
\]
Hence $\varrho_{i,R}=e^{-\psi_{i,R}}$, and since $\psi_{i,R}$ coincides with $\psi_i$ inside $B_R$ up to an additive constant, and is $+\infty$ outside $B_R$, each $\varphi_{i,R}$ is defined on $\mathbb R^n$ and is $R$-Lipschitz. This truncation also induces approximations for moment measures 
\[
 \mu_R\eqdef(\nabla\psi_\mu)_\sharp\varrho_{\mu,R},
 \qquad
 \nu_R\eqdef(\nabla\psi_\nu)_\sharp\varrho_{\nu,R}.
\]
Finally, we let $m_{i,R}$ denote the barycenter of $\varrho_{i,R}$.

Since the truncation argument is common to both the stability of Gibbs measures and moment maps, we provide it here in an unified way. The radius $R$ is chosen depending on the value of $W_1(\mu,\nu)$, and is fixed as 
\begin{equation}\label{eq.Gibbs_truncation_radius}
 R \eqdef 
 \frac{4n}{\vartheta}
 \left[
  \log\frac{2eM}{\vartheta}
  +\frac1n\log\frac{64M}{W_1(\mu,\nu)}
 \right].
\end{equation}

\begin{lemma}\label{lemma.truncation}
With the notation above, for $i\in\{\mu,\nu\}$ we have
\begin{enumerate}[label=\textup{(\roman*)}, itemsep=0.4em, topsep=0.4em]
    \item the truncation errors satisfy
    \[
    \begin{aligned}           
    \norm{
        \varrho_i -\varrho_{i,R}
        }_{L^1}\le\frac{W_1(\mu,\nu)}{32M},
    &\qquad
    |D\varrho_i|(B_R^c)\le\frac{W_1(\mu,\nu)}{64},\\
        W_1(\varrho_i,\varrho_{i,R})&+|m_{i,R}|
        \le
        \frac{R\,W_1(\mu,\nu)}{12M}.
    \end{aligned}
    \]
    \item $W_1(\mu_R,\nu_R)\le\frac{33}{31}W_1(\mu,\nu)$, and the truncated potentials' Bregman divergences satisfy
    \[
        \mathcal{S}(\varphi_{\mu,R},\varphi_{\nu,R})
        \le
        \frac{66}{31}R\,W_1(\mu,\nu).
    \]
\end{enumerate}
\end{lemma}

\begin{proof}
A direct inspection combining the truncation radius and the growth Lemma~\ref{lemma.growth_estimates} gives
\begin{equation}\label{eq.Gibbs_combined_tail}
 \varrho_i(B_R^c)
 \leq\frac{W_1(\mu,\nu)}{64M},
 \quad
 \int_{B_R^c}|x|\,\dd\varrho_i
 \leq\left(R+\frac4\vartheta\right)
       \frac{W_1(\mu,\nu)}{64M},
 \quad
 |D\varrho_i|(B_R^c)
 \leq\frac{W_1(\mu,\nu)}{64}.
\end{equation}
In particular $Z_{i,R}\geq31/32$, and $\norm{\varrho_i-\varrho_{i,R}}_{L^1}=2\varrho_i(B_R^c)$, which give the error in $\norm{\cdot}_{L^1}$. 

To estimate the $W_1$ truncation error, we split
\[
 \varrho_i
 =\varrho_i\mres B_R+\varrho_i\mres B_R^c
 =Z_{i,R}\,\varrho_{i,R}+\varrho_i\mres B_R^c.
\]
Keeping the common mass fixed at zero cost and coupling the remaining mass $\varrho_i\mres B_R^c$ with $(1-Z_{i,R})\varrho_{i,R}$ by a product coupling, we obtain the admissible coupling
\[
 \gamma_i
 \eqdef
 (\id,\id)_\sharp(\varrho_i\mres B_R)
 +(\varrho_i\mres B_R^c)\otimes\varrho_{i,R}
 \in\Pi(\varrho_i,\varrho_{i,R}).
\]
Using this coupling we obtain the following $W_1$ truncation error
\begin{align*}
     W_1(\varrho_i,\varrho_{i,R})
     &\le
     \int_{B_R^c\times B_R}|x-y|\,\dd(\varrho_i\otimes\varrho_{i,R})(x,y)\\
     &\le
     \int_{B_R^c}|x|\,\dd\varrho_i+R\,\varrho_i(B_R^c)
     \le
     \left(2R+\frac4\vartheta\right)\frac{W_1(\mu,\nu)}{64M}.
\end{align*}
Since $\varrho_i$ is centered, $m_{i,R}=-Z_{i,R}^{-1}\int_{B_R^c}x\,\dd\varrho_i$, so that $|m_{i,R}|\le\frac{32}{31}\left(R+\frac4\vartheta\right)\frac{W_1(\mu,\nu)}{64M}$. Since $R\ge4/\vartheta$, this proves item~(i).

For the target measures, write $\mu=Z_{\mu,R}\mu_R+(\nabla\psi_\mu)_\sharp(\varrho_\mu\mres B_R^c)$. A similar coupling, now using~\eqref{eq.total_variation_first_moment}, gives
\[
 W_1(\mu,\mu_R)
 \leq |D\varrho_\mu|(B_R^c)
 +\frac{1-Z_{\mu,R}}{Z_{\mu,R}}M_1(\mu)
 \le
 \left(\frac{1}{64}+\frac{1}{62}\right)W_1(\mu,\nu),
\]
and similarly for $\nu$, so that $W_1(\mu_R,\nu_R)\leq\frac{33}{31}W_1(\mu,\nu)$. Next, the two truncated potentials satisfy~\eqref{eq.first_variation_inequality}, in both orders. Indeed, along their Asplund interpolation the interior contribution to the derivative is given by the first variation formula, while the domains remain inside $\overline{B_R}$, so that the boundary contribution is non-positive. As a result, Corollary~\ref{cor.Bregman_strong_concavity} shows that both Bregman divergences are non-negative, and therefore bounded by their sum
\[
 \mathcal{S}(\varphi_{\mu,R},\varphi_{\nu,R})
 =
 \int_{\mathbb{R}^n}(\varphi_{\nu,R}-\varphi_{\mu,R})\,\dd(\mu_R-\nu_R)
 \le
 2R\,W_1(\mu_R,\nu_R),
\]
where we used the Kantorovich--Rubinstein duality, since $\varphi_{\nu,R}-\varphi_{\mu,R}$ is $2R$-Lipschitz. Using a direct application of the triangle inequality, this proves item~(ii).
\end{proof}

\subsection{Proofs of Theorems~\ref{th:stability-gibbs} and~\ref{thm.stability_moment_maps_Rn}}

We finally gather all the ingredients for the stability results using the truncation estimates deduced above. By the choice~\eqref{eq.Gibbs_truncation_radius} of $R$, to prove~\eqref{eq.stability_Gibbs_L1}, \eqref{eq.stability_Gibbs_W1} and~\eqref{eq.moment_map_stability} it suffices to establish the following bounds in the small regime specified below:
\begin{equation}\label{eq.stability_in_terms_of_R}
\begin{gathered}
    \norm{\varrho_\mu-\varrho_\nu}_{L^1}
    \le
    Cn{\left(R\,W_1(\mu,\nu)\right)}^{1/2},
    \quad
    W_1(\varrho_\mu,\varrho_\nu)
    \le
    C\frac{n}{\vartheta}{\left(R\,W_1(\mu,\nu)\right)}^{1/2},
    \\
    \norm{\nabla\psi_\mu-\nabla\psi_\nu}_{L^2(\varrho_{1/2})}
    \le
    CL\left(\frac{nL}{\vartheta}\right)^{1/4}\big(R\,W_1(\mu,\nu)\big)^{1/8},
\end{gathered}
\end{equation}
where $C>0$ denotes a universal constant, which may change from line to line. Numerical values can be obtained by tracking these constants, as noted in Remark~\ref{rem.constants_stability}. If $R\,W_1(\mu,\nu)>\frac{15}{32n}$, the estimates in the statements follow from the trivial bounds
\[
    \norm{\varrho_\mu-\varrho_\nu}_{L^1}\le2,
    \qquad
    W_1(\varrho_\mu,\varrho_\nu)\le\frac{8n}{\vartheta},
    \qquad
    |\nabla\psi_\mu-\nabla\psi_\nu|\le2L.
\]
We may therefore assume without loss of generality that
\begin{equation}\label{eq.Gibbs_small_regime}
    R\,W_1(\mu,\nu)\leq\frac{15}{32n}.
\end{equation}
In particular, Lemma~\ref{lemma.truncation}~(ii) gives $\mathcal{B}(\varphi_{\mu,R},\varphi_{\nu,R})\le1/n$, and the smallness condition in the $W_1$-stability of Prékopa--Leindler from Corollary~\ref{cor.Bregman_strong_concavity} applies.

\begin{proof}[Proof of Theorem~\ref{th:stability-gibbs}]
For the stability of Gibbs measures, we first verify that the hypotheses of Corollary~\ref{cor.Bregman_strong_concavity} hold. Set $K_{i,R} \eqdef \overline{\dom \psi_{i,R}} = \overline{\dom \psi_i \cap B_R}$ with $i \in \{\mu,\nu\}$. At almost every point $x \in \partial K_{\mu,R} \cap \partial B_R$ where the trace of $\varrho_{\mu,R}$ is non-zero, we have
\[
    n_{K_{\mu,R}}(x) = \frac{x}{R}, \quad
    h_{K_{\mu,R}}(n_{K_{\mu,R}}(x)) = R, \quad
    h_{K_{\nu,R}}(n_{K_{\mu,R}}(x)) \le R.
\]
On the other hand, for $\mathcal{H}^{n-1}$-almost every $x \in \partial K_{\mu,R} \setminus \partial B_R$, essential continuity of $\psi_\mu$ gives $\varrho_{\mu,R}(x)=0$. As a result,
\[
    \int_{\mathbb S^{n-1}}
    (h_{K_{\nu,R}}-h_{K_{\mu,R}})\,\dd\nu_{\psi_{\mu,R}}
    \le 0,
\]
and the same holds after swapping $\mu$ with $\nu$. Hence condition~\eqref{eq.first_variation_inequality} holds in both orders. Since the distances between the centered densities are symmetric, we may apply Corollary~\ref{cor.Bregman_strong_concavity} in whichever order gives the smaller Bregman divergence. By Lemma~\ref{lemma.truncation}~(ii), this gives
\[
    \min\left\{
        \mathcal{B}(\varphi_{\mu,R},\varphi_{\nu,R}),
        \mathcal{B}(\varphi_{\nu,R},\varphi_{\mu,R})
    \right\}
    \le \frac12\mathcal{S}(\varphi_{\mu,R},\varphi_{\nu,R})
    \le C R\,W_1(\mu,\nu).
\]
In particular,~\eqref{eq.Bregman_L1}, with $z \eqdef m_{\mu,R}-m_{\nu,R}$, yields
\begin{equation}\label{eq.truncated_Gibbs_L1}
    \norm{\varrho_{\mu,R}-\varrho_{\nu,R}(\cdot-z)}_{L^1}
    \le
    C\sqrt{C_{\rm PL}(n)}
    {\left(R\,W_1(\mu,\nu)\right)}^{1/2}.
\end{equation}

For the $W_1$ estimate, we must also control the Poincaré constant of the Asplund midpoint
$
    \psi_{1/2}\eqdef
    \left(\frac12\varphi_{\mu,R}+\frac12\varphi_{\nu,R}\right)^*.
$
To this end, take $z_i\in\argmin\psi_i$. The growth estimate from Lemma~\ref{lemma:psi-lower-bound} gives
\[
    \psi_i(x)-\min\psi_i
    \ge \frac{\vartheta}{2}|x-z_i|-n,
    \qquad |z_i|\le\frac{2n}{\vartheta}<R.
\]
Since the minimizers belong to $B_R$, the same estimate holds with $\psi_i$ replaced by $\psi_{i,R}$. By infimal convolution, $\min\psi_{1/2}=\frac12\min\psi_{\mu,R}+\frac12\min\psi_{\nu,R}$, so setting $z_{1/2}\eqdef(z_\mu+z_\nu)/2$
\begin{equation}\label{eq.Asplund_midpoint_growth}
    \psi_{1/2}(x)-\min\psi_{1/2}
    \ge \frac{\vartheta}{2}|x-z_{1/2}|-n.
\end{equation}

We now use the fact that, for any convex potential $\psi$ with integrable Gibbs measure,
\[
    \int_{\mathbb R^n}(\psi-\min\psi)\,\dd\bar\varrho_\psi\le n,
    \qquad
    \int_{\mathbb R^n}(\psi-\min\psi)^2\,\dd\bar\varrho_\psi\le n(n+1).
\]
Indeed, from the Fenchel inequality $ 0 \le \psi-\min\psi \le \inner{x-z_\star,\nabla\psi(x)}$, with $z_\star\in\argmin\psi$. Integration by parts gives 
\[
    \begin{aligned}
        \int_{\mathbb R^n} \inner{x-z_\star,\nabla\psi(x)}\,\dd\bar\varrho_\psi &\le n,\\
        \int_{\mathbb R^n} (\psi-\min\psi)\inner{x-z_\star,\nabla\psi(x)}\,\dd\bar\varrho_\psi
        &\le n\int_{\mathbb R^n} (\psi-\min\psi)\,\dd\bar\varrho_\psi
        +\int_{\mathbb R^n} \inner{x-z_\star,\nabla\psi(x)}\,\dd\bar\varrho_\psi,
    \end{aligned}
\]
which imply both estimates.

Consequently, applying these estimates to~\eqref{eq.Asplund_midpoint_growth}, we obtain
\begin{align*}
    \norm{\operatorname{Cov}(\bar\varrho_{\psi_{1/2}})}_{\rm op}
    &\le
    \int_{\mathbb R^n}|x-z_{1/2}|^2\,\dd\bar\varrho_{\psi_{1/2}}
    \le
    \frac4{\vartheta^2}
    \int_{\mathbb R^n}
    (\psi_{1/2}-\min\psi_{1/2}+n)^2
    \,\dd\bar\varrho_{\psi_{1/2}}
    \le C\frac{n^2}{\vartheta^2}.
\end{align*}
By an affine change of variables, the KLS bound~\eqref{eq.isotropic_Poincare_profile} therefore gives
\begin{equation}\label{eq.Asplund_midpoint_Poincare}
    \CP(\bar\varrho_{\psi_{1/2}})
    \le C_{\rm KLS}\norm{\operatorname{Cov}(\bar\varrho_{\psi_{1/2}})}_{\rm op}
    \le C\frac{n^2}{\vartheta^2}.
\end{equation}
Combining~\eqref{eq.Bregman_W1} with Lemma~\ref{lemma.truncation}~(ii) now yields
\begin{equation}\label{eq.truncated_Gibbs_W1}
    W_1\big(\varrho_{\mu,R},\varrho_{\nu,R}(\cdot-z)\big)
    \le
    C\frac{n}{\vartheta}
    {\left(R\,W_1(\mu,\nu)\right)}^{1/2}.
\end{equation}

To remove the translation, we use
\[
    W_1(\varrho_\nu,\varrho_\nu(\cdot-z))\le|z|,
    \qquad
    \norm{\varrho_\nu(\cdot-z)-\varrho_\nu}_{L^1}\le M|z|,
\]
where the second estimate follows from $|D\varrho_\nu|(\mathbb R^n)=M_1(\nu)\le M$ and the translation estimate for $\BV$ functions. Together with Lemma~\ref{lemma.truncation}~(i), the triangle inequality gives
\begin{align*}
    \norm{\varrho_\mu-\varrho_\nu}_{L^1}
    &\le
    \norm{\varrho_{\mu,R}-\varrho_{\nu,R}(\cdot-z)}_{L^1}
    +C R\,W_1(\mu,\nu),
    \\
    W_1(\varrho_\mu,\varrho_\nu)
    &\le
    W_1\big(\varrho_{\mu,R},\varrho_{\nu,R}(\cdot-z)\big)
    +C\frac{R\,W_1(\mu,\nu)}{M}.
\end{align*}
Since $R\,W_1(\mu,\nu)\le1$, $M\ge\vartheta$ and $C_{\rm PL}(n)=Cn^2$, the truncation and translation errors can be absorbed into the preceding estimates. We therefore obtain
\begin{align*}
    \norm{\varrho_\mu-\varrho_\nu}_{L^1}
    &\le Cn\left(R\,W_1(\mu,\nu)\right)^{1/2},
    \qquad 
    W_1(\varrho_\mu,\varrho_\nu)
    \le C\frac{n}{\vartheta}
    \left(R\,W_1(\mu,\nu)\right)^{1/2}.
\end{align*}
Substituting $R$ from~\eqref{eq.Gibbs_truncation_radius} we obtain two estimates with a dependence $n^{3/2}$. The factor $n^2$ in~\eqref{eq.stability_Gibbs_W1} also accounts for this complementary regime $W_1(\varrho_\mu,\varrho_\nu) > 8n/\vartheta$.
\end{proof}

Using the $W_1$-stability of Gibbs measures, we can now prove the stability of moment maps.

\begin{proof}[Proof of Theorem~\ref{thm.stability_moment_maps_Rn}]
Since the truncated potentials coincide with $\psi_\mu,\psi_\nu$ inside $B_R$ up to additive constants and $|\nabla\psi_\mu|,|\nabla\psi_\nu|\le L$, we have
\[
    \norm{\nabla\psi_\mu-\nabla\psi_\nu}_{L^2(\varrho_{1/2})}
    \le
    2L\,\varrho_{1/2}(B_R^c)^{1/2}
    +\left(\int_{B_R}|\nabla\psi_\mu-\nabla\psi_\nu|^2\,\dd\varrho_{1/2}\right)^{1/2}.
\]
By the truncation estimates from Lemma~\ref{lemma.truncation}~(i), the first term satisfies
\[
     2L\,\varrho_{1/2}(B_R^c)^{1/2}
     \le
     C\left(L\,W_1(\mu,\nu)\right)^{1/2}
     \le
     CL\left(\frac{nL}{\vartheta}\right)^{1/4}
     \left(R\,W_1(\mu,\nu)\right)^{1/8},
\]
where we used the choice of $R$, $nL/\vartheta\ge1$ and~\eqref{eq.Gibbs_small_regime}.

For the second term, we apply Theorem~\ref{thm.control_Bregman} to the truncated potentials. Notice that since $\psi_i$ are $L$-Lipschitz, $\supp\varrho_i=\mathbb R^n$ for both $i=\mu,\nu$. Hence $\psi_{i,R}$ are $L$-Lipschitz inside their common support $\overline{B_R}$ and satisfy the hypotheses of that theorem. The corresponding constant depends on the total variation of the truncated Gibbs measures. While for the original potentials we have $|D\varrho_i|(\mathbb R^n)=\int|\nabla\psi_i|\,\dd\varrho_i\le L$, the truncation induces a jump part for this derivative. However, the coarea formula and monotonicity of the perimeter of convex sets give
\[
    |D\varrho_{i,R}|(\mathbb R^n)
    =\frac1{Z_{i,R}}\int_0^\infty\Per(B_R\cap\{\varrho_i>t\})\,\dd t
    \le\frac{L}{Z_{i,R}}.
\]
Keeping the truncation weights when averaging will cancel these normalization factors. Indeed, since $\varrho_{1/2}=\frac12\sum_{i=\mu,\nu}Z_{i,R}\varrho_{i,R}$ inside $B_R$ and $Z_{\mu,R}+Z_{\nu,R}\le2$, Theorem~\ref{thm.control_Bregman} gives
\begin{equation}\label{eq.truncated_gradient_coercivity}
\begin{aligned}
    \left(\int_{B_R}|\nabla\psi_\mu-\nabla\psi_\nu|^2\,\dd\varrho_{1/2}\right)^2
    &\le
    \frac12\sum_{i=\mu,\nu}Z_{i,R}
    \norm{\nabla\psi_{\mu,R}-\nabla\psi_{\nu,R}}_{L^2(\varrho_{i,R})}^4\\
    &\le
    \frac{C_{\mathcal B}}2
    \Big[
        \mathcal S(\varphi_{\mu,R},\varphi_{\nu,R})
        +\Ent(\varrho_{\mu,R}\mid\varrho_{\nu,R})
        +\Ent(\varrho_{\nu,R}\mid\varrho_{\mu,R})
    \Big]
\end{aligned}
\end{equation}
where $C_{\mathcal B}\le CL^4$.

To control the entropy terms, we use that $\psi_\mu-\psi_\nu$ is $2L$-Lipschitz. By~\eqref{eq.truncated_Gibbs_W1}, we obtain
\begin{align*}
    \Ent(\varrho_{\mu,R}\mid\varrho_{\nu,R})
    +\Ent(\varrho_{\nu,R}\mid\varrho_{\mu,R})
    &=\int_{B_R}(\psi_\nu-\psi_\mu)\,\dd(\varrho_{\mu,R}-\varrho_{\nu,R})
    \le2L\,W_1(\varrho_{\mu,R},\varrho_{\nu,R})\\
    &\le
    C\frac{nL}{\vartheta}
    \left(R\,W_1(\mu,\nu)\right)^{1/2}.
\end{align*}
In the previous proof, we removed the translation using $|z|\le C R\,W_1(\mu,\nu)/L$ from Lemma~\ref{lemma.truncation}~(i).

Combining this with Lemma~\ref{lemma.truncation}~(ii),~\eqref{eq.truncated_gradient_coercivity} yields
\[
    \left(\int_{B_R}|\nabla\psi_\mu-\nabla\psi_\nu|^2\,\dd\varrho_{1/2}\right)^2
    \le
    C C_{\mathcal B}\frac{nL}{\vartheta}
    \left(R\,W_1(\mu,\nu)\right)^{1/2}.
\]
Taking the fourth root and adding the tail estimate gives
\[
    \norm{\nabla\psi_\mu-\nabla\psi_\nu}_{L^2(\varrho_{1/2})}
    \le CL\left(\frac{nL}{\vartheta}\right)^{1/4}
    \left(R\,W_1(\mu,\nu)\right)^{1/8}.
\]
Substituting $R$ from~\eqref{eq.Gibbs_truncation_radius} proves the result.
\end{proof}

\begin{remark}[Numerical constants]\label{rem.constants_stability}
The universal constants above can be computed explicitly by tracking the estimates in the proofs. Using~\eqref{eq.CPL_bound}, $C_{\rm PL}^{W_1}=16\pi$ and $C_{\rm KLS}\le25$, one can take
\[
    c_1=13500,\qquad c_2=1650,\qquad c_3=52.
\]
\end{remark}

\section{The Gradient Ascent for Moment Measures Algorithm (GAMMA)}\label{sec.algorithm}

In this section, we discuss an algorithm for the numerical computation of the moment measure representation in a compact and convex domain $\Omega \subset \mathbb{R}^n$. 
Assuming that $\mu \in \mathscr{P}(\Omega)$, our algorithm assumes the form of a gradient ascent algorithm of the functional 
\begin{equation}
    \mathscr{J}_\mu(\varphi) 
    = 
    \log\left(
        \int_{\Omega} e^{-\varphi^*}\dd x
    \right) 
    - 
    \int_{\Omega} \varphi \dd \mu. 
\end{equation}

Given an approximation $(\varphi_k,\psi_k)$ of the solution, yielding approximations of the desired Gibbs and moment measures, 
\[\displaystyle
    \varrho_k \eqdef 
    \frac{e^{-\psi_k}}{
        %\displaystyle
        \int_{\Omega} e^{-\psi_k}\dd x
    } \mathrm{1}_\Omega, \quad 
    \mu_k \eqdef 
    {(\nabla \psi_k)}_\sharp \varrho_k,
\]
we increment $\varphi_k$ by a function $u_k$ solving an elliptic equation, inspired by the \textit{back-and-forth method} for the classical optimal transport problem~\cite{jacobs2020fast}. While in optimal transport the first variation is given by the difference ${(\nabla \psi_k)}_\sharp \mu - \nu$, here it becomes the difference $\mu_{\psi_k} - \mu$.

To this end, we take $u_k$ to be the unique weak solution to the Poisson equation
\begin{equation}\label{eq.elliptic_Poisson_step_k} 
        -\Delta u_k = \mu_k - \mu, \text{ in $\Omega$}, \qquad 
        \int_\Omega u_k\dd x=0,
\end{equation} 
with Neumann boundary conditions. The update step for the algorithm we propose becomes 
\begin{equation*}\tag{Step$_k$}\label{eq.algorithm}
    \begin{cases}
        \varphi_{k + 1}
        \eqdef \varphi_k + \eta u_k,& 
        \text{ where $u_k$ solves~\eqref{eq.elliptic_Poisson_step_k}}\\ 
        \psi_{k+1} 
        \eqdef \varphi_{k + 1}^*.&
    \end{cases}
\end{equation*}

\subsection{Well-posedness of GAMMA}\label{subsec.well_posedness_GAMMA}
The intuition behind this iteration is that having a small increment $u_k$ is equivalent to the approximate moment measures $\mu_{\psi_k}$ being close to $\mu$. Indeed, we have the following lemma. 

\begin{lemma}\label{lemma.small_ite_moms_close}
    Let $\Omega \subset \mathbb{R}^n$ be a compact and convex domain with smooth boundary. Let $u_k$ be the solution to the Poisson equation~\eqref{eq.elliptic_Poisson_step_k} with Neumann boundary conditions. Then we have  
    \[
        W_1(\mu_k, \mu) 
        \le \norm{\nabla u_k}_{L^1(\Omega)}
        \le |\Omega|^{1/2}\norm{\nabla u_k}_{L^2(\Omega)}.
    \]
    In addition, for all $1 \le q < \frac{n}{n-1}$,
    there exists a constant $C=C_{\Omega,q}>0$ such that
    \[
        \norm{\nabla u_k}_{W^{1,q}(\Omega)}
        \le C W_1(\mu_k, \mu)^{\alpha_{n,q}},
        \quad 
        \text{where $\alpha_{n,q} \eqdef 1 - \frac{n}{q'}$. }
    \]
\end{lemma}
\begin{proof}
    The first inequality follows from Kantorovich--Rubinstein duality. For the second, note that if $1 \le q < \frac{n}{n-1}$, then $q' = \frac{q}{q-1}$ satisfies $q' > n$, so that $W^{1,q'}$ is compactly embedded into $\mathscr{C}^{0,\alpha_{n,q}}(\Omega)$. Taking $\gamma \in \Pi(\mu_k, \mu)$ optimal for $W_1(\mu_k, \mu)$, we have for any $f \in W^{1,q'}(\Omega)$ that
    \begin{align*}
       \int_{\Omega} f \dd (\mu_k - \mu)
       &=
       \int_{\Omega \times \Omega}
       \left(f(x) - f(y)\right)
       \dd \gamma(x,y)
       \le
       \int_{\Omega \times \Omega}
       |f(x) - f(y)|
       \dd \gamma(x,y)\\
       &\le
       C_{n,q} \norm{f}_{W^{1,q'}(\Omega)} 
       \int_{\Omega \times \Omega}
       |x - y|^{\alpha_{n,q}}
       \dd \gamma 
       \le
       C_{n,q} \norm{f}_{W^{1,q'}(\Omega)} 
       {
        \left(
           \int_{\Omega \times \Omega}
            |x - y|
            \dd \gamma
        \right)
       }^{\alpha_{n,q}}\\
       &= C_{n,q} \norm{f}_{W^{1,q'}(\Omega)} 
       {W_1(\mu_k, \mu)}^{\alpha_{n,q}},
    \end{align*}
    where we have used Jensen's inequality and the concavity of $|x - y|^{\alpha_{n,q}}$ for $\alpha_{n,q} \in (0,1)$. Since $u_k$ solves the Poisson equation~\eqref{eq.elliptic_Poisson_step_k}, taking the supremum over $f \in W^{1,q'}(\Omega)$ we get 
    \[
        \norm{\nabla u_k}_{L^{q}(\Omega)}
        \le C_{n,q} W_1(\mu_k, \mu)^{\alpha_{n,q}}.
    \]
    The full estimate follows from the Poincaré--Wirtinger inequality.
\end{proof}

This lemma provides both a stopping criterion for the algorithm and a preliminary well-posedness result. This issue is non-trivial by nature of the moment measure problem, as the right-hand side of~\eqref{eq.elliptic_Poisson_step_k} may become singular. As a result, we cannot expect Sobolev regularity beyond $W^{1,q}$, for $1 \le q \le \frac{n}{n-1}$~\cite[Chapter~5]{ponce2016elliptic}. However, we show that if the initial condition and the target measure belong to every $L^p(\Omega)$, the sequence of approximations of the moment measure is absolutely continuous and inherits this integrability along the iterations. This is done by using the Calderón--Zygmund  regularity theory~\cite{fernandez2022regularity}, to prove that $u_k, \varphi_k \in W^{2,p}$, and turn this into integrability of $\mu_{k+1} \in L^p(\Omega)$ through the Monge--Ampère equation associated to $\mu_{k+1}$.

\begin{theorem}\label{thm.wellposedness_algorithm}
    Let $\Omega \subset \mathbb{R}^n$ be a compact and convex domain with smooth boundary. Take $\mu \in \mathscr{P}_1(\Omega) \cap L^p(\Omega)$ for all $1 \le p < +\infty$, and define ${\left(\varphi_k, \psi_k\right)}_{k \in \mathbb{N}}$ through~\eqref{eq.algorithm}. Assuming
    \[
        \varphi_0 \in \mathscr{C}^2(\Omega), \quad 
        \mu_{\psi_0} \in \mathscr{P}_1(\Omega) \cap L^\infty(\Omega), \quad 
        \text{ and } 
        (\nabla \varphi_0 - \id)\cdot n_\Omega \ge 0 \text{ on } \partial \Omega
    \]
    then ${\left(\varphi_k\right)}_{k \in \mathbb{N}}, {\left(u_k\right)}_{k \in \mathbb{N}}$ are contained in $W^{2,p}(\Omega)$ for all $1 \le p < +\infty$ and also in $\mathscr{C}^{1,\alpha}(\Omega)$ for all $0 < \alpha < 1$. In addition, ${\left(\mu_{\psi_k}\right)}_{k \in \mathbb{N}}$ is in $L^p(\Omega)$ for all $1 \le p < +\infty$. 
\end{theorem}
\begin{proof}
We argue by induction along the iterates. Assuming that 
\[
    \varphi_k \in W^{2,p}(\Omega) 
    \text{ and } 
    \mu_{\psi_k} \in L^p(\Omega) 
    \text{ for all } 1 \le p < +\infty,
\]
the thesis holds for $k=0$ by the assumptions. Since 
$\mu \in L^p(\Omega)$ for all $1 \le p < +\infty$, we have
\[
    \mu_{\psi_k} - \mu \in L^p(\Omega) 
    \text{ for all } 1 \le p < +\infty.
\]
Moreover, the right-hand side has zero mass, since $\mu_{\psi_k}$ 
and $\mu$ are probability measures. We can therefore apply the 
Calderón--Zygmund $L^p$ regularity theory to the Neumann 
problem~\eqref{eq.elliptic_Poisson_step_k}, obtaining 
$u_k \in W^{2,p}(\Omega)$ for all $1<p<+\infty$. 
As a result, the next iterate becomes
\[
    \varphi_{k+1} \eqdef \varphi_k + \eta u_k 
    \in W^{2,p}(\Omega),
    \quad
    \psi_{k+1} \eqdef \varphi_{k+1}^*.
\]

In order to pass this Sobolev regularity along the iterates of 
this algorithm, it suffices to show that the moment measure 
$\mu_{\psi_{k+1}}$ belongs to $L^p(\Omega)$ for all 
$1\le p<+\infty$. The issue is that the perturbation $u_k$ 
may break the convexity of $\varphi_k$, so that we cannot 
directly use the Monge--Ampère equation.

From the Neumann condition in the Poisson equation defining 
$u_k$ and the assumptions on the initialization, it holds 
for all $k\in\mathbb{N}$ that
\begin{equation}\label{eq.boundary_condition_k}
    (\nabla \varphi_k - \id)\cdot n_\Omega
    \ge 0 
    \quad \text{on } \partial\Omega.
\end{equation}
Recalling the definition of $\psi_{k+1}$ as
\[
    \psi_{k+1}(x)
    =
    \max_{y\in\overline{\Omega}}
    \left\{x\cdot y-\varphi_{k+1}(y)\right\},
\]
whenever $\psi_{k+1}$ is differentiable at $x$, the 
maximizer is given by $y_x=\nabla\psi_{k+1}(x)$. If $y_x\in\partial\Omega$, the first-order optimality 
condition together with~\eqref{eq.boundary_condition_k} gives
\[
    x\cdot n_\Omega(y_x)
    \ge \nabla\varphi_{k+1}(y_x)\cdot n_\Omega(y_x)
    \ge y_x\cdot n_\Omega(y_x),
\]
which contradicts the convexity of $\Omega$ whenever 
$x\in\intt\Omega$. Hence $y_x\in\intt\Omega$ and, by the 
first-order optimality condition,
\[
    x=\nabla\varphi_{k+1}(\nabla\psi_{k+1}(x))
    \quad\text{for a.e. }x\in\Omega.
\]

As a result, since $\nabla\varphi_{k+1}\in W^{1,p}(\Omega)$ for every 
$1<p<+\infty$, using the area formula for Sobolev maps, we obtain for every Borel set $A\subseteq\Omega$ that 
\begin{align*}
    \mu_{\psi_{k+1}}(A)
    &=
    \int_{(\nabla\psi_{k+1})^{-1}(A)\cap\Omega}
    \varrho_{k+1}(x)\dd x 
    \le
    \norm{\varrho_{k+1}}_{L^\infty(\Omega)}
    \left|\nabla\varphi_{k+1}(A)\right|\\
    &\le
    \norm{\varrho_{k+1}}_{L^\infty(\Omega)}
    \int_A \left|\det D^2\varphi_{k+1}(y)\right|\dd y.
\end{align*}
In particular, $\mu_{\psi_{k+1}}$ is absolutely continuous 
with respect to $\mathscr{L}^n$ and satisfies
\[
    \norm{\mu_{\psi_{k+1}}}_{L^p(\Omega)}
    \le
    \norm{\varrho_{k+1}}_{L^\infty(\Omega)}
    \norm{D^2\varphi_{k+1}}_{L^{np}(\Omega)}^n.
\]
Since $\varrho_{k+1}$ is bounded and 
$\varphi_{k+1}\in W^{2,np}(\Omega)$ for all 
$1\le p<+\infty$, the integrability of the moment measure 
is preserved along the iterations, which concludes the 
proof by induction.

Finally, the $\mathscr{C}^{1,\alpha}$-regularity of 
$\varphi_k$ and $u_k$, for every $0<\alpha<1$, follows 
from the Sobolev embedding theorem by choosing $p$ 
sufficiently large.
\end{proof}

\subsection{Second variation and convergence arguments}

We now turn to the study of convergence of the proposed algorithm. We prove a conditional convergence result in any dimension, assuming that the sequence of convex potentials approximating the moment potential has a favorable geometry, and also provide an unconditional convergence result in one dimension. The main ingredient is an understanding of the first and second variations of the log-concave volume functional, studied for instance in~\cite{rotem2022surface,rotem2023anisotropic,machado2025quantitative}. It is proved, for instance in~\cite{rotem2022surface}, that given $v \in \mathscr{C}_b(\Omega)$ and $\varphi_t \eqdef \varphi + t v$, we have
\[
    \frac{\dd}{\dd t}
    \mathscr{J}_\mu(\varphi_t) 
    = 
    \int_{\Omega} v \dd (\mu_{\varphi_t^*} - \mu).
\]
We are interested in choosing $v = u_k \in \mathscr{C}^{1,\alpha}(\Omega)$ by Theorem~\ref{thm.wellposedness_algorithm}, which is enough to compute
\begin{equation}\label{eq.second_variation}
    \frac{\dd^2}{\dd t^2}
    \mathscr{J}_\mu(\varphi_t) 
    = 
    - \delta_{\text{BL}}(w_t, \varrho_{\varphi^*_t}) 
\end{equation}
where $w_t = v(\nabla \varphi^*_t)$, and $\delta_{\text{BL}}$ stands for the deficit of the Brascamp--Lieb inequality~\cite{brascamp1976extensions}
\[
    \delta_{\text{BL}}(f, \varrho_{\phi}) 
    \eqdef 
    \int_{\Omega} 
    \inner{(D^2\phi)^{-1}\nabla f, \nabla f}\dd \varrho_{\phi} 
    - 
    \text{Var}_{\varrho_{\phi}}(f) \ge 0, 
\]
where $\text{Var}_{\varrho_{\phi}}(f) \eqdef 
    \mathbb{E}_{\varrho_\phi}
    \left[
       \left(f  - \mathbb{E}_{\varrho_\phi}f\right)^2
    \right]$.

We now pass to the study of convergence of our algorithm in one dimension. Under the assumption that there exists some $L > 0$ such that 
\begin{equation}\label{eq.assumption_asymptotic_regularity}
    D^2\varphi_k \le L \id, \text{ for sufficiently large } k,
\end{equation}
we can also prove convergence in the general case of $\mathbb{R}^n$. This is in fact a quite reasonable assumption in many cases of interest since it was proven in~\cite[Theorem~5.10]{machado2025quantitative} that if
\[
    \mu \propto e^{-V}, \ D^2 V \le \Lambda \id, \text{ then } 
    D^2\psi_\mu \ge \Lambda^{-1}\id.
\]
This property has also been observed in the numerical experiments from Section~\ref{sec.numerical_experiments}. So we expect that~\eqref{eq.assumption_asymptotic_regularity} holds generally, at least if the initial condition is sufficiently close to $\varphi_\mu$. 

\begin{theorem}\label{thm.convergence_algorithm}
   \begin{enumerate}
    \item Take $n = 1$, let $I \subset \mathbb{R}$ be a closed interval, and let $\mu \in \mathscr{P}(I)$ be an absolutely continuous probability density such that 
    \[
        m \le \mu(x) \le M \text{ a.e. on } I.
    \] 
    Under these conditions, if $\eta > 0$ is small enough and $\varphi_0 \in W^{2,\infty}(I)$ is strongly convex, then the iterates ${\left(\varphi_k\right)}_{k \in \mathbb{N}}$ of~\eqref{eq.algorithm} remain $\eta m$-strongly convex with Hessians bounded uniformly from above and from below. In addition, it holds that
    \[
        W_1(\mu_k,\mu) \cvstrong{k \to \infty}{} 0. 
    \]
    \item For $n \ge 2$, let $\Omega \subset \mathbb{R}^n$ be a compact and convex domain with smooth boundary. Assume that $\mu$ is bounded from above and from below in $\Omega$ and that $\varphi_0 \in W^{2,\infty}(\Omega)$. 
    
    Let ${\left(\varphi_k, \psi_k\right)}_{k \in \mathbb{N}}$ denote a sequence obtained through the scheme~\eqref{eq.algorithm} and assume that~\eqref{eq.assumption_asymptotic_regularity} holds. Then $W_1(\mu_k,\mu) \cvstrong{k \to \infty}{} 0$. 
   \end{enumerate} 
\end{theorem}
\begin{proof}
    We start with item (1). Let the interval be given by $I = [a,b]$ with $a < b$, and set $D \eqdef b - a = \diam I$. Since the sequence of moment measures is supported on $I$, both $\psi_k$ and $\varphi_k$ are Lipschitz, and 
    \[
        \text{osc}(\psi_k) \le L_I.
    \]
    In particular, we can bound the Gibbs measures from above and from below uniformly: there are constants $0 < r < R <+\infty$ such that 
    \[
        r \le \varrho_k \le R, \text{ a.e. on } I.
    \]
    Now, if $\varphi_0 \in W^{2,\infty}$ is strongly convex and $\eta$ is sufficiently small it is direct to verify that $\varphi_1$ is convex. 

    Assuming as an induction hypothesis that ${\left(\varphi_i\right)}_{i \le k}$ remain convex, the Monge--Ampère equation defining the density of $\mu_k$ is given by 
    \[
        \mu_k(x) = \varrho_k(\varphi_k')\varphi_k''(x). 
    \]
    As a result, differentiating twice the update equation defining $\varphi_{k+1}$ gives 
    \[
        \varphi_{k+1}''(x) = 
        \varphi_k'' + \eta(\mu - \mu_k)
        = 
        \left(
            1 - \eta \varrho_k(\varphi_k')
        \right)
        \varphi_k'' + \eta \mu 
        \ge 
        \eta m.
    \]
    Therefore, we have shown that this sequence remains $\eta m$-strongly convex, provided that $\eta \le \frac{1}{R}$.

    Now, applying the second variation formula to the iterations, we get that there is some $t \in [1/4, 3/4]$ such that, setting $\varphi_{k,t} = \varphi_k + t\eta u_k$ and $\psi_{k,t} = \varphi_{k,t}^*$, we have that
    \begin{equation}\label{eq.2nd_var_intheproof}
        \mathscr{J}_\mu(\varphi_{k+1}) - \mathscr{J}_\mu(\varphi_{k})
        = 
        \eta\int_I u_k \dd (\mu_k - \mu)
        - 
        \frac{\eta^2}{2} \delta_{\rm BL}(u_k(\psi_{k,t}'); \varrho_{\psi_{k,t}}).
    \end{equation}
    In this one-dimensional setting, the Brascamp--Lieb deficit can be simplified as 
    \begin{align*}
        \delta_{\rm BL}(u_k(\psi_{k,t}'); \varrho_{\psi_{k,t}}) 
        &= 
        \int_{I} 
        \frac{|u_k'(\psi_{k,t}')|^2}{\psi_{k,t}''}\dd \varrho_{\psi_{k,t}} 
        - 
        \textrm{Var}_{\mu_{\psi_{k,t}}}(u_k)
        \le  
        \int_{I} 
        \frac{|u_k'(\psi_{k,t}')|^2}{\psi_{k,t}''}\dd \varrho_{\psi_{k,t}} \\ 
        &= 
        \int_I \varrho_{\psi_{k,t}}(\varphi_{k,t}') |u_k'|^2 \dd t
        \le R \norm{u_k'}_{L^2}^2.
    \end{align*}
    This simplification is due to the fact that in one dimension the Hessian coincides with the determinant induced by the Jacobian from the change-of-variables formula. 

    Now, recalling that $u_k$ solves the Poisson equation, we have that 
    \[
        \int u_k \dd (\mu_k - \mu) = \norm{u_k'}_{L^2}^2. 
    \]
    Therefore, summing equation~\eqref{eq.2nd_var_intheproof} over $k$, the left-hand side telescopes, and we obtain that 
    \[
        \frac{\eta}{2} \sum_{k \in \mathbb{N}}
        \norm{u_k'}_{L^2}^2 
        \le 
        \mathscr{J}_\mu(\varphi_\mu) - \mathscr{J}_\mu(\varphi_0). 
    \]
    We must have that $\norm{u_k'}_{L^2} \cvstrong{k \to \infty}{} 0$, and the result follows from Lemma~\ref{lemma.small_ite_moms_close}. 

    The same proof yields item (2) under the conditional hypothesis~\eqref{eq.assumption_asymptotic_regularity} on the behavior of the iterates. Indeed, in this case we still have the second variation, but now assuming that $D^2\varphi_k \le L\id$, it becomes immediate to check that 
    \[
        \delta_{\rm BL}(u_k \circ \psi_{k,t}; \varrho_{\psi_{k,t}}) 
        \le 
        L R \norm{\nabla u_k}_{L^2(\Omega)}^2. 
    \]
    From this, the same argument yields the convergence result. 
\end{proof}

\subsection{Numerical experiments}\label{sec.numerical_experiments}

In this section, we present numerical experiments illustrating the performance of the proposed algorithm. Our implementation is based on the numerical API developed by Jacobs and L\'eger for the back-and-forth method for classical optimal transport~\cite{jacobs2020fast}. The initial potential $\varphi_0$ is always chosen as a quadratic function, and we use a variant of this algorithm with an Armijo line-search procedure to choose the step size $\eta_k$ at each iteration. The experiments are conducted in dimension $n = 2$, for which we have only the conditional convergence result from Theorem~\ref{thm.convergence_algorithm}, but observing that the quantities 
\[
    \norm{\nabla u_k}_{L^2(\Omega)} \cvstrong{k \to \infty}{} 0
\]
converge to zero gives an a posteriori certificate of convergence of the algorithm by Lemma~\ref{lemma.small_ite_moms_close}.

\subsubsection*{Experiment 1: multimodal distribution}

\begin{figure}[h!]
    \centering
    \includegraphics[width=0.94\textwidth]{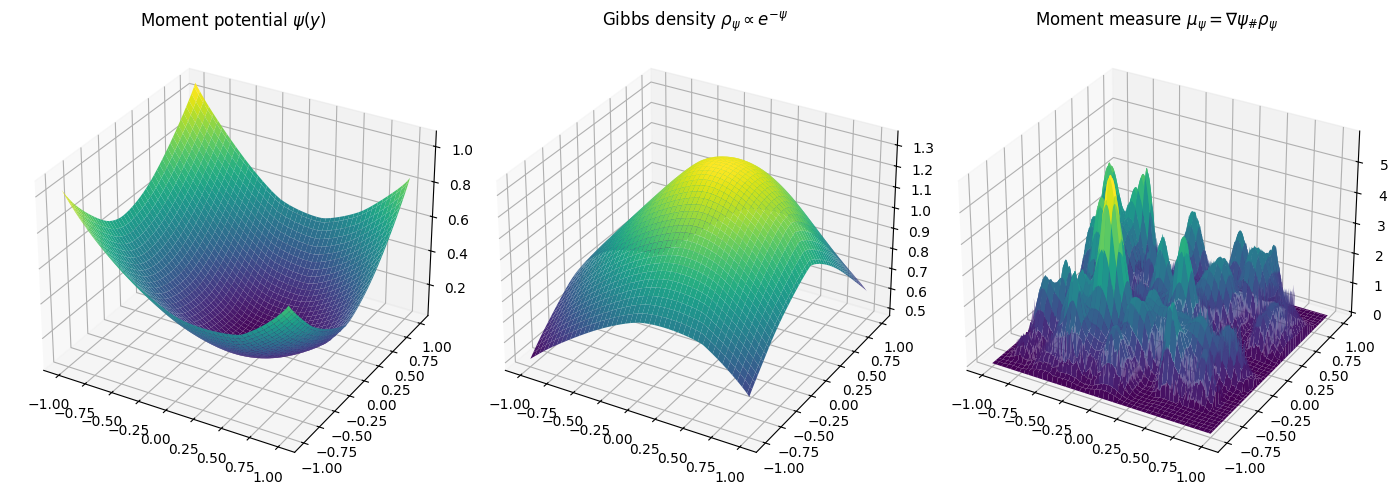}
    \caption{Computed moment potential, Gibbs density, and reconstructed moment measure for the multimodal target.}
    \label{figure.multimodal_potentials}
\end{figure}

\begin{figure}[h!]
    \centering
    \includegraphics[width=0.41\textwidth]{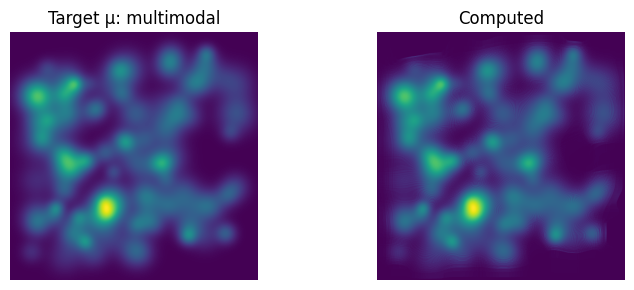}
    \hfill
    \includegraphics[width=0.58\textwidth]{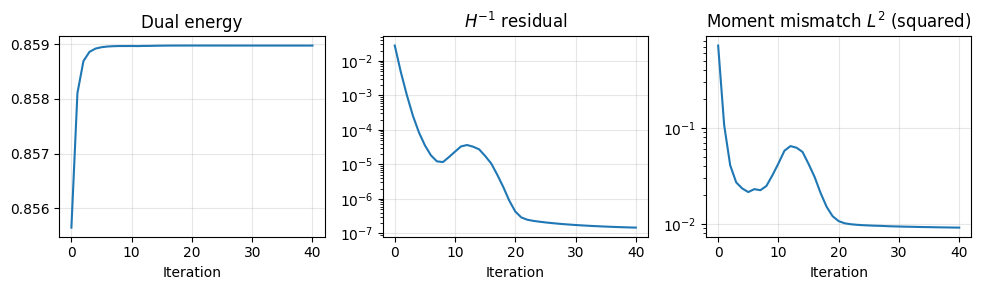}
    \caption{Reconstruction and convergence certificates for the multimodal target. The residual decay provides the a posteriori $W_1$ certificate from Lemma~\ref{lemma.small_ite_moms_close}.}
    \label{figure.multimodal_conv_plots}
\end{figure}

In~\cite{machado2025quantitative} it is shown that if
\[
    \mu \propto e^{-V} \text{ with } D^2 V \le \Lambda \id 
    \text{ then its moment potential }  
    \psi_\mu \text{ is } \Lambda^{-1}\text{-strongly convex.}
\]
We test this property for the two-dimensional Gaussian mixture
\[
    \mu = \sum_{i=1}^N \alpha_i e^{-\frac{1}{2\sigma_i^2}|x - m_i|^2}. 
\]
We use $N=100$ randomly chosen modes. Figure~\ref{figure.multimodal_potentials} shows the resulting strongly convex potential, while Figure~\ref{figure.multimodal_conv_plots} shows a qualitative reconstruction comparison between the target measure $\mu$ and the computed moment measure associated with the candidate optimizer. The convergence certificates in terms of the $H^{-1}$ residual certify convergence of the algorithm. 

\FloatBarrier
\subsubsection*{Experiment 2: Caffarelli's counterexample}

Our second experiment is inspired by Caffarelli's counterexample for the continuity of Brenier maps~\cite{caffarelli1992regularity}. We take $\mu$ to be uniform on a non-convex dumbbell-shaped domain. The computed potential is close to that associated with the singular measure
$
    \frac{1}{2}\delta_{(-1,0)} 
    + 
    \frac{1}{2}\delta_{(1,0)},
$
which is given by 
$
    \psi(x_1,x_2) = |x_1|,
$
and  whose gradient jumps across $\{x_1=0\}$. The dumbbell therefore acts as a regularized version of these two atoms.

\begin{figure}[h!]
    \centering
    \includegraphics[width=0.94\textwidth]{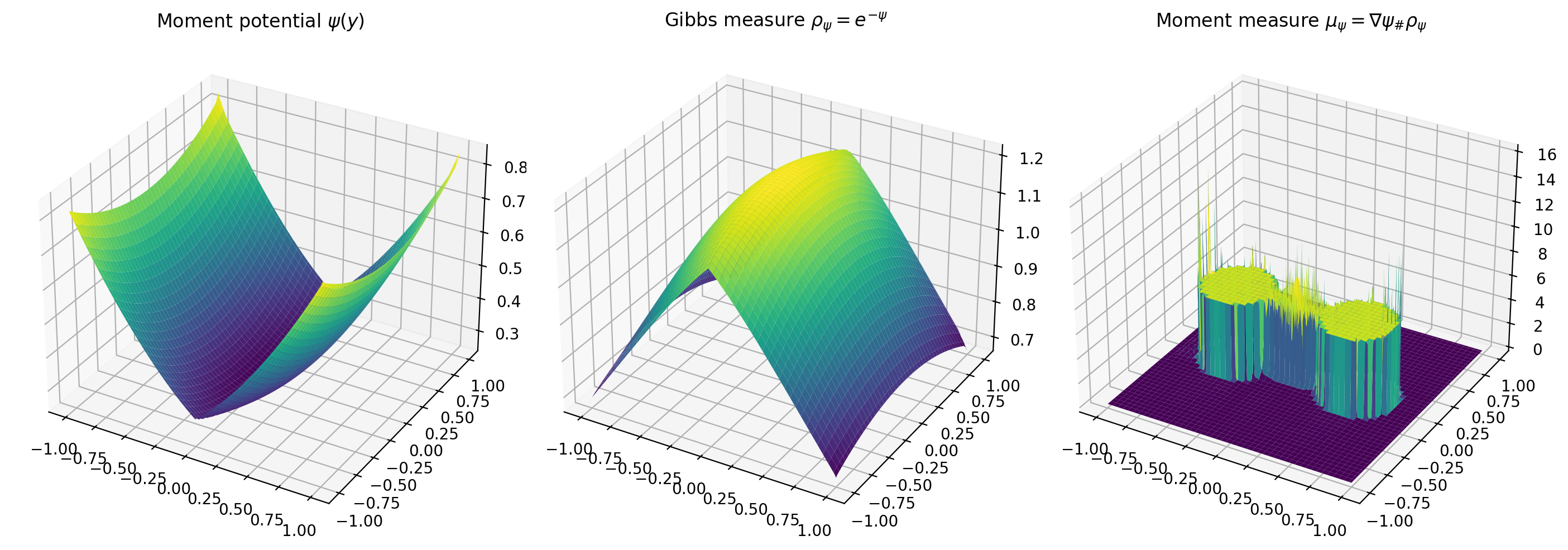}
    \caption{Computed potential, Gibbs density, and reconstructed measure for the dumbbell target. Since the density has sharp jumps, the pushforward reconstruction is sensitive to finite-element approximation of the gradient.}
    \label{figure.potentials_db}
\end{figure}

\begin{figure}[h!]
    \centering
    \includegraphics[width=0.41\textwidth]{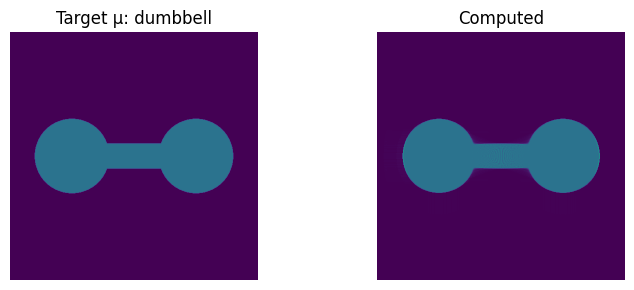}
    \hfill
    \includegraphics[width=0.58\textwidth]{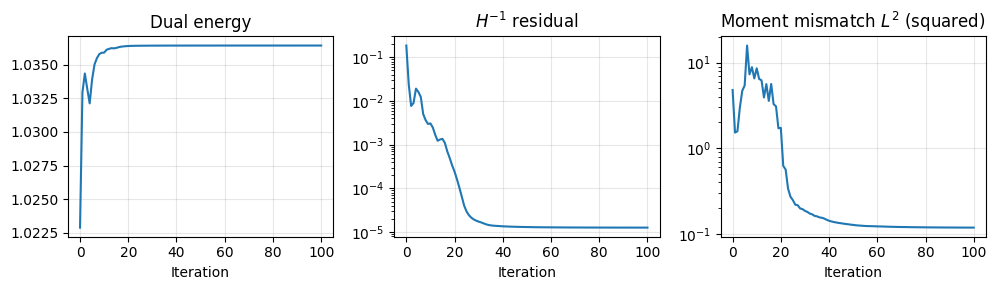}
    \caption{Reconstruction and convergence certificates for the dumbbell target.}
    \label{figure.bd_conv_plots}
\end{figure}

\appendix

\bibliographystyle{alpha}
\bibliography{refs.bib}

\end{document}